\documentclass[11pt,letterpaper]{article}
\usepackage[hmargin=1.08in,vmargin=1.06in]{geometry}
\usepackage{amsmath,amssymb,amsthm,mathtools}
\usepackage{enumitem,booktabs}
\usepackage{tikz-cd}
\usepackage{graphicx}
\usepackage{authblk}
\usepackage{etoolbox}
\makeatletter
\patchcmd{\@maketitle}{\vskip 2em}{\vskip .4em}{}{}
\makeatother
\usepackage{microtype}
\usepackage{needspace}
\usepackage{placeins}
\usepackage[colorlinks=true,linkcolor=blue!50!black,citecolor=blue!50!black,urlcolor=blue!50!black]{hyperref}
\hypersetup{
  pdftitle={Rectangular sandpile rings and their p-primary structure},
  pdfauthor={Turgay Akyar, Konstantin Delchev, Ernesto Lupercio, Higinio Serrano, Mikhail Shkolnikov},
  pdfkeywords={sandpile group, rectangular grid, graph Laplacian, Smith normal form},
  bookmarksnumbered=true
}

\newtheorem{theorem}{Theorem}[section]
\newtheorem{proposition}[theorem]{Proposition}
\newtheorem{lemma}[theorem]{Lemma}
\newtheorem{corollary}[theorem]{Corollary}
\newtheorem{conjecture}[theorem]{Conjecture}
\theoremstyle{definition}
\newtheorem{definition}[theorem]{Definition}
\newtheorem{example}[theorem]{Example}
\theoremstyle{remark}
\newtheorem{remark}[theorem]{Remark}

\newcommand{\Z}{\mathbb{Z}}
\newcommand{\cP}{\mathcal{P}}
\newcommand{\cL}{\mathcal{L}}
\newcommand{\cO}{\mathcal{O}}
\newcommand{\F}{\mathbb{F}}
\newcommand{\Q}{\mathbb{Q}}

\newcommand{\cE}{\mathcal{E}}
\newcommand{\Fbar}{\overline{\mathbb{F}}_p}
\DeclareMathOperator{\tridiag}{tridiag}

\newcommand{\cK}{\mathcal{K}}              
\newcommand{\Fib}{\mathrm{Fib}}

\newcommand{\step}[1]{\ifnum#1>1\par\smallskip\noindent\fi\emph{Step #1.}\ \ignorespaces}

\newcommand{\runinhead}[1]{\par\smallskip\noindent\emph{#1.}\enspace}
\newcommand{\dycyc}[1]{\Z/2^{#1}\Z}

\begin{document}
\title{Rectangular sandpile rings and their $p$-primary structure}

\author[2,3]{Turgay Akyar}
\author[2]{Konstantin Delchev}
\author[1,2]{Ernesto Lupercio}
\author[2]{\authorcr Higinio~Serrano}
\author[2]{Mikhail~Shkolnikov}

\affil[1]{Department of Mathematics, Center for Research and Advanced Studies of the National Polytechnic Institute (CINVESTAV), Unidad Zacatenco, Mexico City, Mexico}
\affil[2]{Institute of Mathematics and Informatics, Bulgarian Academy of Sciences, Sofia, Bulgaria}
\affil[3]{Department of Mathematics, Middle East Technical University, 06800 Ankara, T\"urkiye}

\date{
15 December 2026}
\maketitle

\begin{abstract}
Choose a corner of a wired rectangle. A grain there is the unit of a commutative ring on
the sandpile group. We determine the elementary divisors of this group at every prime.

Write $K_{m,n}(p)$ for the $p$-primary part of the group of an $m\times n$ rectangle, and
put $M=m+1$, $N=n+1$. For an odd prime $p$, write $M=p^jM'$ and $N=p^kN'$ with $p\nmid M'N'$.
Put $s=j+k$. Signed folding induces an isomorphism of rings
\[
  K_{m,n}(p)/K_{m,n}(p)[p^s]\simeq K_{M'-1,N'-1}(p).
\]
Here $K[p^s]$ denotes the subgroup of $K$ killed by $p^s$.
Each cyclic factor of the reduced rectangle reappears with its order multiplied by $p^s$.
We give the multiplicities of all factors of order at most $p^s$.
When $p\nmid MN$, a finite table depending only on $p$ determines all factors of order at
least $p^2$.

At $2$ both paths fold onto the same path. Put $d=\gcd(M,N)$ and $h=|v_2(M)-v_2(N)|$.
Folding gives the ring of the common square,
\[
  K_{m,n}(2)/K_{m,n}(2)[2^h]\simeq K_{d-1,d-1}(2).
\]
The ring $K_{m,n}(2)$ depends only on $d$ and $h$.
We give the orders of all $d-1$ cyclic factors.
In particular, if $n$ is even, the additive group of $K_{n,n}(2)$ is $(\Z/8\Z)^n$.

\end{abstract}

\section{Introduction}\label{sec:intro}

To add two recurrent sandpiles, superimpose them and stabilise.
On a wired rectangle we can also multiply them.
Choose the upper left corner. A single grain there represents the multiplicative unit.
A grain at the upper right corner reflects whatever it multiplies.
The picture shows multiplication by that grain on a $3\times5$ rectangle.
We draw representatives of the classes, with one dot for each grain.
These configurations need not be recurrent.
\begin{center}
\begin{tikzpicture}[x=4.2mm,y=4.2mm,baseline=(current bounding box.center)]
\foreach \offset in {0,7.3,14.6} {
  \begin{scope}[shift={(\offset,0)}]
  \draw[step=1,gray!70,line width=.35pt] (0,0) grid (5,3);
  \end{scope}
}
\foreach \point in {(1.5,2.5),(1.5,1.5),(2.5,1.5),(11.8,2.5),(18.1,2.5),(18.1,1.5),(17.1,1.5)} {
  \fill \point circle[radius=1.6pt];
}
\node at (6.15,1.5) {$\cdot$};
\node at (13.45,1.5) {$=$};
\end{tikzpicture}
\end{center}
Number the rows from the top and the columns from the left.
Write $e_{ij}$ for a grain at $(i,j)$. On an $m\times n$ rectangle the identity $e_{ij}\cdot e_{1n}=e_{i,n+1-j}$
holds before stabilisation.

Multiplication by the sum of the four corner grains adds a configuration to its reflections
in the two midlines and its rotation through half a turn.
All four symmetries fix the centre of the $35\times35$ square in Figure~\ref{fig:mult35}.
Two grains there become eight before stabilisation.

Every missing edge at the boundary leads to a common sink.
Let $X$ and $Y$ be the contributions of the two coordinate directions to the reduced Laplacian.
Along a path of $s$ vertices the corresponding matrix $D_s$ has $2$ on the diagonal, $-1$
immediately above and below it, and zeros elsewhere.
The first vertex generates the path under $D_s$.
Starting with $e_0=0$, the recurrence $e_{i+1}=2e_i-e_{i-1}-D_se_i$ recovers every vertex
from $e_1$.

On the rectangle, $X$ and $Y$ commute. Let $R\subseteq\operatorname{End}(\Z^{mn})$ be the
unital ring they generate, and put $c=e_{11}$. The recurrence in the two directions gives
every configuration in the form $Tc$ with $T\in R$.
If $Tc=0$, then $T(Qc)=Q(Tc)=0$ for every $Q\in R$.
Hence $T=0$. Evaluation at $c$ therefore identifies $R$ with $\Z^{mn}$ as an abelian group.
It gives the product
\[
   (Tc)\cdot(Qc)=(TQ)c.
\]
Reflection in the vertical midline commutes with $X$ and $Y$ and takes $c$ to $e_{1n}$.
Its action on every $Qc$ is consequently multiplication by $e_{1n}$.

The sandpile group $K_{m,n}$ is the quotient by the image of $X+Y$.
Under evaluation at $c$ this image corresponds to the ideal $(X+Y)R$, so the product descends
to sandpile classes. The product of two recurrent configurations is the unique recurrent
representative of their product class. Write $A_s(x)=\det(xI_s-D_s)$.
In polynomial coordinates the two path relations are $A_m(x)=A_n(y)=0$.
Eliminating $y$ by the relation $x+y=0$ gives
\begin{equation}\label{eq:introring}
K_{m,n}\simeq\Z[x]\big/\bigl(A_m(x),\,A_n(-x)\bigr).
\end{equation}
This presentation is a polynomial form of the boundary recurrence of Dhar, Ruelle, Sen and
Verma \cite[Section~4]{DRSV}.

How does the group change when we lengthen the rectangle?
Write $M=m+1$ and $N=n+1$, and denote the $p$-primary part of $K_{m,n}$ by $K_{m,n}(p)$.
Fix the width at four and take $p=31$. The last two columns give the orders of the cyclic
factors at the indicated common roots of the polynomials in~\eqref{eq:introring} modulo $31$.
A dash means that the root is absent.
\begin{center}
\begin{tabular}{@{}lrrr@{}}
\toprule
Rectangle & $N$ & $\lambda=21$ & $\lambda=15$\\
\midrule
$4\times3$   & $4$   & $31$   & ---\\
$4\times7$   & $8$   & $31$   & $31^2$\\
$4\times247$ & $248$ & $31^2$ & $31^3$\\
\bottomrule
\end{tabular}
\end{center}
Passing from $4\times3$ to $4\times7$ introduces the root $15$.
To read off the orders for the $4\times7$ rectangle, choose either common root modulo $31$.
It is simple in both polynomials. Let $u$ and $v$ be its unique lifts to roots of $A_4(x)$
and $A_7(-x)$ in $\Z_{31}$, respectively. All other factors are units at this root, so the
local ring is
\[
  \Z_{31}[x]/(x-u,x-v)\simeq\Z_{31}/(u-v).
\]
The order of its additive group measures how long the two lifts agree.
The lifts of $21$ first differ modulo $31^2$. Those of $15$ first differ modulo $31^3$.
The two orders are therefore $31$ and $31^2$ (Example~\ref{bp:ex:47}).

On which rectangles does the trace $15$ occur? Among rectangles with $31\nmid MN$, the answer
is precisely those for which $5\mid M$ and $8\mid N$.
On every such rectangle its factor has order $31^2$.

More generally, fix an odd prime $p$ and suppose $p\nmid MN$.
The rectangle determines which traces occur. Each trace has its own depth.
In terms of the two lattice translations $z,w$, the Laplacian has symbol
\[
 H(z,w)=4-z-z^{-1}-w-w^{-1}.
\]
The boundary conditions select pairs of roots of unity $(\zeta,\xi)$ of orders dividing $2M,2N$,
respectively, with $\zeta,\xi\ne\pm1$. Take such a pair in an unramified extension of $\Q_p$
and suppose it lies on $H=0$ modulo $p$. Its \emph{contact depth} $e=v_p(H(\zeta,\xi))$ is
the largest integer for which it still lies on the curve modulo $p^e$.
Put $\lambda=2-\zeta-\zeta^{-1}\bmod p$. If the Frobenius orbit of this trace has $f$ elements,
that orbit contributes $f$ cyclic factors of order $p^e$ (\hyperref[thm:A]{Theorem~A}).

Away from $0,4,-4$, a single polynomial of degree $p-1$ picks out all traces of depth at
least two. Each Frobenius orbit of these traces gives one row of a finite table for $p$ (\hyperref[thm:B]{Theorem~B}).

Now compare the last two rectangles in the table.
Multiplying $N=8$ by $31$ leaves the two traces in place and increases both exponents by
one (\hyperref[thm:C]{Theorem~C}). Fold the $4\times247$ rectangle onto the $4\times7$ rectangle,
reversing the sign at each fold and discarding the columns on the folds.
This gives a ring map
\[
K_{4,247}(31)\longrightarrow K_{4,7}(31)
\]
whose kernel consists precisely of the classes killed by $31$.

For an arbitrary rectangle and an odd prime $p$, write $M=p^jM'$ and $N=p^kN'$ with $p\nmid M'N'$,
and put $s=j+k$. A rectangle with an empty side has zero ring.
For $K=K_{m,n}(p)$ let $K[p^s]=\{a\in K:p^sa=0\}$.
By \hyperref[thm:D]{Theorem~D}, folding in both directions induces a canonical isomorphism
of rings
\[
K/K[p^s]\ \simeq\ K_{M'-1,N'-1}(p).
\]
Each cyclic factor of order $p^e$ on this reduced rectangle therefore gives a factor of order
$p^{e+s}$ on the original rectangle. All remaining factors have order at most $p^s$.
If $p\nmid M$ and $k>0$, there is one further factor precisely when $p\mid A_m(-4)$.
Its order is $p^k$. When $p$ divides both $M$ and $N$, \hyperref[thm:D]{Theorem~D} gives
the multiplicities at the roots of the reduced rectangle, the node $(1,1)$ and the boundary
traces $\pm4$.

At $2$ the sign in $A_n(-x)$ disappears on reduction.
The gcd of the two boundary polynomials modulo $2$ is the path polynomial $\bar A_{d-1}$,
where $d=\gcd(M,N)$ (Section~\ref{two:sec:common}).
Both paths fold onto this common path. Write $a\le b$ for the two valuations $v_2(M),v_2(N)$
in increasing order. \hyperref[two:thm:main]{Theorem~E} gives an isomorphism of abelian groups
\[
 K_{m,n}(2)\simeq(\Z/2^{b+3}\Z)^{d-1-a}\oplus
 \bigoplus_{i=1}^{a}\Z/2^{b-a+2i}\Z .
\]
The number $d-1$ of cyclic factors is the classical nullity of the grid adjacency matrix
over $\F_2$ (see, for instance, \cite[Proposition~2.18(d)]{Zai}).
On an $L\times L$ square this gives the lower bound $L$ for the number of generators.
The presentation~\eqref{eq:introring} gives the matching upper bound, recovering the result
of \cite{DRSV}.

The kernel of folding at $2$ is $K_{m,n}(2)[2^{b-a}]$.
A decomposition of the ring reduces the calculation of the orders to squares of side $2^a-1$
(Proposition~\ref{two:prop:split}). For these squares we study a multiplication operator
and its inverse over $\Q_2$. In both calculations the leading Hankel minors reduce to determinants
over $\F_2$.

Even a strip two vertices wide leaves an open arithmetic question.
Let $u_i$ be the sum of the two generators in column $i$.
The toppling relations give $u_0=u_{n+1}=0$ and $u_{i+1}=3u_i-u_{i-1}$, so $u_i=\Fib_{2i}u_1$,
where $\Fib_i$ is the $i$th Fibonacci number ($\Fib_0=0$, $\Fib_1=1$).
At an odd prime the column sums generate the direct summand $\Z_p/(\Fib_{2n+2})$ of Proposition~\ref{prop:strip}.
In 1960 Wall asked whether the Fibonacci sequence can have the same period modulo a prime
$p$ and its square~\cite{Wal}. For $p\ge7$, take $2n+2=p-\bigl(\frac5p\bigr)$, where $\bigl(\frac5p\bigr)$
is the Legendre symbol. The periods agree precisely when the order of $u_1$ is divisible
by $p^2$ \cite{Wal,SS}, or equivalently when the trace $1$ appears in the exceptional table
(Proposition~\ref{prop:classical}). No such prime is known \cite{EJ}.

Other traces reach depth three. We conjecture that infinitely many primes have a row of depth
at least three, that these primes have relative density zero among the primes, and that only
finitely many rows have greater depth (Conjecture~\ref{conj:depth}).

\section{The sandpile ring}\label{sec:presentations}

On the two-row strip, passing from the two generators in each column to their sum and difference
has determinant $-2$. For the integral presentation~\eqref{eq:introring} we need a basis
with determinant $\pm1$. An endpoint and its successive images under the path matrix give
such a basis. We use one in each direction.

\subsection{The wired rectangle}
On a path with $s\ge1$ vertices, let $e_1,\dots,e_s$ be the standard basis of $\Z^s$.
The contribution from this direction is given by
$D_s=\tridiag(-1,2,-1)\in M_s(\Z)$, with
\[
D_se_j=2e_j-e_{j-1}-e_{j+1}\qquad(1\le j\le s,\ e_0=e_{s+1}=0).
\]
Identify a grain at $(i,j)$ with $e_i\otimes e_j$ in $\Z^m\otimes\Z^n=\Z^{mn}$.
A toppling acts in the two coordinate directions separately, so
\begin{equation}\label{eq:Delta}
\Delta_{m,n}=D_m\otimes I_n+I_m\otimes D_n,\qquad K_{m,n}=\Z^{mn}/\Delta_{m,n}\Z^{mn}.
\end{equation}
At the boundary each missing nearest-neighbour edge goes to the sink.
Every nonsink vertex therefore has degree four, including at the corners.
The cokernel in~\eqref{eq:Delta} is the group of recurrent configurations of the abelian
sandpile model \cite{Dha}, also called the critical group \cite{Big}.
By planar duality it is the sandpile group of the grid $P_{m+1}\square P_{n+1}$ \cite[Proposition~8]{BdlHN}.

\subsection{Path polynomials}
For $0\le i<s$, all entries of $D_s^i e_1$ beyond vertex $i+1$ vanish, and the entry at $i+1$
is $(-1)^i$. Thus $e_1,D_se_1,\ldots,D_s^{s-1}e_1$ form an integral basis.
To express the vertex generators in this basis, let $A_s$ be the characteristic polynomial
of $D_s$. These \emph{path polynomials} satisfy
\begin{equation}\label{eq:pathrec}
A_s(x)=\det(xI_s-D_s),\qquad A_0=1,\quad A_1=x-2,\quad A_{s+1}=(x-2)A_s-A_{s-1}.
\end{equation}
Expansion along the last row gives the recurrence. Evaluating it at $D_s$ gives the change of basis.

\begin{lemma}[The path module]\label{lem:pathmodule}
Let $s\ge1$, and let $\Z[x]$ act on $\Z^s$ through $x\mapsto D_s$. Then
\[
\Z[x]/(A_s(x))\longrightarrow\Z^s,\qquad q(x)\longmapsto q(D_s)e_1,
\]
is an isomorphism of $\Z[x]$-modules, and it sends $(-1)^{j-1}A_{j-1}(x)$ to $e_j$ for $1\le j\le s$.
\end{lemma}

\begin{proof}
The Cayley--Hamilton theorem gives $A_s(D_s)=0$.
The map takes the power basis to the integral basis $e_1,D_se_1,\dots,D_s^{s-1}e_1$ found
above, so it is an isomorphism. For the last assertion, set $v_0=0$ and $v_j=(-1)^{j-1}A_{j-1}(D_s)e_1$
for $j\ge1$. Then $v_1=e_1$ and~\eqref{eq:pathrec} gives
\[
 v_{j+1}=(2I_s-D_s)v_j-v_{j-1}.
\]
The vectors $e_j$ satisfy the same recurrence with the same initial values.
\end{proof}

On the rectangle, tensoring the two path modules makes the corner $e_1\otimes e_1$ a generator
under the two path matrices.

\subsection{Symmetric Laurent polynomials}
On the infinite path the two translations have symbols $z$ and $z^{-1}$.
The Laplacian has symbol $\theta(z)=2-z-z^{-1}$.
In two dimensions the symbol is
\[
  H(z,w)=\theta(z)+\theta(w)=4-z-z^{-1}-w-w^{-1}.
\]
We may reverse either coordinate independently.
The involutions $\iota_z$ and $\iota_w$ of $\Z[z^{\pm1},w^{\pm1}]$ invert $z$ and $w$, respectively,
each fixing the other variable. They generate the group $\Sigma=\{1,\iota_z,\iota_w,\iota_z\iota_w\}$.
To write the path polynomials in these coordinates, put
\[
\Phi_k(z)=\frac{z^k-z^{-k}}{z-z^{-1}}=z^{k-1}+z^{k-3}+\dots+z^{-(k-1)}\quad(k\ge1),\qquad\Phi_0=0.
\]
Thus $\Phi_1=1$ and $\Phi_2=z+z^{-1}$. The elements $\theta(z)$, $\theta(w)$, $H$ and $\Phi_k(z)$,
$\Phi_k(w)$ are fixed by $\Sigma$. The next lemma identifies the invariant ring and gives
the change of variables from $A_{k-1}$ to $\Phi_k$.

\begin{lemma}\label{lem:laurent}
\begin{enumerate}[label=\textup{(\alph*)},leftmargin=*]
\item The ring of $\Sigma$-invariant Laurent polynomials is $\Z[z^{\pm1},w^{\pm1}]^\Sigma=\Z[z+z^{-1},\,w+w^{-1}]$,
and $z+z^{-1}$, $w+w^{-1}$ are algebraically independent over $\Z$.
Consequently there is a ring isomorphism
\[
\widetilde\beta\colon\Z[x,y]\longrightarrow\Z[z+z^{-1},\,w+w^{-1}],\qquad x\longmapsto\theta(z),\quad
y\longmapsto\theta(w).
\]
\item $\Phi_{k+1}=(z+z^{-1})\Phi_k-\Phi_{k-1}$ for $k\ge1$. In particular $\Phi_k(z)\in\Z[z+z^{-1}]$.
\item $\Phi_k(z)=(-1)^{k-1}A_{k-1}(\theta(z))$ for every $k\ge1$.
\end{enumerate}
\end{lemma}

\begin{proof}
(a) Put $t=z+z^{-1}$ and $u=w+w^{-1}$. Write $\sigma_0=1$, $\sigma_a=z^a+z^{-a}$ for $a\ge1$,
and define $\tau_b$ in the same way using $w$. The coefficients of an invariant Laurent polynomial
are constant on the sign orbits of the exponents.
Thus $\sigma_a\tau_b$, $a,b\ge0$, form a $\Z$-basis of the invariants.
Since $\sigma_1=t$, $\sigma_2=t^2-2$ and $\sigma_{a+1}=t\sigma_a-\sigma_{a-1}$ for $a\ge2$,
each $\sigma_a$ is monic of degree $a$ in $t$. The same holds for $\tau_b$ in $u$.
The change to the monomials $t^au^b$ is therefore unitriangular over $\Z$.
These monomials form a basis, proving both generation and algebraic independence.
Replacing $t,u$ by $2-t,2-u$ gives $\widetilde\beta$.

(b) Multiply $z^k-z^{-k}$ by $z+z^{-1}$ and divide by $z-z^{-1}$.
The recurrence follows, and $\Phi_0=0$, $\Phi_1=1$ give the assertion by induction.

(c) By~\eqref{eq:pathrec}, $(-1)^{k-1}A_{k-1}(\theta(z))$ satisfies the recurrence in~(b)
with the same first two values $1$ and $z+z^{-1}$ as $\Phi_k(z)$.
\end{proof}

\subsection{Three presentations of the Laplacian}
Tensoring the two path modules imposes one polynomial relation in each direction.
In the polynomial and Laurent coordinates these relations define the rings
\begin{align*}
\cP_{m,n}&=\Z[x,y]\big/\bigl(A_m(x),\,A_n(y)\bigr),\\
\cL_{m,n}&=\Z[z+z^{-1},\,w+w^{-1}]\big/\bigl(\Phi_M(z),\,\Phi_N(w)\bigr),
\end{align*}
respectively. By Lemma~\ref{lem:laurent}(a), $\cL_{m,n}$ is a quotient of the $\Sigma$-invariant ring.

\begin{proposition}[The Laplacian in polynomial and Laurent coordinates]\label{prop:diagram}
Let $\psi\colon\Z^{mn}\to\cP_{m,n}$ be the homomorphism of abelian groups given by
\[
\psi(e_i\otimes e_j)=(-1)^{i+j}A_{i-1}(x)A_{j-1}(y)\qquad(1\le i\le m,\ 1\le j\le n),
\]
and let $\beta\colon\cP_{m,n}\to\cL_{m,n}$ be the ring homomorphism induced by $x\mapsto\theta(z)$
and $y\mapsto\theta(w)$. Then $\psi$ is an isomorphism of abelian groups, $\beta$ is an isomorphism
of rings, and the diagram
\[
\begin{tikzcd}[column sep=large,row sep=large]
\Z^{mn}\arrow[r,"\psi","\sim"']\arrow[d,"\Delta_{m,n}"'] & \cP_{m,n}\arrow[r,"\beta","\sim"']\arrow[d,"\cdot(x+y)"] & \cL_{m,n}\arrow[d,"\cdot H"]\\
\Z^{mn}\arrow[r,"\psi","\sim"'] & \cP_{m,n}\arrow[r,"\beta","\sim"'] & \cL_{m,n}
\end{tikzcd}
\]
commutes. Moreover $(\beta\circ\psi)(e_i\otimes e_j)=\Phi_i(z)\Phi_j(w)$.
In particular, $\cP_{m,n}$ and $\cL_{m,n}$ are free abelian groups of rank $mn$ with bases
\[
\bigl\{(-1)^{i+j}A_{i-1}(x)A_{j-1}(y)\bigr\}\qquad\text{and}\qquad\bigl\{\Phi_i(z)\Phi_j(w)\bigr\},\qquad1\le
i\le m,\ 1\le j\le n,
\]
and the corner vector $e_1\otimes e_1$ corresponds to $1$ in both rings.
\end{proposition}

\begin{proof}
The inverse of $\psi$ is the tensor product of the two maps of Lemma~\ref{lem:pathmodule},
under the identification
\[
  \cP_{m,n}\simeq\Z[x]/(A_m(x))\otimes_{\Z}\Z[y]/(A_n(y)).
\]
With $X=D_m\otimes I_n$ and $Y=I_m\otimes D_n$, we have $\psi^{-1}(q)=q(X,Y)e_{11}$.
Thus $\psi$ carries the corner product of the introduction to multiplication in $\cP_{m,n}$.
Since $\Delta_{m,n}=X+Y$, the left square commutes.

On the right, Lemma~\ref{lem:laurent}(c) gives
\[
 \widetilde\beta(A_m(x))=(-1)^m\Phi_M(z),\qquad
 \widetilde\beta(A_n(y))=(-1)^n\Phi_N(w).
\]
Thus $\widetilde\beta$ maps $(A_m(x),A_n(y))$ onto $(\Phi_M(z),\Phi_N(w))$ and induces the
ring isomorphism $\beta$. The right square commutes because $\beta(x+y)=H$.
Applying the same lemma to a vertex gives
\[
 \beta\bigl((-1)^{i+j}A_{i-1}(x)A_{j-1}(y)\bigr)=\Phi_i(z)\Phi_j(w).
\]
These images form a basis, and $\Phi_1(z)\Phi_1(w)=1$.
\end{proof}

Taking cokernels imposes the toppling relations.
In $\cP_{m,n}$ this sets $y=-x$. The two boundary polynomials then give~\eqref{eq:introring}.

\begin{corollary}[The sandpile group as a quotient ring]\label{cor:sandpile}
The maps $\psi$ and $\beta$ of Proposition~\textup{\ref{prop:diagram}} induce ring isomorphisms
\[
K_{m,n}\;\xrightarrow{\ \sim\ }\;\Z[x,y]\big/\bigl(A_m(x),\,A_n(y),\,x+y\bigr)\;\xrightarrow{\ \sim\ }\;\Z[z+z^{-1},\,w+w^{-1}]\big/\bigl(\Phi_M(z),\,\Phi_N(w),\,H\bigr),
\]
which send the class of $e_i\otimes e_j$ to the classes of $(-1)^{i+j}A_{i-1}(x)A_{j-1}(y)$ and of $\Phi_i(z)\Phi_j(w)$, and the class of
the corner $e_1\otimes e_1$ to $1$. Moreover, $y\mapsto-x$ induces a ring isomorphism
\[
\Z[x,y]\big/\bigl(A_m(x),\,A_n(y),\,x+y\bigr)\;\simeq\;\Z[x]\big/\bigl(A_m(x),\,A_n(-x)\bigr).
\]
In particular $|K_{m,n}|=\bigl|\operatorname{Res}\bigl(A_m(x),A_n(-x)\bigr)\bigr|$, and this
number is nonzero.
\end{corollary}

\begin{proof}
By Proposition~\ref{prop:diagram}, $\psi$ maps $\Delta_{m,n}\Z^{mn}$ onto the ideal $(x+y)$,
and $\beta$ maps $(x+y)$ onto $(H)$. Both ring isomorphisms therefore descend to the quotients.
Eliminating $y$ in the middle ring gives~\eqref{eq:introring}.

The one-variable quotient is the cokernel of multiplication by $A_n(-x)$ on the free abelian
group $\Z[x]/(A_m)$ of rank $m$. Since $A_m$ is monic, the determinant of this map is
\[
  \prod_{A_m(\alpha)=0} A_n(-\alpha)=\operatorname{Res}(A_m(x),A_n(-x)),
\]
where we count the complex roots with multiplicity.
Each $D_s$ is positive definite, since $v^{\mathsf T}D_sv=v_1^2+\sum_{i=1}^{s-1}(v_i-v_{i+1})^2+v_s^2$.
The roots of $A_m(x)$ are therefore positive and those of $A_n(-x)$ negative.
The determinant is nonzero, and its absolute value is the order of the cokernel.
\end{proof}

\subsection{Multiplying configurations}\label{sec:multiply}
The same coordinates give the product of two configurations before we pass to sandpile classes.
For $c,c'\in\Z^{mn}$ put
\[
c\star c'=(\beta\circ\psi)^{-1}\bigl((\beta\circ\psi)(c)\cdot(\beta\circ\psi)(c')\bigr).
\]
To compute $c\star c'$, expand each product in the two variables using
\[
 \Phi_a\Phi_b=\sum_{k=0}^{\min(a,b)-1}\Phi_{a+b-1-2k}.
\]
This identity follows by summing the Laurent monomials in $\Phi_a\Phi_b$.
Reduce the indices using $\Phi_M(z)=0$ and $\Phi_{M+k}(z)=-\Phi_{M-k}(z)$ for $1\le k<M$,
and likewise in $w$ with $N$ in place of $M$. The reflection rule follows from the recurrence
in Lemma~\ref{lem:laurent}(b).

\begin{figure}[!htbp]
\centering
\includegraphics[width=\textwidth]{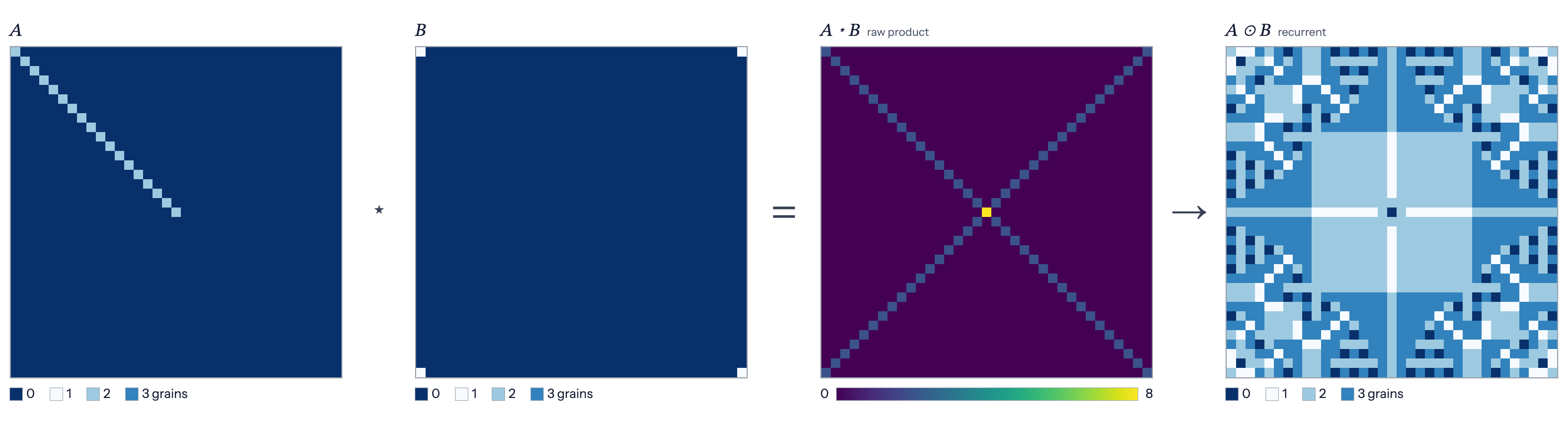}
\caption{Multiplication by the four corners on the $35\times35$ wired square. In $A$ there are two grains at each $(i,i)$ for $1\le i\le18$. In $B$ there is one at each corner. Since $\Phi_{M-1}(z)\Phi_i(z)=\Phi_{M-i}(z)$ in $\cL_{35,35}$, the lower left grain reflects $A$ in the horizontal midline. The four corners together give the sum of $A$, its two reflections and its half-turn. The centre of $A\star B$ receives eight grains. The last panel shows the recurrent representative $A\odot B$.}
\label{fig:mult35}
\end{figure}

\begin{figure}[!htbp]
\centering
\includegraphics[width=\textwidth]{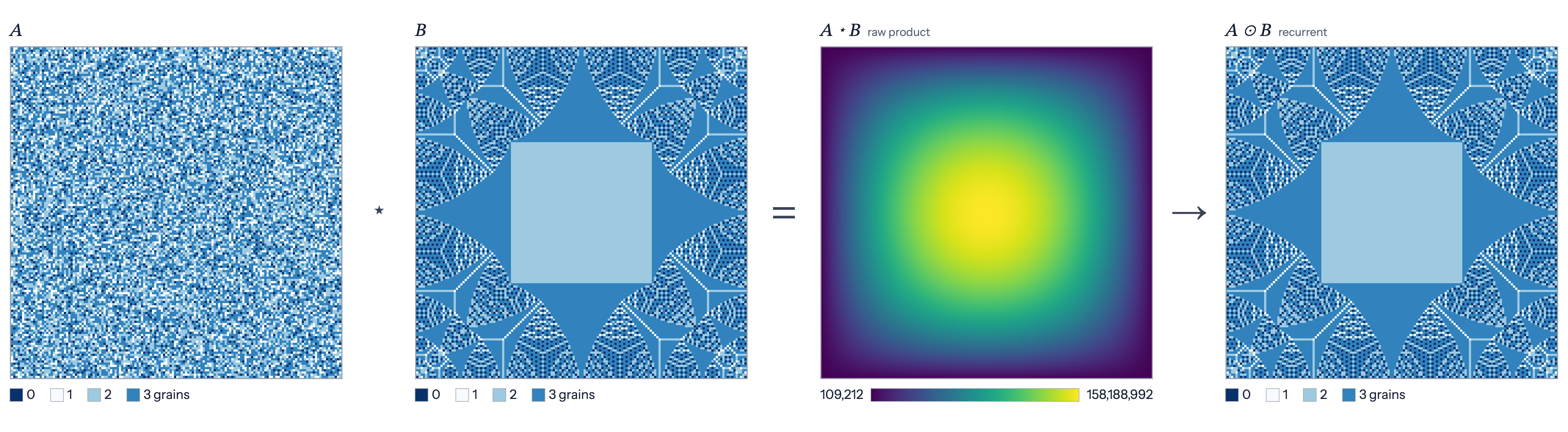}
\caption{A product representing zero on the $150\times150$ wired square. Here $A$ is a randomly generated recurrent configuration and $B$ is the recurrent representative of the additive identity. The entries of $A\star B$ range from $109{,}212$ to $158{,}188{,}992$, yet $A\odot B=B$.}
\label{fig:mult150}
\end{figure}

Since $\beta\circ\psi$ carries $\Delta_{m,n}\Z^{mn}$ onto the ideal $(H)$, the class of $c\star c'$
is the product of the classes of $c$ and $c'$. Write $c\odot c'$ for its unique recurrent
representative \cite{Dha}. The last two panels in each of Figures~\ref{fig:mult35} and~\ref{fig:mult150}
compare $c\star c'$ with $c\odot c'$.

For instance, on the $3\times5$ rectangle of the introduction the grain in the upper right
corner has Laurent coordinate $\Phi_5(w)$. For a grain in column $2$ the column coordinate
of the product is
\[
 \Phi_2(w)\Phi_5(w)=\Phi_6(w)+\Phi_4(w)=\Phi_4(w).
\]
The boundary relation kills the first term, leaving the reflected grain in column $4$.

\FloatBarrier
\section{Elementary divisors at simple roots (Theorem~A)}\label{sec:local}

Suppose that all roots of both boundary polynomials are simple modulo $p$.
Each common irreducible factor $g$ contributes $\deg g$ cyclic summands of the same order.
To find that order, choose a root of $g$ and lift it to a root of each boundary polynomial.
The two lifts agree modulo $p^e$ and first differ modulo $p^{e+1}$ precisely when the order
is $p^e$.

Fix a prime $p$ and write a bar for reduction modulo $p$. The $p$-primary part of the sandpile group is
\[
K_{m,n}(p)=\{c\in K_{m,n}: p^kc=0\text{ for some }k\ge0\}.
\]
Let
\begin{equation}\label{eq:R}
R_{p;m,n}(x)=\gcd\bigl(\bar A_m(x),\,\bar A_n(-x)\bigr)\in\F_p[x],
\end{equation}
where the gcd is monic. Our hypothesis is that
\begin{equation}\label{eq:sqfree}
\bar A_m\ \text{and}\ \bar A_n\ \text{are squarefree in }\F_p[x].
\end{equation}
Lemma~\ref{lem:separable} shows that~\eqref{eq:sqfree} holds whenever $p$ is odd and $p\nmid MN$.

Suppose first that $\bar A_m$ is squarefree. Write $\bar A_m=\prod_g g$ with $g$ monic and
irreducible. Hensel's lemma (Lemma~\ref{lem:hensel}) gives a unique factorisation $A_m=\prod_g G_g$
into monic polynomials $G_g\in\Z_p[x]$ with $\bar G_g=g$.
Put
\[
\cO_g=\Z_p[x]/(G_g),\qquad\alpha_g=\text{the class of $x$ in }\cO_g .
\]
By Lemma~\ref{lem:unramified}, $\cO_g$ is a discrete valuation ring with uniformizer $p$
and residue field $\F_p(\lambda)$, where $\lambda=\bar\alpha_g$ is a root of $g$.
Write $v_p$ for the valuation normalised by $v_p(p)=1$.

Now assume~\eqref{eq:sqfree} and let $g\mid R_{p;m,n}$.
We already have the root $\alpha_g$ of $A_m(x)$ above $\lambda$.
The root of $A_n(-x)$ above $\lambda$ is $-\beta_g$, where $\beta_g$ is the unique root of
$A_n$ in $\cO_g$ reducing to $-\lambda$ (Lemma~\ref{lem:onefactor}).
Thus the difference of the two lifts is $\alpha_g+\beta_g$.
Put
\[
e_g=v_p(\alpha_g+\beta_g).
\]

\Needspace{15\baselineskip}
\begin{theorem}[Elementary divisors at simple roots, Theorem~A]\label{thm:A}
Assume~\eqref{eq:sqfree}. For each monic irreducible factor $g$ of $R_{p;m,n}$ we have $1\le e_g<\infty$.
There are isomorphisms
\begin{align*}
 K_{m,n}(p)&\simeq\prod_{g\mid R_{p;m,n}}\cO_g/(\alpha_g+\beta_g) &&\text{of rings},\\
 K_{m,n}(p)&\simeq\bigoplus_{g\mid R_{p;m,n}}\bigl(\Z/p^{e_g}\Z\bigr)^{\deg g} &&\text{of abelian groups}.
\end{align*}
In particular,
\begin{align*}
\dim_{\F_p}K_{m,n}(p)/pK_{m,n}(p)&=\deg R_{p;m,n},\\
v_p|K_{m,n}|&=\textstyle\sum_{g\mid R_{p;m,n}}e_g\deg g,\\
v_p\bigl(\exp K_{m,n}(p)\bigr)&=\max\bigl(\{0\}\cup\{e_g:g\mid R_{p;m,n}\}\bigr).
\end{align*}
\end{theorem}

\subsection{Completion at \texorpdfstring{$p$}{p}}\label{sec:A1}

\begin{lemma}\label{lem:completion}
For every prime $p$,
\begin{equation}\label{eq:completion}
K_{m,n}(p)\simeq\Z_p[x]\big/\bigl(A_m(x),\,A_n(-x)\bigr).
\end{equation}
\end{lemma}

\begin{proof}
For a finite abelian group $G$ the natural map $G(p)\to G\otimes_\Z\Z_p$ is an isomorphism,
as one sees on cyclic groups of prime power order.
Tensoring the presentation of Corollary~\ref{cor:sandpile} with $\Z_p$ gives~\eqref{eq:completion}.
\end{proof}

\subsection{Separability modulo \texorpdfstring{$p$}{p}}\label{sec:A2}

\begin{lemma}\label{lem:separable}
Let $s\ge1$, and let $p$ be an odd prime with $p\nmid s+1$.
Then $\bar A_s$ is squarefree in $\F_p[x]$. More precisely, its roots in $\Fbar$ are the
elements
\[
\theta(\zeta)=2-\zeta-\zeta^{-1},\qquad\zeta\in\Fbar,\quad\zeta^{2(s+1)}=1,\quad\zeta\ne\pm1,
\]
and $\theta(\zeta)=\theta(\zeta')$ only when $\zeta'\in\{\zeta,\zeta^{-1}\}$.
None of these roots equals $0$ or $4$.
\end{lemma}

\begin{proof}
Put $S=s+1$. By Lemma~\ref{lem:laurent}(c),
\[
\bar A_s(\theta(z))=(-1)^s\,\bar\Phi_S(z)\quad\text{in }\F_p[z^{\pm1}],\qquad z^{S-1}\Phi_S(z)=\sum_{k=0}^{S-1}z^{2k}=\frac{z^{2S}-1}{z^2-1}.
\]
Since $p\nmid 2S$, removing $\pm1$ from the $2S$-th roots of unity leaves $2s$ distinct roots
of $\bar\Phi_S$. Two distinct roots have the same image $\lambda$ under $\theta$ precisely
when they are inverses, since both solve $T^2-(2-\lambda)T+1=0$.
We obtain $s$ distinct roots of $\bar A_s$, which has degree $s$.
Only $1$ maps to $0$ and only $-1$ to $4$.
\end{proof}

\subsection{Unramified rings and Hensel's lemma}\label{sec:A3}

To lift a root defined over an extension of $\F_p$, we use an unramified coefficient ring.
Let $G\in\Z_p[x]$ be monic of degree $f\ge1$ with $g=\bar G$ irreducible in $\F_p[x]$.
Put
\begin{equation}\label{eq:O}
\cO=\Z_p[x]/(G),
\end{equation}
and let $\alpha$ be the class of $x$. The basis $1,\alpha,\dots,\alpha^{f-1}$ identifies
$\cO$ with $\Z_p^f$ as a module. In particular $\cO$ is $p$-adically complete, with residue
field $\cO/p\cO\simeq\F_p[x]/(g)$ of degree $f$ over $\F_p$.

\begin{lemma}\label{lem:unramified}
Every nonzero $c\in\cO$ can be written uniquely as $c=p^ku$ with $k\ge0$ and $u\in\cO^\times$.
Hence $\cO$ is a discrete valuation ring with uniformizer $p$, and every nonzero ideal of
$\cO$ equals $p^k\cO$ for a unique $k$. We write $v_p(c)=k$, and $v_p(0)=\infty$.
\end{lemma}

\begin{proof}
Any element with nonzero reduction is a unit, since its inverse modulo $p$ lifts by a geometric
series. For $c\ne0$, take $k$ to be the least valuation of its coordinates in the basis above.
Then $c=p^ku$ with $\bar u\ne0$. Taking the smallest such $k$ in a nonzero ideal gives the
assertion about ideals. See also \cite[Chapter~I, Section~6, Proposition~15]{Ser}.
\end{proof}

Consequently, for every nonzero $c\in\cO$ we have $\cO/c\cO=\cO/p^{v_p(c)}\cO\simeq(\Z/p^{v_p(c)}\Z)^f$
as abelian groups.

\begin{lemma}[Hensel]\label{lem:hensel}
Let $\cO$ be $\Z_p$ or $\Z_p[y]/(G)$, where $G\in\Z_p[y]$ is monic and $\bar G$ is irreducible
in $\F_p[y]$, with residue field $k=\cO/p\cO$. Let $F\in\cO[x]$ be monic, and suppose that
$\bar F=g_1\cdots g_r$ with $g_i\in k[x]$ monic and pairwise coprime.
Then there are unique monic $G_1,\dots,G_r\in\cO[x]$ with $\bar G_i=g_i$ and $F=G_1\cdots G_r$.
In particular, a simple root of $\bar F$ in $k$ is the reduction of a unique root of $F$
in $\cO$.
\end{lemma}

\begin{proof}
Apply \cite[Theorem~7.18]{Eis} over the complete Noetherian ring $\cO$ to the coprime factors
$g_1$ and $g_2\cdots g_r$ when $r\ge2$. The lift of $g_2\cdots g_r$ is monic since $F$ and
the lift of $g_1$ are. Induction on $r$ gives existence and uniqueness.
At a simple root $\lambda$, take $g_1=x-\lambda$.
\end{proof}

\subsection{The factor at \texorpdfstring{$g$}{g}}\label{sec:A4}

\begin{lemma}[Splitting]\label{lem:split}
Suppose $\bar A_m$ is squarefree. The natural map $\Z_p[x]/(A_m)\to\prod_g\cO_g$ is a ring
isomorphism, and
\begin{equation}\label{eq:localsplit}
K_{m,n}(p)\simeq\prod_{g\mid\bar A_m}\cO_g\big/\bigl(A_n(-\alpha_g)\bigr).
\end{equation}
\end{lemma}

\begin{proof}
For distinct $g,g'$, the $\Z_p$-module $Q=\Z_p[x]/(G_g,G_{g'})$ is finitely generated since
$G_g$ is monic. As $Q/pQ=\F_p[x]/(g,g')=0$, Nakayama's lemma gives $Q=0$.
Thus the $G_g$ generate pairwise comaximal ideals.
The Chinese remainder theorem gives the first isomorphism, sending $x$ to $(\alpha_g)_g$.
Imposing $A_n(-x)=0$ and using~\eqref{eq:completion} gives~\eqref{eq:localsplit}.
\end{proof}

\begin{lemma}[One factor]\label{lem:onefactor}
Assume~\eqref{eq:sqfree}, let $g\mid\bar A_m$, and let $\lambda$ be the reduction of $\alpha_g$.
\begin{enumerate}[label=\textup{(\alph*)},leftmargin=*]
\item If $g\nmid R_{p;m,n}$, then $A_n(-\alpha_g)\in\cO_g^\times$, so $\cO_g/(A_n(-\alpha_g))=0$.
\item If $g\mid R_{p;m,n}$, there is a unique $\beta_g\in\cO_g$ with $A_n(\beta_g)=0$ and
$\bar\beta_g=-\lambda$, and
\[
\bigl(A_n(-\alpha_g)\bigr)=(\alpha_g+\beta_g)\qquad\text{as ideals of }\cO_g.
\]
\end{enumerate}
\end{lemma}

\begin{proof}
Since $g$ is the minimal polynomial of $\lambda$ and divides $\bar A_m$, we have $g\mid R_{p;m,n}$
precisely when $\bar A_n(-\lambda)=0$. Otherwise $A_n(-\alpha_g)$ is a unit, which proves
(a).

Now suppose $g\mid R_{p;m,n}$. Then $-\lambda$ is a simple root of $\bar A_n$ by~\eqref{eq:sqfree}.
Hensel's lemma over $\cO_g$ gives a unique lift $\beta_g$ and a factorisation $A_n(y)=(y-\beta_g)B(y)$
with $\bar B(-\lambda)\ne0$. Thus $B(-\alpha_g)$ is a unit and
\[
A_n(-\alpha_g)=-(\alpha_g+\beta_g)\,B(-\alpha_g).\qedhere
\]
\end{proof}

\subsection{Proof of Theorem~A}\label{sec:A5}

\begin{proof}
By Lemmas~\ref{lem:split} and~\ref{lem:onefactor} only the factors $g\mid R_{p;m,n}$ contribute.
The factor at $g$ is $\cO_g/(\alpha_g+\beta_g)$.
Finiteness of the sandpile group implies $\alpha_g+\beta_g\ne0$, and its reduction is zero.
Thus $(\alpha_g+\beta_g)=p^{e_g}\cO_g$ with $1\le e_g<\infty$.
Since $\cO_g$ is free of rank $\deg g$ over $\Z_p$, this gives $\deg g$ cyclic factors of
order $p^{e_g}$. The three formulas follow from the decomposition and the squarefreeness
of $R_{p;m,n}$.
\end{proof}

In the terminology of Elsheikh and Giesbrecht \cite{EG}, \hyperref[thm:A]{Theorem~A} says
that, when $\bar A_m$ and $\bar A_n$ are squarefree, the $p$-adic valuations of the invariant
factors of $\Delta_{m,n}$ coincide with those of its eigenvalues $\alpha+\beta$.
For the $n$-cube and for Cartesian products of complete graphs see \cite{Bai,JNR}.

\section{The exceptional table (Theorem~B)}\label{sec:table}

Fix an odd prime $p$. When $p\nmid MN$, \hyperref[thm:A]{Theorem~A} reduces the calculation
to comparing two lifts of each common root. What happens to the lifts when we change the
rectangle? The root alone determines both lifts.
A single polynomial depending only on $p$ detects all roots at which the lifts agree modulo
$p^2$.

\subsection{Traces, parameters and a Frobenius lift}\label{sec:frob}

A \emph{parameter} of $\lambda\in\Fbar$ is a root $\zeta$ of $T^2-(2-\lambda)T+1$.
We call $\lambda=\theta(\zeta)=2-\zeta-\zeta^{-1}$ the \emph{trace} of $\zeta$ in the Laplacian
coordinate. It is $2$ minus the usual trace of $\operatorname{diag}(\zeta,\zeta^{-1})$.
A trace is \emph{allowed} if $\lambda\notin\{0,4,-4\}$.
A rectangle \emph{supports} $\lambda$ if $R_{p;m,n}(\lambda)=0$.

For which side parameters does $\lambda$ occur?
By Lemma~\ref{lem:separable}, the first boundary condition for an allowed trace when $p\nmid M$
is $\zeta^{2M}=1$. Let $a(\lambda)$ be the least positive integer $a$ with $\zeta^{2a}=1$,
and put $b(\lambda)=a(-\lambda)$ for the second boundary.
The parameters $\zeta,\zeta^{-1}$ have the same order $u(\lambda)$.
Writing $v(\lambda)=u(-\lambda)$, we have
\[
a(\lambda)=\frac{u(\lambda)}{\gcd(u(\lambda),2)},\qquad b(\lambda)=\frac{v(\lambda)}{\gcd(v(\lambda),2)}.
\]
Both periods are prime to $p$. For an allowed trace both are at least two, since neither
$\lambda$ nor $-\lambda$ has a parameter equal to $\pm1$.

To express powers of a parameter in the trace coordinate, define $V_j\in\Z[T]$ by
\[
V_0=2,\qquad V_1=T,\qquad V_{j+1}=TV_j-V_{j-1},
\]
so that $V_j(z+z^{-1})=z^j+z^{-j}$. These are the Dickson polynomials $D_j(T,1)$ of the first
kind with parameter $1$ \cite{LMT}, also called Vieta--Lucas polynomials.
For $j\ge1$ they are monic of degree $j$. We shall use the identities
\begin{equation}\label{eq:Vexplicit}
V_n(T)=\sum_{i=0}^{\lfloor n/2\rfloor}(-1)^i\,\frac{n}{n-i}\binom{n-i}{i}\,T^{n-2i}\quad(n\ge1),\qquad
V_a\circ V_b=V_{ab}\quad(a,b\ge0).
\end{equation}
The first is the explicit formula for Dickson polynomials \cite{LMT}.
The second follows from $V_a(z^b+z^{-b})=z^{ab}+z^{-ab}$, because $z+z^{-1}$ is transcendental
(Lemma~\ref{lem:laurent}(a)).

Let $T_j$ and $U_j$ be the Chebyshev polynomials of the first and second kinds.
For $t=\frac12(z+z^{-1})$ one has $T_j(t)=\frac12(z^j+z^{-j})$ and $U_j(t)=(z^{j+1}-z^{-j-1})/(z-z^{-1})=\Phi_{j+1}(z)$
\cite[(18.5.1), (18.5.2)]{DLMF}. Since $\theta(z)=2-2t$ and $t$ is transcendental, comparing
with Lemma~\ref{lem:laurent}(c) gives
\begin{equation}\label{eq:chebdict}
V_j(T)=2\,T_j(T/2),\qquad A_s(X)=(-1)^s\,U_s(1-X/2).
\end{equation}

The map $\zeta\mapsto\zeta^p$ acts on the trace by the polynomial
\[
F_p(X)=2-V_p(2-X)\in\Z[X].
\]

\begin{lemma}\label{lem:Fp}
\begin{enumerate}[label=\textup{(\alph*)},leftmargin=*]
\item $F_p$ is monic of degree $p$, and $F_p(X)\equiv X^p\pmod p$.
\item $F_p(\theta(z))=\theta(z^p)$ in $\Z[z^{\pm1}]$.
\item If $s\ge1$ and $p\nmid s+1$, then $A_s(X)$ divides $A_s(F_p(X))$ in $\Z[X]$.
\end{enumerate}
\end{lemma}

\begin{proof}
(a) $V_p$ is monic of degree $p$, and $p$ is odd, so $V_p(2-X)=-X^p+\cdots$ and $F_p$ is
monic. For $1\le i\le(p-1)/2$, the coefficient $\frac{p}{p-i}\binom{p-i}{i}=\frac pi\binom{p-i-1}{i-1}$
in~\eqref{eq:Vexplicit} is an integer divisible by $p$, since $V_p\in\Z[T]$ and $p\nmid i$.
So $V_p(T)\equiv T^p\pmod p$, the classical congruence for Dickson polynomials \cite{LMT}.
Hence $F_p(X)\equiv2-(2-X)^p\equiv X^p$, because $2^p\equiv2$.

(b) $2-\theta(z)=z+z^{-1}$ and $V_p(z+z^{-1})=z^p+z^{-p}$.

(c) Put $S=s+1$. By Lemma~\ref{lem:laurent}(c) the $s$ distinct roots of $A_s$ are $\theta(\zeta_j)=2-2\cos(\pi j/S)$
with $\zeta_j=e^{\pi\mathrm i j/S}$ and $1\le j\le s$.
Since $p\nmid 2S$, the map $\zeta\mapsto\zeta^p$ permutes the $2S$-th roots of unity other
than $\pm1$ and commutes with inversion. By (b), $F_p$ therefore permutes the roots of $A_s$.
Each root is simple, so $A_s(X)$ divides $A_s(F_p(X))$ over $\Q$.
The quotient has integer coefficients because $A_s$ is monic.
\end{proof}

\subsection{Canonical lifts and the contact depth}\label{sec:canonical}

\begin{lemma}[Canonical lifts]\label{lem:canonical}
Let $G\in\Z_p[x]$ be monic of degree $f\ge1$ with $\bar G$ irreducible in $\F_p[x]$, and
put $\cO=\Z_p[x]/(G)$. By Lemma~\ref{lem:unramified}, $\cO$ is a discrete valuation ring
with uniformizer $p$ and residue field $k=\cO/p\cO$ of degree $f$ over $\F_p$.
When $f=1$, $\cO\simeq\Z_p$.
\begin{enumerate}[label=\textup{(\alph*)},leftmargin=*]
\item For every $\lambda\in k$ there is a unique $\alpha_\cO(\lambda)\in\cO$ with reduction
$\lambda$ and $F_p^{\circ f}(\alpha_\cO(\lambda))=\alpha_\cO(\lambda)$.
\item $F_p(\alpha_\cO(\lambda))=\alpha_\cO(\lambda^p)$.
\item There is a ring endomorphism $\sigma$ of $\cO$ whose reduction is the Frobenius $c\mapsto c^p$
of $k$. For every such $\sigma$ and every $\lambda\in k$, one has $\sigma(\alpha_\cO(\lambda))=\alpha_\cO(\lambda^p)$.
\item Let $\iota\colon\cO\to\cO'$ be a ring homomorphism, where $\cO'=\Z_p[x]/(G')$ with
$G'\in\Z_p[x]$ monic and $\bar G'$ irreducible in $\F_p[x]$, and $k'=\cO'/p\cO'$.
Then $v_p(\iota(c))=v_p(c)$ for every $c\in\cO$, and $\iota(\alpha_\cO(\lambda))=\alpha_{\cO'}(\bar\iota(\lambda))$,
where $\bar\iota\colon k\to k'$ is the induced map.
\end{enumerate}
\end{lemma}

\begin{proof}
(a) By Lemma~\ref{lem:Fp}(a), $F_p^{\circ f}(X)-X$ reduces to $X^{p^f}-X$.
Every $\lambda\in k$ is a simple root of the latter, so Hensel's lemma gives the required
lift.

(b) $F_p(\alpha_\cO(\lambda))$ is fixed by $F_p^{\circ f}$, because $F_p^{\circ f}$ commutes
with $F_p$, and it reduces to $\lambda^p$. Apply the uniqueness in~(a).

(c) Let $\bar x$ denote the class of $x$ in $k$.
Then $\bar x^p$ is a simple root of $\bar G$, since $\bar G$ is separable over $\F_p$.
Hensel's lemma gives a root $\gamma$ of $G$ above $\bar x^p$.
Sending $x$ to $\gamma$ defines an endomorphism $\sigma$ of $\cO$ lifting Frobenius.
For any such $\sigma$, the element $\sigma(\alpha_\cO(\lambda))$ is fixed by $F_p^{\circ f}$
and reduces to $\lambda^p$. Apply~(a).

(d) The map $\iota$ preserves $p$ and sends units to units, so it preserves the valuation.
Since $\bar\iota$ embeds $k$ into $k'$, $f$ divides $f'=[k':\F_p]$.
Thus $\iota(\alpha_\cO(\lambda))$ is fixed by $F_p^{\circ f}$ and hence by $F_p^{\circ f'}$.
Its reduction is $\bar\iota(\lambda)$, so~(a) gives the result.
\end{proof}
For the rest of this section, choose the residue fields of our unramified coefficient rings
inside $\Fbar$. For $\lambda\in\Fbar$ we may take any such ring $\cO$ whose residue field
$k$ contains $\lambda$. Write $\alpha(\lambda)$ for $\alpha_\cO(\lambda)$ when the ring is
understood. These lifts are compatible with extension of $\cO$ by Lemma~\ref{lem:canonical}(d).
To compare two choices, take a monic lift $G_\lambda$ of the minimal polynomial of $\lambda$
over $\F_p$. By Hensel's lemma $\Z_p[x]/(G_\lambda)$ maps into each ring with $x$ reducing
to $\lambda$.

\begin{proposition}[Spectral roots are canonical lifts]\label{prop:spectralcanonical}
Let $s\ge1$ with $p\nmid s+1$. Every root $\alpha\in\cO$ of $A_s$ is the canonical lift of its reduction.
\end{proposition}

\begin{proof}
Write $\lambda=\bar\alpha$ and $f=[k:\F_p]$. By Lemma~\ref{lem:Fp}(a),(c), $F_p^{\circ f}(\alpha)$
is a root of $A_s$ reducing to $\lambda^{p^f}=\lambda$.
Since $\lambda$ is simple by Lemma~\ref{lem:separable}, Hensel's lemma gives $F_p^{\circ f}(\alpha)=\alpha$.
The assertion follows from Lemma~\ref{lem:canonical}(a).
\end{proof}

\begin{definition}[Contact depth]\label{def:depth}
The \emph{contact depth} of $\lambda\in\Fbar$ is
\[
e(\lambda)=v_p\bigl(\alpha(\lambda)+\alpha(-\lambda)\bigr)\in\{1,2,\dots\}\cup\{\infty\}.
\]
\end{definition}

The depth measures the contact of a torsion point with the curve $H=0$.
Indeed, let $\zeta,\xi$ be parameters of $\lambda,-\lambda$ and take a residue field of degree
$f$ containing both. Write $[\zeta],[\xi]$ for their Teichm\"uller lifts.
By Lemma~\ref{lem:Fp}(b),
\[
 F_p^{\circ f}\bigl(\theta([\zeta])\bigr)=\theta\bigl([\zeta]^{p^f}\bigr)=\theta([\zeta]).
\]
Uniqueness in Lemma~\ref{lem:canonical}(a) gives $\theta([\zeta])=\alpha(\lambda)$ and likewise
$\theta([\xi])=\alpha(-\lambda)$. Adding gives
\[
 e(\lambda)=v_p\bigl(H([\zeta],[\xi])\bigr).
\]

The two lifts in the definition have opposite residues, so $e(\lambda)\ge1$.
Symmetry gives $e(-\lambda)=e(\lambda)$. By Lemma~\ref{lem:canonical}(c),(d), Frobenius carries
their sum to $\alpha(\lambda^p)+\alpha(-\lambda^p)$ and preserves its valuation.
Hence $e(\lambda^p)=e(\lambda)$.

\begin{corollary}[Independence of the rectangle]\label{cor:independence}
Suppose $p\nmid MN$. Let $g\mid R_{p;m,n}$ and put $\lambda=\bar\alpha_g$.
Then $\alpha_g=\alpha_{\cO_g}(\lambda)$ and $\beta_g=\alpha_{\cO_g}(-\lambda)$, and hence
\[
e_g=e(\lambda).
\]
In particular, the Frobenius orbit of $\lambda$ determines $e_g$ on every such rectangle
supporting $\lambda$. Every allowed $\lambda$ has finite depth.
\end{corollary}

\begin{proof}
Apply Proposition~\ref{prop:spectralcanonical} to the roots $\alpha_g$ of $A_m$ and $\beta_g$
of $A_n$. For any allowed $\lambda$, take $M=a(\lambda)$ and $N=b(\lambda)$.
Then $p\nmid MN$ and the rectangle supports $\lambda$ by Lemma~\ref{lem:separable}.
\hyperref[thm:A]{Theorem~A} gives $e(\lambda)<\infty$.
\end{proof}

\begin{lemma}[Computing canonical lifts]\label{lem:precision}
Let $\cO=\Z_p[x]/(G)$, where $G\in\Z_p[x]$ is monic of degree $f$ and $\bar G$ is irreducible
in $\F_p[x]$, and let $k=\cO/p\cO$. If $c,c'\in\cO$ and $c\equiv c'\pmod p$, then $v_p(F_p(c)-F_p(c'))\ge v_p(c-c')+1$.
Consequently, if $c_0\in\cO$ reduces to $\lambda\in k$ and $c_{i+1}=F_p^{\circ f}(c_i)$,
then $c_i\equiv\alpha_\cO(\lambda)\pmod{p^{i+1}}$ for all $i\ge0$.
\end{lemma}

\begin{proof}
Write $F_p(X)=X^p+pA(X)$ with $A\in\Z[X]$. Then $c^p-c'^p=(c-c')\sum_{i=0}^{p-1}c^ic'^{p-1-i}$,
and the sum is congruent to $pc^{p-1}\equiv0$ modulo $p$.
Also $A(c)-A(c')$ is divisible by $c-c'$. This proves the inequality.
Since $F_p^{\circ f}(\alpha_\cO(\lambda))=\alpha_\cO(\lambda)$, the iteration gains at least
one power of $p$ at each step.
\end{proof}

\subsection{The table and the statement}\label{sec:Bstatement}

To compare $\alpha(-\lambda)$ with $-\alpha(\lambda)$, we measure the failure of $F_p$ to
commute with negation. Define $C_p$ by
\[
 pC_p(X)=F_p(X)+F_p(-X)=4-V_p(2-X)-V_p(2+X).
\]
Since $F_p(X)\equiv X^p\pmod p$ and $p$ is odd, $C_p$ has integer coefficients.
We shall see that $\bar C_p$ has degree $p-1$ and a root of high multiplicity at zero.
Write
\begin{equation}\label{eq:kp}
k_p=\begin{cases}(p+1)/2,&p\equiv3\pmod4,\\(p+3)/2,&p\equiv1\pmod4,\end{cases}\qquad
b_p=p-1-k_p=\begin{cases}(p-3)/2,&p\equiv3\pmod4,\\(p-5)/2,&p\equiv1\pmod4.\end{cases}
\end{equation}
Thus $k_p$ is the smallest even integer satisfying $k_p\ge(p+1)/2$.
It will be the multiplicity at zero, leaving at most $b_p$ distinct nonzero roots.

Let $E_p\in\F_p[X]$ be the monic squarefree polynomial whose roots are the allowed roots
of $\bar C_p$. We obtain it from the monic squarefree part of $\bar C_p$ by removing any
factors $X$, $X-4$ and $X+4$.

\Needspace{12\baselineskip}
\begin{definition}[The exceptional table]\label{def:table}
The table $\cE_p$ has one row for each distinct monic irreducible factor $g_j$ of $E_p$.
For a root $\lambda_j$ of $g_j$, the entries of the row are
\[
f_j=\deg g_j,\qquad a_j=a(\lambda_j),\qquad b_j=b(\lambda_j),\qquad e_j=e(\lambda_j).
\]
These entries are independent of the chosen root.
Frobenius raises the parameters to the $p$-th power, preserving their orders, and $e(\lambda_j^p)=e(\lambda_j)$.
Put
\begin{align*}
 J_p(M,N)&=\{j:a_j\mid M,\ b_j\mid N\},&
 s_p(M,N)&=\sum_{j\in J_p(M,N)}f_j.
\end{align*}
Let $\ell_p$ be the least common multiple of all $a_j$ and $b_j$, with $\ell_p=1$ for the empty table.
\end{definition}

\Needspace{17\baselineskip}
\begin{theorem}[Uniform exceptional table, Theorem~B]\label{thm:B}
Let $p$ be an odd prime.
\begin{enumerate}[label=\textup{(\alph*)},leftmargin=*]
\item The table is finite since $\sum_jf_j=\deg E_p\le b_p$.
Every row has $2\le e_j<\infty$ and $p\nmid a_jb_j$.
\item If $p\nmid MN$, then as abelian groups
\[
K_{m,n}(p)\simeq(\Z/p\Z)^{d_{p;m,n}-s_p(M,N)}\oplus\bigoplus_{j\in J_p(M,N)}\bigl(\Z/p^{e_j}\Z\bigr)^{f_j},
\]
where $d_{p;m,n}=\deg R_{p;m,n}$.
\item If $p\nmid MN$, then
\[
 pK_{m,n}(p)\simeq\bigoplus_{j\in J_p(M,N)}\bigl(\Z/p^{e_j-1}\Z\bigr)^{f_j}.
\]
Its isomorphism type as an abelian group depends only on $(M\bmod\ell_p,\,N\bmod\ell_p)$,
and its order is at most $p^{\sum_j f_j(e_j-1)}$.
Moreover $\exp K_{m,n}(p)$ divides $p^{\nu_p}$, where $\nu_p=\max(\{1\}\cup\{e_j\})$.
\item For every row, $e_jf_j\le v_p|K_{a_j-1,\,b_j-1}|<(a_j-1)(b_j-1)\log_p8$.
\end{enumerate}
\end{theorem}

Which traces have depth at least two? On which rectangles do they occur?
The polynomial $\bar C_p$ answers the first question.
The orders of the parameters answer the second.

\subsection{The depth criterion}\label{sec:depthcrit}

\begin{proposition}[Depth criterion]\label{prop:depth}
Let $\lambda\in\Fbar$ have finite depth and put $\alpha=\alpha(\lambda)$. Then
\[
e(\lambda)=1+v_p\bigl(C_p(\alpha)\bigr).
\]
In particular, for allowed $\lambda$ one has $e(\lambda)\ge2$ if and only if $\bar C_p(\lambda)=0$.
\end{proposition}

\begin{proof}
Put $\beta=\alpha(-\lambda)$, $\eta=\alpha+\beta$ and $e=v_p(\eta)<\infty$.
Since $\beta\equiv-\alpha\pmod{p^e}$ and $e\ge1$, Lemmas~\ref{lem:canonical} and~\ref{lem:precision}
give
\[
 \sigma(\eta)=F_p(\alpha)+F_p(\beta)\equiv F_p(\alpha)+F_p(-\alpha)
 =pC_p(\alpha)\pmod{p^{e+1}},
\]
where $\sigma$ lifts Frobenius. As $\sigma$ preserves the valuation, $v_p(pC_p(\alpha))=e$.
Every allowed trace has finite depth by Corollary~\ref{cor:independence}, so reduction modulo
$p$ gives the criterion.
\end{proof}

\subsection{The support criterion}\label{sec:support}

\begin{lemma}[Support criterion]\label{lem:support}
Let $\lambda\in\Fbar$ be allowed.
\begin{enumerate}[label=\textup{(\alph*)},leftmargin=*]
\item If $p\nmid M$, then $\lambda$ is a root of $\bar A_m$ if and only if $a(\lambda)\mid M$.
\item If $p\nmid MN$, the rectangle supports $\lambda$ if and only if $a(\lambda)\mid M$
and $b(\lambda)\mid N$.
\item If $p\nmid MN$, every trace supported by the rectangle is allowed.
\item The rectangle with $M=a(\lambda)$ and $N=b(\lambda)$ satisfies $p\nmid MN$ and supports $\lambda$.
\end{enumerate}
\end{lemma}

\begin{proof}
(a) For either parameter $\zeta$ of $\lambda$, we have $\zeta\ne\pm1$.
By Lemma~\ref{lem:separable}, $\bar A_m(\lambda)=0$ exactly when $\zeta^{2M}=1$, or equivalently
$a(\lambda)\mid M$.

(b) Apply (a) to $\lambda$ on the first path and $-\lambda$ on the second.

(c) By Lemma~\ref{lem:separable}, $\bar A_m(x)$ has no root at $0$ or $4$, and $\bar A_n(-x)$
has no root at $0$ or $-4$.

(d) Both periods are at least two and prime to $p$, so (b) applies.
\end{proof}

\subsection{The roots of \texorpdfstring{$\bar C_p$}{Cp mod p}}\label{sec:count}

\begin{lemma}[Coefficient formula]\label{lem:coeff}
For every $n\ge1$,
\begin{equation}\label{eq:coeff}
2-V_n(2-X)=\sum_{k=1}^n(-1)^{k-1}\frac nk\binom{n+k-1}{2k-1}X^k.
\end{equation}
Consequently
\begin{equation}\label{eq:Cpcoeff}
C_p(X)=-2\sum_{\substack{2\le k\le p-1\\k\text{ even}}}\frac1k\binom{p+k-1}{2k-1}X^k,
\end{equation}
and each number $k^{-1}\binom{p+k-1}{2k-1}$ occurring here is an integer.
\end{lemma}

\begin{proof}
Summing the recurrence for $V_n$ gives
\[
 \sum_{n\ge1}\bigl(2-V_n(2-X)\bigr)t^n
 =\frac{Xt(1+t)}{(1-t)((1-t)^2+Xt)}.
\]
For $k\ge1$ the coefficient of $X^k$ is $(-1)^{k-1}t^k(1+t)/(1-t)^{2k+1}$.
Its coefficient of $t^n$, for $n\ge k$, is
\[
 (-1)^{k-1}\left[\binom{n+k}{2k}+\binom{n+k-1}{2k}\right]
 =(-1)^{k-1}\frac nk\binom{n+k-1}{2k-1}.
\]
This proves~\eqref{eq:coeff}. For $n=p$, add the expansions at $X$ and $-X$ and divide by
$p$ to obtain~\eqref{eq:Cpcoeff}. Since $2-V_p(2-X)\in\Z[X]$, the coefficient $(p/k)\binom{p+k-1}{2k-1}$
is integral. For $1\le k<p$ we have $\gcd(p,k)=1$, so $k$ divides $\binom{p+k-1}{2k-1}$.
\end{proof}

\begin{corollary}\label{lem:Cp}
$C_p$ is an even polynomial in $\Z[X]$, divisible by $X^2$, of degree $p-1$ and with leading
coefficient $-4$.
\end{corollary}

\begin{proof}
By~\eqref{eq:Cpcoeff} the coefficients are integers, only the even powers $X^k$ with $2\le k\le p-1$
occur, and the coefficient of $X^{p-1}$ is $-2\cdot\frac1{p-1}\binom{2p-2}{2p-3}=-4$.
\end{proof}

\begin{proposition}[Multiplicity at zero]\label{prop:ordzero}
For even $k$ with $2\le k\le p-1$,
\[
v_p\Bigl(\frac1k\binom{p+k-1}{2k-1}\Bigr)=\begin{cases}1,&k\le(p-1)/2,\\0,&k\ge(p+1)/2.\end{cases}
\]
Consequently the multiplicity of $0$ as a root of $\bar C_p$ is $k_p$, and
\begin{equation}\label{eq:Cpbar}
\bar C_p(X)=-2\sum_{\substack{k_p\le k\le p-1\\k\text{ even}}}k^{-1}\binom{k-1}{p-k}X^k\qquad\text{in }\F_p[X].
\end{equation}
The polynomial $\bar C_p/X^{k_p}$ has degree $b_p$ and nonzero constant term.
\end{proposition}

\begin{proof}
In $\binom{p+k-1}{2k-1}=\frac{(p+k-1)!}{(2k-1)!\,(p-k)!}$ all factorial arguments are less
than $2p$. The numerator contains a single factor of $p$.
This factor cancels precisely when $2k-1\ge p$, since $p-k<p$.
As $p\nmid 2k$, the first coefficient in~\eqref{eq:Cpcoeff} nonzero modulo $p$ occurs at
$k=k_p$. For $k\ge(p+1)/2$, Lucas' congruence gives
\[
\binom{p+k-1}{2k-1}\equiv\binom{k-1}{2k-1-p}=\binom{k-1}{p-k}\pmod p,
\]
which proves~\eqref{eq:Cpbar} and the remaining assertions.
\end{proof}

\begin{corollary}[Degree bound]\label{cor:tablebound}
$\deg E_p\le b_p$. If $\bar C_p(4)=0$, then $\deg E_p\le b_p-2$. For $p=3$ and $p=5$, $E_p=1$.
\end{corollary}

\begin{proof}
By Proposition~\ref{prop:ordzero}, $\bar C_p$ has $b_p$ nonzero roots counted with multiplicity.
If $\bar C_p(4)=0$, evenness gives the two distinct roots $4$ and $-4$.
Removing both lowers the degree of the squarefree part of $\bar C_p/X^{k_p}$ by two.
Finally $b_3=b_5=0$.
\end{proof}

Put $h=(p-1)/2$.

\begin{proposition}\label{bp:prop:derivative}
In $\Z[X]$,
\[
F_p'(X)=p\,A_{p-1}(X),\qquad C_p'(X)=A_{p-1}(X)-A_{p-1}(-X).
\]
In $\F_p[X]$,
\[
\bar A_{p-1}(X)=\bigl(X(X-4)\bigr)^{h},\qquad\bar C_p'(X)=X^{h}\bigl((X-4)^{h}-(X+4)^{h}\bigr).
\]
\end{proposition}

\begin{proof}
Differentiate $V_p(z+z^{-1})=z^p+z^{-p}$ with respect to $z$. By Lemma~\ref{lem:laurent}(c),
\[
 F_p'(\theta(z))=V_p'(z+z^{-1})=p\,\Phi_p(z)=p\,A_{p-1}(\theta(z)).
\]
As $\theta(z)$ is transcendental, this proves the formula for $F_p'$.
Differentiating $pC_p(X)=F_p(X)+F_p(-X)$ gives the second identity.
Modulo $p$ we have $\Phi_p(z)=(z-z^{-1})^{p-1}$ and $(z-z^{-1})^2=\theta(z)(\theta(z)-4)$.
This gives the formulas over $\F_p$.
\end{proof}

\Needspace{10\baselineskip}
\begin{corollary}[Multiplicities]\label{bp:cor:mult}
Let $\lambda\in\Fbar$ be a root of $\bar C_p$.
\begin{enumerate}[label=\textup{(\alph*)},leftmargin=*]
\item The root $0$ has multiplicity $k_p$, as in Proposition~\ref{prop:ordzero}.
\item A root $\lambda\ne0$ has multiplicity at most $2$.
It is a double root if and only if $\lambda\in\F_p$ and $\lambda^2-16$ is a nonzero square
in $\F_p$.
\item Consequently $\pm4$ are at most simple roots, every root outside $\F_p$ is simple,
and all rows with $f_j\ge2$ come from simple roots.
\end{enumerate}
\end{corollary}

\begin{proof}
As $\deg\bar C_p=p-1<p$, differentiation lowers each positive root multiplicity by one.
By Proposition~\ref{bp:prop:derivative} we have $\bar C_p'=X^hB(X)$ with $B(X)=(X-4)^h-(X+4)^h$.
Neither $4$ nor $-4$ is a root of $B$. Elsewhere,
\[
 B(\lambda)=0\quad\Longleftrightarrow\quad c^h=1,\qquad
 c=\frac{\lambda-4}{\lambda+4}.
\]
The solutions of $c^h=1$ are precisely the nonzero squares of $\F_p$.
Each such $c\ne1$ gives one root $\lambda=4(1+c)/(1-c)$ of $B$, and $c(\lambda+4)^2=\lambda^2-16$.
These $h-1$ roots are simple since $B$ has degree $h-1$ and leading coefficient $-8h$.
This proves (b) and (c).

Finally $B(0)=4^h\bigl((-1)^h-1\bigr)$ vanishes exactly when $p\equiv1\pmod4$.
Thus $0$ has multiplicity $h$ or $h+1$ in $\bar C_p'$ according as $p\equiv3$ or $1\pmod4$.
Its multiplicity in $\bar C_p$ is therefore $k_p$.
\end{proof}

\subsection{Proof of Theorem~B}\label{sec:Bproof}

\begin{proof}
(a) The bound follows from Corollary~\ref{cor:tablebound}.
Each $\lambda_j$ is an allowed root of $\bar C_p$, so $2\le e_j<\infty$ by Proposition~\ref{prop:depth}
and Corollary~\ref{cor:independence}. The orders $u(\lambda_j)$ and $v(\lambda_j)$ are prime
to $p$, hence so is $a_jb_j$.

(b) Let $g$ be an irreducible factor of $R_{p;m,n}$ with root $\lambda$.
Since $p\nmid MN$, $\lambda$ is allowed by Lemma~\ref{lem:support}(c).
By Corollary~\ref{cor:independence} and Proposition~\ref{prop:depth},
\[
 e_g=e(\lambda)\ge2\quad\Longleftrightarrow\quad\bar C_p(\lambda)=0
 \quad\Longleftrightarrow\quad g\mid E_p.
\]
Conversely, a row $g_j$ of $\cE_p$ divides $R_{p;m,n}$ precisely when $a_j\mid M$ and $b_j\mid N$
by Lemma~\ref{lem:support}(b). In \hyperref[thm:A]{Theorem~A} these rows account for all
factors of order at least $p^2$. The remaining irreducible factors have total degree $d_{p;m,n}-s_p(M,N)$
and depth one.

(c) Multiplication by $p$ kills $(\Z/p\Z)^{d_{p;m,n}-s_p(M,N)}$ and maps $\Z/p^{e_j}\Z$ onto
$\Z/p^{e_j-1}\Z$. Since $a_j,b_j\mid\ell_p$, the set $J_p(M,N)$ depends only on $(M\bmod\ell_p,N\bmod\ell_p)$.
The two bounds follow from~(b).

(d) The $(a_j-1)\times(b_j-1)$ rectangle has both side parameters prime to $p$ and supports
$\lambda_j$ (Lemma~\ref{lem:support}(d)), so by~(b) $(\Z/p^{e_j}\Z)^{f_j}$ is a direct summand
of its $p$-primary part. By Corollary~\ref{cor:sandpile}, $|K_{m,n}|=\det\Delta_{m,n}$.
The eigenvalues of $D_s$ are the roots of $A_s$, namely $2-2\cos\frac{j\pi}{s+1}$ with $1\le j\le s$
(see the proof of Lemma~\ref{lem:Fp}(c)). These lie in $(0,4)$, so the eigenvalues of $\Delta_{m,n}=D_m\otimes I+I\otimes D_n$
lie in $(0,8)$, and $\det\Delta_{m,n}<8^{mn}$.
\end{proof}

\begin{corollary}[The least modulus]\label{cor:leastmod}
The least positive common modulus determining the order of $pK_{m,n}(p)$ for $p\nmid MN$
is $\ell_p$. The upper bound for this order in \hyperref[thm:B]{Theorem~B}(c) is attained
precisely when $\ell_p\mid M$ and $\ell_p\mid N$.
\end{corollary}

\begin{proof}
By \hyperref[thm:B]{Theorem~B}(c), $|pK_{m,n}(p)|=p^{\sum_{j\in J_p(M,N)}f_j(e_j-1)}$.
Every summand is positive, so equality in the bound holds precisely when every row occurs.
Since $\bar C_p$ is even, negation permutes the rows and interchanges $a$ and $b$.
Thus $\operatorname{lcm}_j a_j=\operatorname{lcm}_j b_j=\ell_p$, and the equality condition
is $\ell_p\mid M$ and $\ell_p\mid N$.

Suppose that the residues of $M,N$ modulo $q$ also determine the order.
Take $M=N=2\ell_p$ and replace $M$ by $M+pq$. Both pairs of side parameters remain prime
to $p$ and have the same residues modulo $q$, so the second rectangle also attains the bound.
Thus $\ell_p\mid M+pq$, whence $\ell_p\mid pq$.
Since $p\nmid\ell_p$, we obtain $\ell_p\mid q$.
\end{proof}

\subsection{Examples}\label{sec:Bexamples}

\begin{example}[The table for $p=7$]\label{ex:table7}
Here $k_7=4$ and $b_7=2$. By~\eqref{eq:Cpcoeff}, $C_7(X)=-56X^2-60X^4-4X^6$, so $\bar C_7=3X^4(X^2+1)$.
Since $-1$ is not a square modulo $7$ and $4^2+1\not\equiv0$, we get $E_7=X^2+1$.
This is a single row with $f_1=2$ and $\lambda_1=i\in\F_{49}$.

Let $\zeta$ be a parameter of $i$, hence a root of $T^2-(2-i)T+1$.
The discriminant $-1-4i$ has norm $17\equiv3$, which is not a square modulo~$7$.
So the parameters lie in $\F_{7^4}\setminus\F_{49}$, and $\zeta^{49}=\zeta^{-1}$.
Hence $u(i)\mid50$ and $a(i)\in\{5,25\}$. Since $A_4=x^4-8x^3+21x^2-20x+5$ gives $\bar A_4(i)=-1+2i\ne0$,
Lemma~\ref{lem:support}(a) excludes $a(i)=5$. So $a_1=25$, and $b_1=a(-i)=a(i^7)=25$.

In $\cO=\Z_7[i]$, two iterations of $F_7$ give $F_7(i)=-169i$ and $F_7^{\circ2}(i)\equiv245+120i\pmod{7^3}$.
Since $i\equiv\alpha_\cO(i)\pmod7$ and $F_7^{\circ2}(\alpha_\cO(i))=\alpha_\cO(i)$, two applications
of the inequality in Lemma~\ref{lem:precision} show that this is $\alpha_\cO(i)$ modulo $7^3$.
The automorphism $i\mapsto-i$ reduces to the Frobenius of $\F_{49}$, so $\alpha_\cO(-i)\equiv245-120i$
by Lemma~\ref{lem:canonical}(c). Hence $\alpha_\cO(i)+\alpha_\cO(-i)\equiv3\cdot7^2\pmod{7^3}$,
and $e_1=2$. Thus $\ell_7=25$, and for every rectangle with $7\nmid MN$,
\[
K_{m,n}(7)\simeq\begin{cases}(\Z/7\Z)^{d_{7;m,n}-2}\oplus(\Z/49\Z)^2,&\text{if }25\mid M\text{ and }25\mid N,\\(\Z/7\Z)^{d_{7;m,n}},&\text{otherwise.}\end{cases}
\]
For instance, $d_{7;24,24}=d_{7;24,23}=12$, so $K_{24,24}(7)\simeq(\Z/7\Z)^{10}\oplus(\Z/49\Z)^2$,
while $K_{24,23}(7)\simeq(\Z/7\Z)^{12}$. A Smith normal form computation confirms both.
\end{example}

\begin{example}[The lifts at $p=31$]\label{bp:ex:47}
For the first two rectangles in the introduction, taking gcds modulo $31$ gives
\[
 R_{31;4,3}=x-21,\qquad R_{31;4,7}=(x-21)(x-15).
\]
Let $u$ and $v$ be the roots of $A_4(x)$ and $A_7(-x)$ in $\Z_{31}$ above the same trace
$\lambda$. The table gives their least nonnegative residues at the first power of $31$ for
which they differ.
\begin{center}
\begin{tabular}{@{}rrrrl@{}}
\toprule
$\lambda$ & Modulus & $u$ & $v$ & Absolute difference of residues\\
\midrule
$21$ & $31^2$ & $765$ & $114$ & $651=21\cdot31$\\
$15$ & $31^3$ & $11{,}733$ & $27{,}109$ & $15{,}376=16\cdot31^2$\\
\bottomrule
\end{tabular}
\end{center}
Thus $e(21)=1$ and $e(15)=2$. The periods $(a,b)$ are $(5,4)$ and $(5,8)$, respectively,
by Lemma~\ref{lem:support}. Of these two traces, only $15$ gives a row of $\cE_{31}$, namely
$X+16$. \hyperref[thm:B]{Theorem~B} gives
\[
 K_{4,3}(31)\simeq\Z/31\Z,\qquad K_{4,7}(31)\simeq\Z/31\Z\oplus\Z/31^2\Z.
\]
\end{example}

\begin{remark}[Compatibility with sandpile monomorphisms]\label{rem:limits}
For $k,l\ge1$ put $\widetilde M=kM$, $\widetilde N=lN$, $\widetilde m=\widetilde M-1$ and
$\widetilde n=\widetilde N-1$. By reflecting the rectangle, Shkolnikov \cite[Section~3]{Shk}
constructs homomorphisms
\[
 \iota\colon K_{m,n}\longrightarrow K_{\widetilde m,\widetilde n},
 \qquad \pi\colon K_{\widetilde m,\widetilde n}\longrightarrow K_{m,n},
 \qquad \pi\circ\iota=kl\,\mathrm{id}
\]
(see also \cite{LS}). Fix an odd prime $p$. When $k$ and $l$ are powers of $p$ and $p\nmid MN$,
\hyperref[thm:D]{Theorem~D}(a) identifies both $\ker\pi$ and $\operatorname{im}\iota$ on
the $p$-primary parts.

If $p\nmid\widetilde M\widetilde N$, then $p\nmid kl$, so $(kl)^{-1}\pi$ splits $\iota$ on
the $p$-primary parts. \hyperref[thm:B]{Theorem~B} explains how the elementary divisors persist.
Every trace supported on the smaller rectangle occurs on the larger one by Lemma~\ref{lem:support}(b),
with unchanged depth by Corollary~\ref{cor:independence}.
Thus $R_{p;m,n}\mid R_{p;\widetilde m,\widetilde n}$ and $J_p(M,N)\subseteq J_p(\widetilde M,\widetilde N)$.

\hyperref[thm:B]{Theorem~B}(c) also restricts where a class of large order can occur.
On every rectangle with $p\nmid MN$, the exponent of $K_{m,n}(p)$ divides $p^{\nu_p}$.
In the direct limit along the maps $\iota$, the order of each class divides the order of
every representative. Hence a class whose order is divisible by $p^{\nu_p+1}$ can be represented
only on rectangles with $p\mid MN$.
\end{remark}

\section{Repetition in one direction (Theorem~C)}\label{sec:C}

Suppose $p$ is odd and $p\nmid MN'$. Keep $M$ fixed and replace $N'$ by $N=p^kN'$ with $k\ge0$.
Each cyclic factor in the $p$-primary part of the smaller rectangle reappears with its order
multiplied by $p^k$. Only the trace $-4$ can supply a further summand.

Put $n'=N'-1$, allowing $n'=0$ with $A_0=1$. For each monic irreducible factor $g$ of $R_{p;m,n'}$,
let $e_g$ be the contact depth of any root of $g$.
By Corollary~\ref{cor:independence}, this is the exponent in \hyperref[thm:A]{Theorem~A}
for the $m\times n'$ rectangle. The condition for the extra summand comes from the identity
$A_m(-4)=(-1)^mU_m(3)$ in~\eqref{eq:chebdict}.

\Needspace{8\baselineskip}
\begin{theorem}[Law of repetition, Theorem~C]\label{thm:C}
Let $p$ be an odd prime with $p\nmid M$, and let $N=p^{k}N'$ with $p\nmid N'$ and $k\ge0$.
Then there is an isomorphism of abelian groups
\[
K_{m,n}(p)\ \simeq\ \bigoplus_{g\mid R_{p;m,n'}}\bigl(\Z/p^{\,e_g+k}\Z\bigr)^{\deg g}\ \oplus\ \bigl(\Z/p^{k}\Z\bigr)^{\epsilon_{-4}},
\]
where $\epsilon_{-4}=1$ if $p\mid U_m(3)$ and $\epsilon_{-4}=0$ otherwise.
The last summand is trivial for $k=0$.
\end{theorem}

The values of $U_m(3)$, starting at $m=0$, are $1,6,35,204,1189,\dots$.
For $m=1$ the group $K_{1,n}\simeq\Z/U_n(2)\Z$ is cyclic, and \hyperref[thm:C]{Theorem~C}
gives the classical law of repetition for the Lucas sequence $U_{N-1}(2)$.

For $m=2$ and $p$ odd, the two roots $1$ and $3$ of $A_2$ give the summands $\Z_p/(\Fib_{2N})$
and $\Z_p/(U_n(5/2))$, respectively (Proposition~\ref{prop:strip}).
For $p\ne3$ the theorem describes repetition in both sequences.
Since $U_2(3)=35$, only $5$ and $7$ can give an extra factor.
The trace $-4$ is $1$ modulo $5$ and $3$ modulo $7$.
Thus for $k>0$ the extra factor comes from the Fibonacci summand at $5$ and from the $U_n(5/2)$
summand at $7$.

\subsection{Path polynomials when \texorpdfstring{$p$}{p} divides \texorpdfstring{$s+1$}{s+1}}

Write $h=(p-1)/2$ and let $F_p^{\circ i}$ denote the $i$-th iterate of $F_p$.
By Lemma~\ref{lem:Fp}(b), $F_p^{\circ i}(\theta(z))=\theta(z^{p^i})$.
Recall that $\Phi_k(z)=(z^k-z^{-k})/(z-z^{-1})=(-1)^{k-1}A_{k-1}(\theta(z))$ by Lemma~\ref{lem:laurent}(c).

\begin{lemma}\label{lem:pathwild}
Let $l\ge0$ and $T\ge1$ be integers.
\begin{enumerate}[label=\textup{(\alph*)},leftmargin=*]
\item $A_{p^lT-1}(X)=A_{T-1}\bigl(F_p^{\circ l}(X)\bigr)\,A_{p^l-1}(X)$.
In particular $A_{p^l-1}(X)=\prod_{i=0}^{l-1}A_{p-1}\bigl(F_p^{\circ i}(X)\bigr)$.
\item $\bar A_{p^l-1}(X)=\bigl(X(X-4)\bigr)^{(p^l-1)/2}$ in $\F_p[X]$.
Hence $\bar A_{p^lT-1}(X)=\bar A_{T-1}(X)^{p^l}\bigl(X(X-4)\bigr)^{(p^l-1)/2}$.
\item $A_s(4-X)=(-1)^sA_s(X)$ and $A_s(0)=(-1)^s(s+1)$ for $s\ge0$, and $F_p(4-X)=4-F_p(X)$.
\item $F_p'(X)=p\,A_{p-1}(X)$.
\item Let $p\ge5$, let $\mathcal A$ be a commutative ring and $v\in p\mathcal A$.
Then $A_{p^l-1}(v)\in p^{\,l}(1+p\mathcal A)$.
\end{enumerate}
\end{lemma}

\begin{proof}
(a) In $\Phi_{p^lT}(z)=\Phi_T(z^{p^l})\,\Phi_{p^l}(z)$, express each factor in terms of the
path polynomials. Since $p^l$ is odd, the signs cancel and we obtain the first identity at
$X=\theta(z)$. This proves it in $\Z[X]$, since $\theta(z)$ is transcendental over $\Q$.
Taking $T=p$ and iterating gives the product.

(b) For $l=1$ the first formula is Proposition~\ref{bp:prop:derivative}.
For general $l$, apply this case to the product in (a).
Since $F_p^{\circ i}(X)\equiv X^{p^i}\pmod p$, its $i$-th factor reduces to $\bigl(X(X-4)\bigr)^{hp^i}$.
The sum of the exponents is $(p^l-1)/2$, also for the empty product.
The second formula follows from (a) and $F_p^{\circ l}(X)\equiv X^{p^l}\pmod p$.

(c) Since $\theta(-z)=4-\theta(z)$ and $\Phi_k(-z)=(-1)^{k-1}\Phi_k(z)$ for $k\ge1$, Lemma~\ref{lem:laurent}(c)
gives $A_s(4-\theta(z))=(-1)^sA_s(\theta(z))$. Also $A_s(\theta(1))=(-1)^s\Phi_{s+1}(1)=(-1)^s(s+1)$,
and $F_p(\theta(-z))=\theta(-z^p)=4-\theta(z^p)$ because $p$ is odd.

(d) This is Proposition~\ref{bp:prop:derivative}.

(e) Since $F_p(0)=0$, $F_p$ maps $p\mathcal A$ to itself.
By (a) it suffices to treat $l=1$. By (c), $A_{p-1}(0)=p$, and by (b) the coefficient of
$X$ in $A_{p-1}$ is divisible by $p$, because $h\ge2$.
Thus the nonconstant terms at $v$ lie in $p^2\mathcal A$, giving $A_{p-1}(v)\in p(1+p\mathcal A)$.
\end{proof}

\begin{lemma}[Change of valuation under $F_p$]\label{lem:gain}
Let $\cO$ be as in Lemma~\ref{lem:canonical}, and let $c\neq c'$ in $\cO$ with $c\equiv c'\pmod p$
and $\bar c\notin\{0,4\}$. Then $v_p\bigl(F_p(c)-F_p(c')\bigr)=v_p(c-c')+1$.
\end{lemma}

\begin{proof}
Put $d=c-c'$ and $a=v_p(d)\ge1$. The linear term $F_p'(c')d$ in $F_p(c'+d)-F_p(c')$ has valuation
$a+1$, since $F_p'(c')=pA_{p-1}(c')$ and $\bar A_{p-1}(\bar c)=(\bar c(\bar c-4))^h\ne0$.
Now $F_p(c'+Y)\equiv c'^p+Y^p\pmod p$, so the terms of degrees $2,\ldots,p-1$ at $Y=d$ have
valuation at least $1+2a$, and the last term $d^p$ has valuation $pa$.
Both bounds are at least $a+2$.
\end{proof}

\subsection{Proof of Theorem~C}

\begin{proof}[Factorisation]
Since $p\nmid M$, the polynomial $\bar A_m$ is squarefree.
By Lemmas~\ref{lem:split} and~\ref{lem:unramified}, each monic irreducible $g\mid\bar A_m$
contributes $\deg g$ cyclic factors of order $p^{v_g}$, where $v_g=v_p(A_n(-\alpha_g))$ is
finite and we omit trivial factors. Fix $g$ and put $\lambda=\bar\alpha_g$.
Then $\lambda\notin\{0,4\}$ by Lemma~\ref{lem:separable}, and $\alpha_g=\alpha_{\cO_g}(\lambda)$
by Proposition~\ref{prop:spectralcanonical}. Lemma~\ref{lem:pathwild}(a) gives
\begin{equation}\label{eq:Cfactor}
A_n(-\alpha_g)=A_{n'}\bigl(F_p^{\circ k}(-\alpha_g)\bigr)\cdot A_{p^k-1}(-\alpha_g).
\end{equation}
The first factor reduces to $\bar A_{n'}(-\lambda)^{p^k}$, so it vanishes modulo $p$ precisely
when $g\mid R_{p;m,n'}$. The second equals $1$ for $k=0$.
For $k>0$ it reduces to $(\lambda(\lambda+4))^{(p^k-1)/2}$ and vanishes modulo $p$ precisely
when $\lambda=-4$. These cases are disjoint, since $A_{n'}(4)=N'$ is a unit.
In every other case $v_g=0$.

\emph{Roots of the reduced rectangle.} Suppose $g\mid R_{p;m,n'}$ and put $\beta=\alpha_{\cO_g}(-\lambda)$.
Then $e_g=v_p(\alpha_g+\beta)<\infty$ by Corollary~\ref{cor:independence}.
The root $(-\lambda)^{p^k}$ of $\bar A_{n'}$ is simple, and its lift to a root of $A_{n'}$
is $F_p^{\circ k}(\beta)$ by Proposition~\ref{prop:spectralcanonical} and Lemma~\ref{lem:canonical}(b).
At $F_p^{\circ k}(-\alpha_g)$ the remaining factor of $A_{n'}$ is a unit, as in Lemma~\ref{lem:onefactor}(b).
Thus~\eqref{eq:Cfactor} gives
\[
v_g=v_p\bigl(F_p^{\circ k}(-\alpha_g)-F_p^{\circ k}(\beta)\bigr).
\]
The two arguments $-\alpha_g$ and $\beta$ lift the same residue $-\lambda\notin\{0,4\}$.
Their successive images lift $(-\lambda)^{p^i}$, still outside $\{0,4\}$.
Each application of $F_p$ therefore increases the valuation of their difference by one (Lemma~\ref{lem:gain}),
giving $v_g=e_g+k$.

\emph{The trace $-4$.} Suppose $k>0$. The trace occurs exactly when $p\mid U_m(3)$, and then
$g=x+4$ and $\cO_g=\Z_p$. Only the second factor in~\eqref{eq:Cfactor} contributes.
Since $p^k-1$ is even, Lemma~\ref{lem:pathwild}(c) gives
\[
A_{p^k-1}(-\alpha_g)=A_{p^k-1}(y_0),\qquad y_0=4+\alpha_g\in p\Z_p .
\]
For $p\ge5$ we have $v_g=k$ by Lemma~\ref{lem:pathwild}(e).
At $p=3$ we have $-4\equiv2$. Since $A_m(2)=(-1)^mU_m(0)$ is $0$ for odd $m$ and $\pm1$ for
even $m$, the congruence $A_m(2)\equiv0\pmod3$ implies $A_m(2)=0$ over $\Z$.
Uniqueness of the lift gives $\alpha_g=2$, whence $y_0=6$.
Now $A_2(X)=(X-1)(X-3)$ and $F_3(X)=X(X-3)^2$, so $A_2(6)=15$ and $F_3(6)=54$.
Every subsequent iterate lies in $27\Z_3$, where $A_2(v)\equiv3\pmod9$.
Thus each of the $k$ factors in $A_{3^k-1}(6)=\prod_{i=0}^{k-1}A_2(F_3^{\circ i}(6))$ has
valuation one, giving $v_g=k$ also at $3$.
\end{proof}

\section{All rectangles (Theorem~D)}\label{sec:wild}

Fix an odd prime $p$. Write
\begin{equation}\label{eq:wildsetup}
M=p^{\,j}M',\qquad N=p^{\,k}N',\qquad p\nmid M'N',\qquad m'=M'-1,\quad n'=N'-1.
\end{equation}
Put $s=j+k$, $K=K_{m,n}(p)$ and $K'=K_{m',n'}(p)$.
Call $m'\times n'$ the \emph{reduced rectangle} and set $K'=0$ when $m'n'=0$, in agreement
with $A_0=1$. Write $K[p^s]=\{a\in K:p^sa=0\}$.

For $d\mid L$, fold the path of $L-1$ vertices at the multiples of $d$.
At each fold we reverse direction and change sign.
The vertices on the folds map to zero. More precisely, let $r$ be the least nonnegative residue
of $i$ modulo $2d$. The folding map $P_{L,d}\colon\Z^{L-1}\to\Z^{d-1}$ is given by
\[
 P_{L,d}e_i=
 \begin{cases}
  e_r & 0<r<d,\\
  0 & r=0\text{ or }r=d,\\
  -e_{2d-r} & d<r<2d.
 \end{cases}
\]
On the rectangle put $P=P_{M,M'}\otimes P_{N,N'}$.
Its transpose is the signed reflection of Remark~\ref{rem:limits}.
The rows of $P$ have disjoint supports, and each has $p^s$ entries equal to $1$ or $-1$,
one in each copy of the reduced rectangle. Hence $PP^{\mathsf T}=p^s I$.

\emph{Folding a square at $3$.} Take $M=N=15$, so $j=k=1$.
The $14\times14$ square folds onto a $4\times4$ square.
On each path the vertices at $5$ and $10$ disappear, and the middle block runs backwards
with a minus sign.
\begin{center}
\setlength{\tabcolsep}{4.2pt}
\begin{tabular}{@{}l*{14}{c}@{}}
\toprule
$i$ & $1$ & $2$ & $3$ & $4$ & $5$ & $6$ & $7$ & $8$ & $9$ & $10$ & $11$ & $12$ & $13$ & $14$\\
\cmidrule(lr){2-5}\cmidrule(lr){7-10}\cmidrule(lr){12-15}
$P_{15,5}e_i$ & $e_1$ & $e_2$ & $e_3$ & $e_4$ & $0$ & $-e_4$ & $-e_3$ & $-e_2$ & $-e_1$ & $0$ & $e_1$ & $e_2$ & $e_3$ & $e_4$\\
\bottomrule
\end{tabular}
\end{center}
On the smaller square, $\gcd(\bar A_4(x),\bar A_4(-x))=x^2+1$ over $\F_3$.
The exceptional table at $3$ is empty, so $K_{4,4}(3)\simeq(\Z/3\Z)^2$ by \hyperref[thm:B]{Theorem~B}.
The next theorem gives
\[
 K_{14,14}(3)\simeq(\Z/27\Z)^2\oplus(\Z/3\Z)^5.
\]
Part~(a) accounts for the two factors of order $27$.
Modulo the classes killed by $9$, each has order $3$.
Part~(b) counts the five factors that disappear.

\Needspace{.89\textheight}
\begin{theorem}[All rectangles, Theorem~D]\label{thm:D}
Let $m,n\ge1$ and use the notation of~\eqref{eq:wildsetup}.

\smallskip
\noindent\textup{(a) \textbf{The canonical quotient.}} Folding onto the reduced rectangle
induces the surjective ring homomorphism $\pi\colon K\to K'$ given in~\eqref{eq:completion}
by $x\mapsto x$. Its kernel is
\[
  \ker\pi=\bigl(A_{m'}(x),A_{n'}(-x)\bigr)K=K[p^s].
\]
Thus $K/K[p^s]\simeq K'$ as rings. Multiplication by $p^s$ induces the $K$-module isomorphism
\[
 K'\xrightarrow{\ \sim\ }p^sK,\qquad \pi(a)\longmapsto p^sa,
\]
where $K$ acts on $K'$ through $\pi$. The adjoint of folding is signed reflection $\iota\colon K'\to K$,
and its image is $p^sK$.

\smallskip
\noindent\textup{(b) \textbf{The elementary divisors.}} A cyclic summand of order $p^a$ survives
the quotient by $K[p^s]$ precisely when $a>s$. Its image then has order $p^{a-s}$.
Thus part~\textup{(a)} determines every elementary divisor of order greater than $p^s$.
These form the first sum below. For $s>0$ it remains to give the multiplicities of $p,p^2,\ldots,p^s$.

Put $\varkappa=\min(j,k)$, $h=(p-1)/2$ and
\[
 R'=R_{p;m',n'}=\gcd\bigl(\bar A_{m'}(x),\bar A_{n'}(-x)\bigr),\qquad d'=\deg R'.
\]
Every root of $R'$ is a simple root and an allowed trace.
For each monic irreducible $g\mid R'$ write $e_g$ for the contact depth of any root of $g$.
Let $\rho$ count the roots $\lambda\in\F_p$ of $R'$ for which $\lambda^2-16$ is a nonzero
square in $\F_p$. Write
\[
 \delta_p=\mathbf{1}_{p\equiv1\bmod 4},\qquad
 \epsilon_4=\mathbf{1}_{p\mid U_{n'}(3)},\qquad
 \epsilon_{-4}=\mathbf{1}_{p\mid U_{m'}(3)},
\]
where $\mathbf{1}_P$ is $1$ if $P$ holds and $0$ otherwise. As an abelian group,
\begin{align*}
K\ \simeq\ {}&\bigoplus_{g\mid R'}\bigl(\Z/p^{\,e_g+s}\Z\bigr)^{\deg g}
\ \oplus\ \bigoplus_{i=1}^{\varkappa}\Bigl[\bigl(\Z/p^{\,s+2-2i}\Z\bigr)^{q_i}\oplus\bigl(\Z/p^{\,s+1-2i}\Z\bigr)^{q_i'}\Bigr]\\
&\oplus\ \bigl(\Z/p^{\,|j-k|}\Z\bigr)^{\epsilon^{*}(p^{\varkappa}+1)/2},
\end{align*}
where, with $c=\epsilon_4+\epsilon_{-4}\in\{0,1,2\}$,
\begin{align*}
q_i&=(\rho+\delta_p)\,p^{\,i-1}+c\,\frac{p^{\,i-1}+1}{2},\\
q_i'&=\bigl((p-1)d'-\rho+h-\delta_p\bigr)\,p^{\,i-1}+c\,\frac{(p-2)p^{\,i-1}-1}{2},
\end{align*}
and $\epsilon^{*}=\epsilon_4$ if $j>k$, $\epsilon^{*}=\epsilon_{-4}$ if $j<k$, and $\epsilon^{*}=0$
if $j=k$. The middle sum is empty when $\varkappa=0$.
\end{theorem}

\emph{The first sum.} By Lemma~\ref{lem:separable}, \hyperref[thm:A]{Theorem~A} and Corollary~\ref{cor:independence},
the additive group of $K'$ is $\bigoplus_{g\mid R'}(\Z/p^{e_g}\Z)^{\deg g}$, with the empty
sum when $m'n'=0$. \hyperref[thm:B]{Theorem~B} gives the depths $e_g>1$ from the table $\cE_p$.
When $j=k=0$ the formula in~\textup{(b)} reduces to \hyperref[thm:A]{Theorem~A}, and when
$j=0$ it gives \hyperref[thm:C]{Theorem~C}.

For the $14\times14$ square above, $d'=2$ and $\rho=\delta_3=0$.
Since $U_4(3)=1189$ is prime to $3$, we have $c=0$.
The formulas give $q_1=0$ and $q'_1=2\cdot2+1=5$.

\Needspace{16\baselineskip}
\begin{corollary}[Squares]\label{cor:squares}
Let $N=p^kN'$ with $p\nmid N'$ and $k\ge1$, and put $n=N-1$, $n'=N'-1$. Then
\[
K_{n,n}(p)\ \simeq\ \bigoplus_{g\mid R_{p;n',n'}}\bigl(\Z/p^{\,e_g+2k}\Z\bigr)^{\deg g}\ \oplus\ \bigoplus_{i=1}^{k}\Bigl[\bigl(\Z/p^{\,2k+2-2i}\Z\bigr)^{q_i}\oplus\bigl(\Z/p^{\,2k+1-2i}\Z\bigr)^{q_i'}\Bigr],
\]
with $q_i,q_i'$ as in \hyperref[thm:D]{Theorem~D} and $c=2$ or $c=0$ according as $p$ divides
$U_{n'}(3)$ or not. In particular, for $N=p^k$,
\[
K_{p^k-1,p^k-1}(p)\ \simeq\
\begin{cases}
\displaystyle\bigoplus_{i=1}^{k}\bigl(\Z/p^{\,2k+1-2i}\Z\bigr)^{h\,p^{i-1}},&p\equiv3\pmod4,\\[2ex]
\displaystyle\bigoplus_{i=1}^{k}\Bigl[\bigl(\Z/p^{\,2k+2-2i}\Z\bigr)^{p^{i-1}}\oplus\bigl(\Z/p^{\,2k+1-2i}\Z\bigr)^{(h-1)p^{i-1}}\Bigr],&p\equiv1\pmod4.
\end{cases}
\]
\end{corollary}

\begin{proof}
Here $j=k=\varkappa$ and $m'=n'$, so $\epsilon^*=0$ and $\epsilon_4=\epsilon_{-4}$.
If $N=p^k$, then $n'=0$, $A_0=1$ and $U_0(3)=1$.
Thus $R'=1$ and $d'=\rho=c=0$, leaving $q_i=\delta_p\,p^{\,i-1}$ and $q_i'=(h-\delta_p)\,p^{\,i-1}$.
\end{proof}

We checked \hyperref[thm:D]{Theorem~D}(b) against Smith normal forms computed from~\eqref{eq:introring}
for $27{,}361$ pairs $(m\times n,p)$ and for larger examples such as $K_{1224,1224}(7)$.
In both tests $2\le M\le N$, and we counted each pair only once.
For $p\mid MN$ we took $p\in\{3,5,7,11,13\}$ and $N\le150$.
For $p\mid\gcd(M,N)$ we took $N\le330$ at $3$, $N\le400$ at primes from $5$ to $19$, and
$N\le500$ at $23$.

To prove part~(b) we begin with the common roots of the two boundary polynomials modulo $p$.
At each root a change of variable gives a quotient of a cyclic group ring.
Section~\ref{sec:smith} gives the common Smith form calculation, and Section~\ref{sec:proofD}
collects the multiplicities. The boundary traces at $3$ require a separate argument in Section~\ref{sec:D3}.
We then use the same local rings to identify the kernel of folding in Section~\ref{sec:reduced}.

\subsection{The common roots}\label{sec:D1}

Let $W$ be the ring of integers of a finite unramified extension of $\Q_p$, with residue
field $\mathbb F$ and Frobenius automorphism $\sigma$.
Its uniformizer is $p$. We write $[\cdot]$ for Teichm\"uller lifts.

For a finite $W$-module $T\simeq\bigoplus_i W/p^{c_i}W$ with $c_i\ge1$, the \emph{Smith exponents}
of $T$ are the integers $c_i$ counted with multiplicity.
They are unchanged by extension to a larger unramified coefficient ring.
For an endomorphism $\Theta$ of a free $W$-module of rank $d$ with finite cokernel, we include
zeros to obtain $d$ exponents $c_1\ge\dots\ge c_d\ge0$.
Thus the cokernel and $d$ determine the list. Multiplication of $\Theta$ by $p^a$ increases
every entry by $a$. We write $c^{(n)}$ for $n$ copies of $c$.

Write $\cK=\Z_p[x]/(A_m(x),A_n(-x))\simeq K$ by~\eqref{eq:completion}.
For each common root $\lambda\in\Fbar$ of $\bar A_m(x)$ and $\bar A_n(-x)$, choose $W$ with
$\lambda\in\mathbb F$ and $a\in W$ lifting $\lambda$, and put
\[
\cK_\lambda=W[[x-a]]\big/\bigl(A_m(x),A_n(-x)\bigr).
\]

\begin{lemma}\label{lem:localdec}
The Smith exponents of $K_{m,n}(p)$ form the multiset union of the Smith exponents of the
$\cK_\lambda$, where $\lambda$ runs through the common roots of $\bar A_m(x)$ and $\bar A_n(-x)$
in $\Fbar$. Besides the roots of $R'$, the only possible common roots are
\[
\begin{array}{c@{\qquad}l}
 0 & \text{if }j,k\ge1,\\
 4 & \text{if }j\ge1\text{ and }\epsilon_4=1,\\
 -4 & \text{if }k\ge1\text{ and }\epsilon_{-4}=1.
\end{array}
\]
Each of these three roots occurs precisely under the stated condition.
\end{lemma}

\begin{proof}
Choose $W$ with all common roots in its residue field.
The ring $\cK\otimes_{\Z_p}W$ has the same Smith exponents as $K_{m,n}(p)$.
It is finite of $p$-power order, so every maximal ideal contains $p$.
Reduction modulo $p$ identifies these ideals with the $(p,x-a)$ for $a$ lifting a common
root $\lambda$. The ring is the product of its localisations, and each finite local ring
equals its completion $\cK_\lambda$.

To find the common roots, apply Lemma~\ref{lem:pathwild}(b) to the two relations. We obtain
\[
\bar A_m(x)=\bar A_{m'}(x)^{p^j}\bigl(x(x-4)\bigr)^{(p^j-1)/2},\qquad\bar A_n(-x)=\bar A_{n'}(-x)^{p^k}\bigl(x(x+4)\bigr)^{(p^k-1)/2}.
\]
Lemma~\ref{lem:separable} excludes $0$ and $4$ from the roots of both $\bar A_{m'}$ and $\bar A_{n'}$.
The list follows since $A_\ell(-4)=(-1)^\ell U_\ell(3)$.
\end{proof}

\subsection{Local coordinates on \texorpdfstring{$H=0$}{H = 0}}\label{sec:D2}

Near a common root we write $x=\theta(z)$ and $-x=\theta(w)$.
The equation $H(z,w)=0$ then relates the two local parameters.
At an allowed trace, once the residues of $z$ and $w$ are fixed, either parameter determines
the other. The traces $0$ and $\pm4$ require separate coordinates because $\theta$ is ramified
at $\pm1$.

Put $\omega_i(t)=(1+t)^{p^i}-1$, so that $\omega_0(t)=t$ and $\omega_i(t)/t\in\Z[t]$.

\begin{lemma}[Allowed traces]\label{lem:allowedlocal}
Let $\lambda$ be a root of $R'$, let $\zeta,\xi$ be parameters of $\lambda$ and $-\lambda$,
and suppose $\mathbb F$ contains $\zeta,\xi$. There is a unique $\chi\in W[[t]]$ with $\chi(0)\equiv1\pmod p$
and
\begin{equation}\label{eq:branch}
H\bigl([\zeta](1+t),\,[\xi]\chi(t)\bigr)=0 .
\end{equation}
It satisfies $v_p(\chi(0)-1)=e(\lambda)$, and
\[
\cK_\lambda\simeq W[[t]]\big/\bigl(\omega_j(t),\ \chi(t)^{p^k}-1\bigr).
\]
\end{lemma}

\begin{proof}
Since $\zeta^2\ne1$ and $\xi^2\ne1$, the elements $[\zeta]\theta'([\zeta])=[\zeta]^{-1}-[\zeta]$
and $[\xi]\theta'([\xi])$ are units. Hence $x=\theta([\zeta](1+t))$ identifies $W[[x-\alpha(\lambda)]]$
with $W[[t]]$, where $\alpha(\lambda)=\theta([\zeta])$ is the canonical lift.

The map $w\mapsto\theta([\xi]w)+x$ vanishes modulo $(p,t)$ at $w=1$, because $\theta(\xi)=-\lambda$,
and its derivative there is the unit $[\xi]\theta'([\xi])$.
Hensel's lemma in $W[[t]]$ gives the unique $\chi$ of~\eqref{eq:branch}.

For units $a,b$ one has $\theta(a)-\theta(b)=(a-b)(a^{-1}b^{-1}-1)$.
Take $a=[\xi]\chi(0)$ and $b=[\xi]$. Then $\theta(a)=-\alpha(\lambda)$ and $\theta(b)=\alpha(-\lambda)$,
and $a^{-1}b^{-1}-1\equiv\xi^{-2}-1$ is a unit.
So $-\alpha(\lambda)-\alpha(-\lambda)=[\xi](\chi(0)-1)\cdot(\text{unit})$, hence $v_p(\chi(0)-1)=e(\lambda)$.

By Lemma~\ref{lem:pathwild}(a),(b), $A_m(x)=A_{m'}(F_p^{\circ j}(x))\,A_{p^j-1}(x)$, and
$A_{p^j-1}(x)$ is a unit because $\lambda\notin\{0,4\}$.
The root of $A_{m'}$ above the simple root $\lambda^{p^j}$ of $\bar A_{m'}$ is the canonical
lift $\theta([\zeta]^{p^j})$ (Proposition~\ref{prop:spectralcanonical}).
As in the proof of Lemma~\ref{lem:onefactor}(b), $A_{m'}(F_p^{\circ j}(x))$ is a unit times
$F_p^{\circ j}(x)-\theta([\zeta]^{p^j})$. By Lemma~\ref{lem:Fp}(b) and the formula above
for $\theta(a)-\theta(b)$, this is
\[
\theta\bigl([\zeta]^{p^j}(1+t)^{p^j}\bigr)-\theta\bigl([\zeta]^{p^j}\bigr)=\omega_j(t)\cdot(\text{unit}).
\]
Likewise, since $-x=\theta([\xi]\chi)$, $A_n(-x)$ is a unit times $\theta([\xi]^{p^k}\chi^{p^k})-\theta([\xi]^{p^k})$,
hence a unit times $\chi(t)^{p^k}-1$.
\end{proof}

At $z=1$ and $z=-1$ the map $z\mapsto\theta(z)$ has ramification index two. Indeed,
\[
 \theta(1+T)=-\frac{T^2}{1+T},\qquad
 \theta(-1-T)-4=\frac{T^2}{1+T}.
\]
In either case passage to the local parameter $T$ gives a free extension of rank two.
This explains the doubled multiplicities in Lemmas~\ref{lem:nodelocal} and~\ref{lem:fourlocal}(b).

\begin{lemma}[The node]\label{lem:nodelocal}
Assume $j,k\ge1$, and let $\mathbb F$ contain a square root $\bar\imath$ of $-1$.
Put $\imath=[\bar\imath]$. There is a unique $\chi_0\in W[[T]]$ with $\chi_0(T)\equiv1+\imath T\pmod{T^2}$
and $H(1+T,\chi_0(T))=0$. The exponents of the $W$-module
\[
W[[T]]\Big/\Bigl(\frac{\omega_j(T)}{T},\ \frac{\chi_0(T)^{p^k}-1}{\chi_0(T)-1}\Bigr)
\]
are those of $\cK_0$, each repeated twice.
\end{lemma}

\begin{proof}
By Weierstrass division, $x=\theta(1+T)=-T^2/(1+T)$ makes $W[[T]]$ a free $W[[x]]$-module
of rank $2$. So $\cK_0\otimes_{W[[x]]}W[[T]]=W[[T]]/(A_m(\theta(1+T)),A_n(-\theta(1+T)))$
is isomorphic to $\cK_0\oplus\cK_0$ as a $W$-module, and its exponents are those of $\cK_0$,
each repeated twice.

Write $w=1+Tv$. Then the equation $\theta(w)=-\theta(1+T)$ becomes $v^2(1+T)+1+Tv=0$.
At $T=0$ it has the simple root $v=\imath$, because $p$ is odd.
Hensel's lemma gives $v(T)$, and $\chi_0=1+Tv(T)$.

By Lemma~\ref{lem:pathwild}(a),(c), $A_m(x)=A_{m'}(F_p^{\circ j}(x))A_{p^j-1}(x)$, and $A_{m'}(F_p^{\circ j}(0))=A_{m'}(0)=\pm M'$
is a unit. By Lemma~\ref{lem:laurent}(c), with $u=1+T$,
\[
A_{p^j-1}(\theta(u))=\Phi_{p^j}(u)=u^{1-p^j}\cdot\frac{u^{p^j}-1}{u-1}\cdot\frac{u^{p^j}+1}{u+1}.
\]
The last factor is a unit of $W[[T]]$, and $(u^{p^j}-1)/(u-1)=\omega_j(T)/T$.
So $A_m(x)$ is a unit times $\omega_j(T)/T$.
Likewise $-x=\theta(\chi_0(T))$ with $\chi_0\equiv1\pmod{(p,T)}$.
The same computation with $u=\chi_0$ shows that $A_n(-x)$ is a unit times $(\chi_0^{p^k}-1)/(\chi_0-1)$.
\end{proof}

\begin{lemma}[The trace $4$]\label{lem:fourlocal}
Assume $j\ge1$ and $\epsilon_4=1$. Let $\xi_4\in\Fbar$ be a root of $T^2-6T+1$, let $\mathbb F\ni\xi_4$,
and put $Y(t)=4+\theta\bigl([\xi_4](1+t)\bigr)\in W[[t]]$.
Then $Y(0)\in pW$ and $Y'(0)\in W^\times$.
\begin{enumerate}[label=\textup{(\alph*)},leftmargin=*]
\item $\cK_4\simeq W[[t]]\big/\bigl(\omega_k(t),\ A_{p^j-1}(Y(t))\bigr)$.
\item There is a unique $\phi\in W[[y]]$ with $\phi(0)\equiv1\pmod p$ and $Y(\phi(y)-1)=y$.
We have $\phi'(0)\in W^\times$. Put $\chi_4(T)=\phi(\theta(1+T))\in W[[T]]$.
The exponents of the $W$-module
\[
W[[T]]\Big/\Bigl(\frac{\omega_j(T)}{T},\ \chi_4(T)^{p^k}-1\Bigr)
\]
are those of $\cK_4$, each repeated twice.
\end{enumerate}
The component $\cK_{-4}$ of the rectangle $m\times n$ is isomorphic to the component $\cK_4$
of the rectangle $n\times m$.
\end{lemma}

\begin{proof}
Put $y=4-x$.
By Lemma~\ref{lem:pathwild}(a),(c) we have $A_m(x)=A_{m'}(F_p^{\circ j}(x))\,A_{p^j-1}(x)$,
where $A_{m'}(F_p^{\circ j}(4))=A_{m'}(4)=M'$ is a unit.
Also $A_{p^j-1}(x)=A_{p^j-1}(y)$.

We have $A_n(-x)=A_{n'}(F_p^{\circ k}(-x))A_{p^k-1}(-x)$, and $\bar A_{p^k-1}(-4)=32^{(p^k-1)/2}\ne0$.
Since $\epsilon_4=1$, the trace $-4=\theta(\xi_4)$ is a root of $\bar A_{n'}$, and it is
simple by Lemma~\ref{lem:separable}. Its canonical lift is $\theta([\xi_4])$.
Frobenius permutes the two roots $\xi_4,\xi_4^{-1}$ of $T^2-6T+1$.
Since Teichm\"uller lifts respect inversion and $\theta$ is invariant under it, $\theta([\xi_4]^{p^k})=\theta([\xi_4])$.
Thus $A_{n'}(F_p^{\circ k}(-x))$ is a unit times $F_p^{\circ k}(-x)-\theta([\xi_4]^{p^k})$.

Since $\xi_4^2\neq1$, the substitution $-x=\theta([\xi_4](1+t))$, that is $y=Y(t)$, identifies
$W[[y]]$ with $W[[t]]$. Here $Y(0)=4+\theta([\xi_4])\equiv0$, and $Y'(0)=[\xi_4]\theta'([\xi_4])$
is a unit. As in the proof of Lemma~\ref{lem:allowedlocal}, $F_p^{\circ k}(-x)-\theta([\xi_4]^{p^k})$
is a unit times $\omega_k(t)$. This proves~(a).

For~(b), the inverse substitution gives $1+t=\phi(y)$, with $\phi(0)\equiv1\pmod p$ and $\phi'(0)=1/Y'(\phi(0)-1)$
a unit. Extend scalars along $y=\theta(1+T)$ as in Lemma~\ref{lem:nodelocal}.
Then $A_{p^j-1}(\theta(1+T))$ is a unit times $\omega_j(T)/T$, and $1+t=\phi(y)=\chi_4(T)$.

The last assertion follows from the isomorphism $x\mapsto-x$ between $\Z_p[x]/(A_m(x),A_n(-x))$
and $\Z_p[x]/(A_n(x),A_m(-x))$.
\end{proof}

\subsection{Smith normal forms on cyclic \texorpdfstring{$p$}{p}-group rings}\label{sec:smith}

Write the cyclic group of order $p^j$ with generator $1+t$.
Its group ring over $W$ is $W[[t]]/(\omega_j(t))$, and the norm element is $\omega_j(t)/t$.
The presentations in Lemmas~\ref{lem:allowedlocal}--\ref{lem:fourlocal} use this group ring
and its quotient by the norm. We use the notation
\[
\Lambda_j=W[[t]]/(\omega_j(t)),\qquad\widetilde\Lambda_j=W[[t]]\big/\bigl(\omega_j(t)/t\bigr),
\]
free $W$-modules of ranks $p^j$ and $p^j-1$. Let $\varphi$ be the endomorphism of $W[[t]]$
with $\varphi(f)(t)=f^{\sigma}\bigl((1+t)^p-1\bigr)$, where $f^\sigma$ is obtained by applying
$\sigma$ to the coefficients. Thus $\varphi(f)\equiv f^p\pmod p$.

For a series $\chi$ with $\chi(0)\equiv1\pmod p$, the units $\chi^p$ and $\varphi(\chi)$
agree modulo $p$. Their quotient therefore has a logarithm divisible by $p$.
After division by $p$ and reduction modulo $p$, the degree of the first nonconstant term
determines the multiplicities in Proposition~\ref{prop:smith}.

\begin{definition}[Order of vanishing]\label{def:order}
For such a series $\chi$ put
\[
\varrho=\frac1p\log\frac{\chi^p}{\varphi(\chi)}\in W[[t]],\qquad\varrho_0=\varrho-\varrho(0).
\]
Let $r(\chi)=\operatorname{ord}_t(\bar\varrho_0)$, with $r(\chi)=\infty$ when $\bar\varrho_0$
vanishes identically.
\end{definition}

At an allowed trace we use the full group ring (F).
At a boundary trace we can use the quotient by the norm (R).
At the node (N) we also divide the second relation by $\chi-1$.

\Needspace{14\baselineskip}
\begin{proposition}\label{prop:smith}
Let $\chi\in W[[t]]$ with $\chi(0)\equiv1\pmod p$.
Write $r=r(\chi)$ and let $1\le j\le k$. For $1\le i\le j$ put
\[
 c_i=j+k+2-2i,\qquad c_i'=j+k+1-2i,\qquad u_i=p^{i-1}.
\]
In \textup{(F)} and \textup{(R)} assume $r\le p-2$.
In \textup{(F)} also assume $e=v_p(\chi(0)-1)<\infty$.
In \textup{(N)} assume $r\le p-1$, $\chi(0)=1$ and $\chi'(0)\in W^\times$.

For each $i$, the table gives the multiplicities of $c_i$ and $c_i'$ as Smith exponents of
multiplication by the indicated element. Only case \textup{(F)} has a further exponent, occurring
once in total.
\begin{center}
\normalfont
\begin{tabular}{@{}clcccc@{}}
\toprule
Case & Ring & Element & \multicolumn{2}{c}{Multiplicity} & Further\\
\cmidrule(lr){4-5}
 & & & $c_i$ & $c_i'$ & exponent\\
\midrule
(F) & $\Lambda_j$ & $\chi^{p^k}-1$ & $(r-1)u_i$ & $(p-r)u_i$ & $e+j+k$\\
(R) & $\widetilde\Lambda_j$ & $\chi^{p^k}-1$ & $(r-1)u_i+1$ & $(p-r)u_i-1$ & ---\\
(N) & $\widetilde\Lambda_j$ & $(\chi^{p^k}-1)/(\chi-1)$ & $(r-1)u_i$ & $(p-r)u_i$ & ---\\
\bottomrule
\end{tabular}
\end{center}
\end{proposition}

We compute the Smith exponents by induction on $j$.
The logarithm expresses $\chi^{p^k}-1$ in the group ring, up to a power of $p$ and a unit,
in terms of iterates of $\varphi$. Put $x_i=\omega_i(t)\in W[[t]]$, so $x_0=t$ and $\varphi^i(f)=f^{\sigma^i}(x_i)$.
Then
\begin{equation}\label{eq:xrec}
x_{i+1}=x_i\bigl(p\,\gamma(x_i)+x_i^{\,p-1}\bigr),\qquad\gamma(X)=\sum_{a=1}^{p-1}\frac1p\binom
paX^{a-1}\in\Z[X],\quad\gamma(0)=1 .
\end{equation}
For $c\in W$ and $j\ge0$ put
\[
\Theta_j(c)=c+\sum_{i=0}^{j-1}p^{\,j-1-i}\varphi^i(\varrho_0)\ \in W[[t]],\qquad\Theta_0(c)=c .
\]
If $p\mid c$ and $j\ge1$, then
\begin{equation}\label{eq:thetarec}
\Theta_j(c)=\varrho_0^{\sigma^{j-1}}(x_{j-1})+p\,\Theta_{j-1}(c/p),\qquad \Theta_j(c)(0)=c.
\end{equation}

\begin{lemma}[Reduction to $\Theta$]\label{lem:logstep}
Let $1\le j\le k$ and $c=p^{\,j-1}\log\chi(0)$, so that $v_p(c)=v_p(\chi(0)-1)+j-1$.
There is a unit $\upsilon$ of $W[[t]]$ such that
\[
\chi^{p^k}-1\equiv p^{\,k-j+1}\,\upsilon\,\Theta_j(c)\pmod{\omega_j(t)W[[t]]}.
\]
If $\chi(0)=1$ and $\chi'(0)$ is a unit, then moreover $(\chi^{p^k}-1)/(\chi-1)\equiv p^{\,k-j+1}\upsilon'\,\Theta_j(0)/t$
modulo $\omega_j(t)/t$, for a unit $\upsilon'$.
\end{lemma}

\begin{proof}
Put $B=\chi^p/\varphi(\chi)=\exp(p\varrho)$. Iterating $\varphi^i(\chi)^p=\varphi^{i+1}(\chi)\,\varphi^i(B)$
gives
\[
\chi^{p^k}=\varphi^k(\chi)\prod_{i=0}^{k-1}\varphi^i(B)^{p^{k-1-i}}
\qquad\text{in }W[[t]].
\]
In $\Lambda_j$ we have $\varphi^i(f)=f^{\sigma^i}(0)$ for $i\ge j$, since $\omega_j$ divides
$x_i$. Thus $\varphi^k(\chi)$ is a constant in $1+pW$, and all the factors on the right lie
in $1+p\Lambda_j$.

The ring $\Lambda_j$ is $p$-adically complete and torsion-free.
Since $p$ is odd, the logarithm maps $1+p\Lambda_j$ isomorphically onto $p\Lambda_j$ with
inverse $\exp$. Taking logarithms and using $\log\varphi^i(B)=p\,\varphi^i(\varrho)$ gives
\[
\log(\chi^{p^k})=C+p^{\,k-j+1}\sum_{i=0}^{j-1}p^{\,j-1-i}\varphi^i(\varrho_0),
\]
where $C\in pW$ collects the constant terms. Evaluation at $t=0$ gives $C=p^k\log\chi(0)=p^{\,k-j+1}c$,
so the right hand side is $y=p^{\,k-j+1}\Theta_j(c)$.
For every $y\in p\Lambda_j$ we have
\[
 u(y)=\sum_{n\ge0}\frac{y^n}{(n+1)!}\in1+p\Lambda_j,
 \qquad \exp(y)-1=y\,u(y).
\]
Choose a unit $\upsilon\in W[[t]]$ lifting $u(y)$ for $y=p^{\,k-j+1}\Theta_j(c)$.
This proves the first congruence.

\emph{The norm quotient.} If $\chi(0)=1$ and $\chi'(0)$ is a unit, then $c=0$. In $W[[t]]$ write
\[
 \chi^{p^k}-1=p^{\,k-j+1}\upsilon\,\Theta_j(0)+\omega_j Q .
\]
Every term vanishes at $t=0$. Divide by $t$ in $W[[t]]$, then by the unit $(\chi-1)/t$, and
reduce modulo $\omega_j/t$.
\end{proof}

To compute the exponents of $\Theta_j(c)$ modulo $x_j$, we reverse the roles of the two relations.
Modulo $\Theta_j(c)$, the relation $x_j=0$ will reduce to $p x_{j-1}=0$ in the range of case~\textup{(F)}.
Assume from now on that $r<\infty$ and write
\begin{equation}\label{eq:rhoshape}
\varrho_0(X)=p\,X\,a(X)+X^{r}u(X),\qquad a\in W[X],\quad u\in W[[X]]^\times .
\end{equation}

\begin{lemma}\label{lem:Rring}
Let $j\ge1$, $c\in pW$, and $R=W[[t]]/(\Theta_j(c))$.
\begin{enumerate}[label=\textup{(\alph*)},leftmargin=*]
\item $R$ is a free $W$-module of rank $rp^{\,j-1}$ and a local ring with maximal ideal $\mathfrak m=(p,t)$.
\item $x_{j-1}^{\,r}\in pR$. If $r\le p-2$, then $x_j=p\,x_{j-1}\upsilon$ in $R$ with $\upsilon\in R^\times$.
\item $R/(x_{j-1})\simeq\Lambda_{j-1}/(p\,\Theta_{j-1}(c/p))$, and for $j\ge2$ also $R/(x_{j-1}/t)\simeq\widetilde\Lambda_{j-1}/(p\,\Theta_{j-1}(c/p))$.
\end{enumerate}
For $R^0=W[[t]]/(\Theta_j(0)/t)$ the rank over $W$ is $rp^{j-1}-1$.
The module is free and, in positive rank, the ring is local with maximal ideal $(p,t)$.
In $R^0$ one has
\[
 (x_{j-1}/t)\,x_{j-1}^{r-1}\in pR^0,\qquad
 x_j=p\,x_{j-1}\upsilon\quad\text{if }r\le p-1,\quad\upsilon\in(R^0)^\times.
\]
For $j\ge2$ the corresponding quotient is
\[
 R^0/(x_{j-1}/t)\simeq
 \widetilde\Lambda_{j-1}\big/\bigl(p\,\Theta_{j-1}(0)/t\bigr).
\]
\end{lemma}

\begin{proof}
(a) Modulo $p$, \eqref{eq:thetarec} and~\eqref{eq:rhoshape} give $\Theta_j(c)\equiv\bar u^{\sigma^{j-1}}(0)\,t^{\,rp^{j-1}}+\cdots$,
so Weierstrass preparation gives the rank. The maximal ideal is the image of $(p,t)$.

(b) By~\eqref{eq:thetarec} and~\eqref{eq:rhoshape}, in $R$,
\[
x_{j-1}^{\,r}\,u^{\sigma^{j-1}}(x_{j-1})=-p\bigl[x_{j-1}a^{\sigma^{j-1}}(x_{j-1})+\Theta_{j-1}(c/p)\bigr],
\]
so $x_{j-1}^{\,r}\in pR$. If $r\le p-2$, then $x_{j-1}^{p-1}\in p\,x_{j-1}R\subset p\mathfrak m$.
In~\eqref{eq:xrec} the factor $p\gamma(x_{j-1})+x_{j-1}^{p-1}$ is therefore $p$ times a unit
$\upsilon$. This gives both $x_j=p x_{j-1}\upsilon$ and $x_j/t=p(x_{j-1}/t)\upsilon$, since
the corresponding polynomial identities hold before passing to $R$.

(c) By~\eqref{eq:thetarec}, $\Theta_j(c)-p\Theta_{j-1}(c/p)$ is divisible by $x_{j-1}$ in
$W[[t]]$. Reduction modulo $x_{j-1}$ or $x_{j-1}/t$ gives the two asserted isomorphisms.

For $R^0$ use the same argument with
\[
\frac{\Theta_j(0)}{t}=\frac{x_{j-1}}{t}\bigl(p\,a^{\sigma^{j-1}}(x_{j-1})+x_{j-1}^{r-1}u^{\sigma^{j-1}}(x_{j-1})\bigr)+p\,\frac{\Theta_{j-1}(0)}{t}.
\]
When $j=r=1$ the left hand side is a unit and $R^0=0$. Otherwise, for $r\le p-1$ we have
\[
 x_{j-1}^{p-1}=t\,x_{j-1}^{p-1-r}\cdot(x_{j-1}/t)x_{j-1}^{r-1}\in p\mathfrak m,
\]
which gives the same two identities in the larger range for $r$.
\end{proof}

\begin{lemma}\label{lem:Theta}
\begin{enumerate}[label=\textup{(\alph*)},leftmargin=*]
\item If $r\le p-2$, $j\ge0$ and $0\ne c\in p^{\,j}W$, the exponents of $\Theta_j(c)$ on $\Lambda_j$ are
\[
E_j(c)=\{v_p(c)+j\}\sqcup\bigsqcup_{i=1}^{j}\Bigl\{(2j-2i+1)^{((r-1)p^{i-1})},\ (2j-2i)^{((p-r)p^{i-1})}\Bigr\}.
\]
\item If $r\le p-2$, $j\ge1$ and $c\in p^{\,j}W$, the exponents of $\Theta_j(c)$ on $\widetilde\Lambda_j$
are
\[
\widetilde E_j=\bigsqcup_{i=1}^{j}\Bigl\{(2j-2i+1)^{((r-1)p^{i-1}+1)},\ (2j-2i)^{((p-r)p^{i-1}-1)}\Bigr\}.
\]
\item If $r\le p-1$ and $j\ge1$, the exponents of $\Theta_j(0)/t$ on $\widetilde\Lambda_j$ are
\[
\widetilde E^{\,0}_j=\bigsqcup_{i=1}^{j}\Bigl\{(2j-2i+1)^{((r-1)p^{i-1})},\ (2j-2i)^{((p-r)p^{i-1})}\Bigr\}.
\]
\end{enumerate}
\end{lemma}

\begin{proof}
(a) We argue by induction on $j$. Each exponent inherited from level $j-1$ increases by two.
One factor of $p$ comes from the relation $p\Theta_{j-1}(c/p)$ in $R/(x_{j-1})$ and the other
from $x_j=p x_{j-1}\upsilon$ in $R$, with $\upsilon$ a unit.

For $j=0$ we have $\Lambda_0=W$, and $\Theta_0(c)=c$ has the single exponent $v_p(c)$.
For $j\ge1$, let $R$ be as in Lemma~\ref{lem:Rring}.
Lemma~\ref{lem:Rring}(b) gives $\Lambda_j/(\Theta_j(c))=R/(x_j)=R/(p\,x_{j-1})$.
By Lemma~\ref{lem:Rring}(c), $R/(x_{j-1})\simeq\Lambda_{j-1}/(p\,\Theta_{j-1}(c/p))$ with
$0\ne c/p\in p^{\,j-1}W$. By induction it is finite with the $p^{\,j-1}$ exponents $1+y$,
$y\in E_{j-1}(c/p)$.

As $R$ is free of rank $rp^{\,j-1}$ (Lemma~\ref{lem:Rring}(a)), the exponents of $x_{j-1}$
on $R$ are the $1+y$ above and $0^{((r-1)p^{j-1})}$.
Consequently the $rp^{\,j-1}$ exponents of $p\,x_{j-1}$, namely $\{2+y:\ y\in E_{j-1}(c/p)\}\sqcup\{1^{((r-1)p^{j-1})}\}$,
are those of the finite module $\Lambda_j/(\Theta_j(c))$.
$\Lambda_j$ is free of rank $p^j$, so the remaining $(p-r)p^{\,j-1}$ exponents of $\Theta_j(c)$
on $\Lambda_j$ are $0$. We obtain the recursion
\[
E_j(c)=\{2+y:\ y\in E_{j-1}(c/p)\}\sqcup\bigl\{1^{((r-1)p^{j-1})},\ 0^{((p-r)p^{j-1})}\bigr\},
\]
whose solution is the stated formula.

(b) For $j=1$ the cokernel is $R/(x_1/t)$. Since $x_1/t=p\gamma(t)+t^{p-1}$ is $p$ times
a unit of $R$ by the proof of Lemma~\ref{lem:Rring}(b), we obtain $R/pR\simeq(W/pW)^r$.
Hence $\widetilde E_1=\{1^{(r)},0^{(p-1-r)}\}$.
For $j\ge2$ that proof gives
\[
\widetilde\Lambda_j/(\Theta_j(c))=R/(x_j/t)=R/\bigl(p(x_{j-1}/t)\bigr).
\]
By Lemma~\ref{lem:Rring}(c), $R/(x_{j-1}/t)\simeq\widetilde\Lambda_{j-1}/(p\,\Theta_{j-1}(c/p))$
has the $p^{\,j-1}-1$ exponents $1+y$, $y\in\widetilde E_{j-1}$.
Counting ranks as in~(a) gives
\[
\widetilde E_j=\{2+y:\ y\in\widetilde E_{j-1}\}\sqcup\{1^{((r-1)p^{j-1}+1)},0^{((p-r)p^{j-1}-1)}\}.
\]

(c) Apply the same argument in $R^0$, which has rank $rp^{\,j-1}-1$.
For $j=1$ the cokernel is $R^0/pR^0\simeq(W/pW)^{r-1}$, and for $j\ge2$ we obtain
\[
\widetilde E^{\,0}_j=\{2+y:\ y\in\widetilde E^{\,0}_{j-1}\}\sqcup\{1^{((r-1)p^{j-1})},0^{((p-r)p^{j-1})}\}.\qedhere
\]
\end{proof}

\begin{proof}[Proof of Proposition~\ref{prop:smith}]
By Lemma~\ref{lem:logstep}, the exponents in question are those of $\Theta_j(c)$ on $\Lambda_j$
or on $\widetilde\Lambda_j$, or of $\Theta_j(0)/t$ on $\widetilde\Lambda_j$, each increased
by $k-j+1$. Here $c=p^{\,j-1}\log\chi(0)\in p^{\,j}W$, and $v_p(c)=e+j-1$ in case (F).
Now apply Lemma~\ref{lem:Theta}.
\end{proof}

\subsection{Orders of vanishing for the three branches}\label{sec:D4}

\begin{lemma}\label{lem:Dn}
Let $\chi$ be as in Definition~\ref{def:order}, let $D=(1+t)\frac{d}{dt}$, and put $\tau_n=(D^n\log\chi)(0)$
for $n\ge1$. Then $\tau_n\in W$ and $(D^n\varrho)(0)=\tau_n-p^{\,n-1}\sigma(\tau_n)$.
If $(D^n\varrho)(0)$ is a unit for some $1\le n<p$, then $r(\chi)$ is the least such $n$.
\end{lemma}

\begin{proof}
Write $\log\chi=\log\chi(0)+\log(\chi/\chi(0))$, using the $p$-adic logarithm on $1+pW$
and the formal logarithm on $1+tW[[t]]$. Thus $D\log\chi=(1+t)\chi'/\chi\in W[[t]]$ and $\tau_n\in W$.
In $(W\otimes\Q)[[t]]$ we have $p\varrho=p\log\chi-\varphi(\log\chi)$ and $D\varphi=p\varphi D$.
Apply $D^n$ to the first identity, evaluate at zero and divide by $p$.

For $\varrho_0=\sum_{l\ge1}a_l t^l$ we have $(D^n\varrho)(0)=\sum_{l=1}^n S(n,l)\,l!\,a_l$ with Stirling numbers
$S(n,l)$ of the second kind. For $1\le n<p$ this triangular system has units $n!$ on the
diagonal, so the first unit, if any, occurs at the same index in both lists.
\end{proof}

We apply Lemma~\ref{lem:Dn} to $\chi$, $\chi_0$ and $\chi_4$.
In the last two cases $T$ plays the role of $t$, so $D=(1+T)\,d/dT$.

\begin{lemma}\label{lem:orders}
\begin{enumerate}[label=\textup{(\alph*)},leftmargin=*]
\item For the series $\chi$ of Lemma~\ref{lem:allowedlocal} we have
\[
 \bar\tau_1=\tau:=-\frac{\zeta-\zeta^{-1}}{\xi-\xi^{-1}},
 \qquad \bar\tau_2=\frac{4\lambda}{(\lambda+4)(\xi-\xi^{-1})}\ne0 .
\]
Inverting either parameter changes the sign of $\tau$.
Both $\tau^2$ and the condition $\tau\in\F_p$ therefore depend only on $\lambda$.
In fact $\tau^2=(\lambda-4)/(\lambda+4)$. We have $r(\chi)=1$ if $\tau\notin\F_p$ and $r(\chi)=2$
if $\tau\in\F_p$. The latter holds precisely when $\lambda\in\F_p$ and $\lambda^2-16$ is
a nonzero square in $\F_p$.
\item For the series $\chi_0$ of Lemma~\ref{lem:nodelocal} we have $\tau_1=\imath$, $\tau_2=0$
and $\tau_3=\imath/2$. Hence $r(\chi_0)=1$ if $p\equiv3\pmod4$ and $r(\chi_0)=3$ if $p\equiv1\pmod4$.
\item For the series $\chi_4$ of Lemma~\ref{lem:fourlocal} we have $\tau_1=0$ and $\tau_2=-2\phi'(0)/\phi(0)\in W^\times$.
Hence $r(\chi_4)=2$.
\end{enumerate}
\end{lemma}

\begin{proof}
(a) Put $z=[\zeta](1+t)$ and $w=[\xi]\chi(t)$. Then $D\theta(z)=z\theta'(z)=-(z-z^{-1})$
and $D\theta(w)=-(w-w^{-1})\,D\log\chi$, so~\eqref{eq:branch} gives $D\log\chi=-(z-z^{-1})/(w-w^{-1})=:S$,
and a second differentiation gives
\[
D^2\log\chi=-\frac{(z+z^{-1})+S^2(w+w^{-1})}{w-w^{-1}} .
\]
At $t=0$ we have $z\equiv\zeta$ and $w\equiv\xi$ modulo $p$, so $\bar\tau_1=\tau$.
Since $(z-z^{-1})^2=\theta(z)(\theta(z)-4)$, we get $\tau^2=(\lambda-4)/(\lambda+4)$.
Substituting in the second derivative gives
\[
 \bar\tau_2=-\frac{(2-\lambda)(\lambda+4)+(\lambda-4)(\lambda+2)}
 {(\lambda+4)(\xi-\xi^{-1})}
 =\frac{4\lambda}{(\lambda+4)(\xi-\xi^{-1})}.
\]
By Lemma~\ref{lem:Dn}, $(D\varrho)(0)\equiv\tau-\tau^p$ and $(D^2\varrho)(0)\equiv\bar\tau_2\ne0$.
This gives the two values of $r(\chi)$. If $\tau\in\F_p$, then $\tau^2\ne1$, $\lambda=4(1+\tau^2)/(1-\tau^2)\in\F_p$
and $\lambda^2-16=\tau^2(\lambda+4)^2$. Conversely, if $\lambda\in\F_p$ and $\lambda^2-16=b^2\ne0$
with $b\in\F_p$, then $\tau=\pm b/(\lambda+4)\in\F_p$.

(b) Write $1+T=e^{y}$ and $\chi_0=e^{L(y)}$ with $L\in(W\otimes\Q)[[y]]$, $L(0)=0$, $L'(0)=\imath$.
Then $D=d/dy$ and $\cosh L(y)=2-\cosh y$. Write $L=\imath y+ay^2+by^3+\cdots$.
Comparing coefficients of $y^3$ gives $\imath a=0$, so $\tau_2=0$.
Comparing coefficients of $y^4$ now gives $\imath b+\frac1{24}=-\frac1{24}$, so $b=\imath/12$
and $\tau_3=6b=\imath/2$. By Lemma~\ref{lem:Dn}, $(D\varrho)(0)=\imath-\sigma(\imath)$, which
is $2\imath$ if $p\equiv3\pmod4$ and $0$ if $p\equiv1\pmod4$.
Also $(D^2\varrho)(0)=0$ and $(D^3\varrho)(0)\equiv\imath/2$.
When $p\equiv1\pmod4$ we have $3\le p-1$.

(c) With $1+T=e^{y}$ we have $\theta(1+T)=2-2\cosh y=-y^2+O(y^4)$, hence $\log\chi_4=\log\phi(0)-\bigl(\phi'(0)/\phi(0)\bigr)y^2+O(y^4)$.
\end{proof}

\subsection{The elementary divisors}\label{sec:proofD}

\begin{proof}[Proof of {\hyperref[thm:D]{Theorem~D}}\textup{(b)}]
By Lemma~\ref{lem:localdec} the Smith exponents form the multiset union of the local lists.
The arguments for the roots of $R'$ and the node work for every odd prime.
In Steps~4 and~5 we assume $p\ge5$ and leave the boundary traces at $3$ to Section~\ref{sec:D3}.

\noindent
\step{1} \emph{Symmetry.} Transposing the rectangle sends $x$ to $-x$.
This exchanges $j$ and $k$ and replaces $\lambda$ by $-\lambda$.
It preserves $e(\lambda)$ and the condition of Lemma~\ref{lem:orders}(a), and the formula
of \hyperref[thm:D]{Theorem~D} is invariant under it.
So for the roots of $R'$ and for the node we may assume $j\le k$.
For the traces $\pm4$ it suffices to treat the trace $4$ for all $j\ge1$, $k\ge0$.
\step{2} \emph{Roots of $R'$.} Put $r=r(\chi)\in\{1,2\}$ (Lemma~\ref{lem:orders}(a)).
If $j=0$, Lemma~\ref{lem:allowedlocal} gives $\cK_\lambda\simeq W/(\chi(0)^{p^k}-1)$, with
the single exponent $e(\lambda)+k$, since taking the $p$-th power of a nontrivial unit in
$1+pW$ increases the valuation of its difference from $1$ by one.
If $1\le j\le k$, Proposition~\ref{prop:smith}(F) applies.
Indeed $r\le p-2$ for $p\ge5$, and at $3$ we have $r=1$ since $\F_3$ contains no allowed
trace. Hence the exponents of $\cK_\lambda$ are
\[
\{e(\lambda)+j+k\}\sqcup\bigsqcup_{i=1}^{\varkappa}\Bigl\{(j+k+2-2i)^{((r-1)p^{i-1})},\ (j+k+1-2i)^{((p-r)p^{i-1})}\Bigr\}.
\]
Sum over the $d'$ roots of $R'$. By Lemma~\ref{lem:orders}(a), exactly $\rho$ of them have
$r=2$. This gives the first sum in \hyperref[thm:D]{Theorem~D} and contributes $\rho\,p^{\,i-1}$
to $q_i$ and $((p-1)d'-\rho)p^{\,i-1}$ to $q_i'$.
\step{3} \emph{The node} ($j,k\ge1$, $j\le k$).
By Lemmas~\ref{lem:nodelocal} and~\ref{lem:orders}(b) and Proposition~\ref{prop:smith}(N),
with $r=1$ or $r=3$, the exponents of $\cK_0$ taken twice are $(j+k+2-2i)^{((r-1)p^{i-1})}$
and $(j+k+1-2i)^{((p-r)p^{i-1})}$ for $1\le i\le j$.
Halving gives $\delta_p\,p^{\,i-1}$ for $q_i$ and $(h-\delta_p)p^{\,i-1}$ for $q_i'$.
\step{4} \emph{The trace $4$ when $1\le j\le k$.} By Lemmas~\ref{lem:fourlocal}(b) and~\ref{lem:orders}(c)
and Proposition~\ref{prop:smith}(R) with $r=2$, the exponents of $\cK_4$ taken twice are
$(j+k+2-2i)^{(p^{i-1}+1)}$ and $(j+k+1-2i)^{((p-2)p^{i-1}-1)}$ for $1\le i\le j$.
Halving gives the contributions $(p^{\,i-1}+1)/2$ to $q_i$ and $((p-2)p^{\,i-1}-1)/2$ to
$q_i'$. In particular $\cK_4$ has $(p^{\,j}-1)/2$ exponents.
\step{5} \emph{The trace $4$ when $j>k\ge0$.} By Lemma~\ref{lem:fourlocal}(a), $\cK_4\simeq\Lambda_k/(A_{p^j-1}(Y))$
with $\Lambda_k=W[[t]]/(\omega_k(t))$. By Lemma~\ref{lem:pathwild}(a),
\[
A_{p^j-1}(Y)=A_{p^{j-k}-1}\bigl(F_p^{\circ k}(Y)\bigr)\,A_{p^k-1}(Y).
\]
Modulo $p$, $Y$ is a multiple of $t$ and $F_p^{\circ k}(Y)\equiv Y^{p^k}$, while $t^{p^k}=0$
in $\Lambda_k/p\Lambda_k$. So $F_p^{\circ k}(Y)\in p\Lambda_k$, and Lemma~\ref{lem:pathwild}(e)
gives $A_{p^{j-k}-1}(F_p^{\circ k}(Y))\in p^{\,j-k}\Lambda_k^\times$.
Therefore the exponents of $\cK_4$ are those of $A_{p^k-1}(Y)$ on $\Lambda_k$, each increased
by $j-k$.
If $k\ge1$, apply Lemma~\ref{lem:fourlocal}(a) and Step~4 to the pair $(k,k)$.
The cokernel of multiplication by $A_{p^k-1}(Y)$ on $\Lambda_k$ has the $(p^k-1)/2$ positive
exponents
\[
 (2k+2-2i)^{((p^{i-1}+1)/2)},\qquad
 (2k+1-2i)^{(((p-2)p^{i-1}-1)/2)},\qquad 1\le i\le k .
\]
For $k=0$ the list is empty because $A_0=1$. Since $\Lambda_k$ has rank $p^k$, the multiplication
map has a further $(p^k+1)/2$ zero exponents. After the shift these give $(p^k+1)/2$ factors
of order $p^{j-k}$. The positive exponents shift to $j+k+2-2i$ and $j+k+1-2i$ with the multiplicities
of Step~4.
\Needspace{11\baselineskip}
\step{6} \emph{The multiplicities.} The roots of $R'$ give the factors of order $p^{e_g+s}$.
For $1\le i\le\varkappa$ put $u=p^{i-1}$ and $c=\epsilon_4+\epsilon_{-4}$.
By Steps~2--5 and the symmetry of Step~1, the contributions to the multiplicities of $s+2-2i$
and $s+1-2i$ are
\begin{center}
\begin{tabular}{@{}lcc@{}}
\toprule
Source & Contribution to $q_i$ & Contribution to $q_i'$\\
\midrule
Roots of $R'$ & $\rho u$ & $((p-1)d'-\rho)u$\\
Node & $\delta_p u$ & $(h-\delta_p)u$\\
Boundary traces & $c(u+1)/2$ & $c((p-2)u-1)/2$\\
\bottomrule
\end{tabular}
\end{center}
Summing the columns gives $q_i$ and $q_i'$. The trace $4$ occurs precisely when $j\ge1$ and
$\epsilon_4=1$, and the trace $-4$ precisely when $k\ge1$ and $\epsilon_{-4}=1$.
If $j>k$, Step~5 gives $(p^\varkappa+1)/2$ additional factors of order $p^{j-k}$ at $4$ when
it occurs. For $k>j$ the same assertion holds with $j,k$ interchanged and trace $-4$.
This gives the term with $\epsilon^*$ in \hyperref[thm:D]{Theorem~D}(b).
\end{proof}

\subsection{The prime \texorpdfstring{$3$}{3} at the traces \texorpdfstring{$\pm4$}{+-4}}\label{sec:D3}

Let $p=3$. Here $\xi_4$ is a square root $\bar\imath$ of $-1$, $W=\Z_3[\imath]$, $\theta(\imath)=2$, and
\[
Y(t)=6-\imath\bigl((1+t)-(1+t)^{-1}\bigr),\qquad Y(0)=6 .
\]
Two estimates used for the trace $4$ in Section~\ref{sec:proofD} need new proofs.
Lemma~\ref{lem:pathwild}(e) assumes $p\ge5$, and Proposition~\ref{prop:smith}(R) assumes
$r\le p-2$, whereas here $r=2=p-1$.

\emph{Lemma~\ref{lem:pathwild}(e).} We need $A_{3^{l}-1}(F_3^{\circ k}(Y))\in3^{\,l}\Lambda_k^\times$
for $l\ge1$ and $k\ge0$. Now $A_2(v)=3\bigl(1-4\cdot\frac v3+3(\frac v3)^2\bigr)$ lies in
$3\Lambda_k^\times$ when $v\in3\Lambda_k$ and $v/3\not\equiv1$ modulo the maximal ideal $(3,t)$,
that is, when $v(0)/3\not\equiv1\pmod3$. For $i\ge k$, the reduction $F_3^{\circ i}(Y)\equiv Y^{3^i}\pmod3$
and $t^{3^k}=0$ in $\Lambda_k/3\Lambda_k$ give $v=F_3^{\circ i}(Y)\in3\Lambda_k$.
We have $v(0)=F_3^{\circ i}(6)$, which is $6$ for $i=0$ and lies in $27\Z$ for $i\ge1$, because
$F_3(6)=54$ and $F_3(X)=X(X-3)^2$. So the condition holds in all cases, and Lemma~\ref{lem:pathwild}(a)
gives the claim.

\emph{Proposition~\ref{prop:smith}(R).} In Lemma~\ref{lem:Theta}(b) the bound $r\le p-2$
is used only to show that $p\gamma(x_{j-1})+x_{j-1}^{\,p-1}$ is $p$ times a unit of $R=W[[t]]/(\Theta_j(c))$.
Here $c=3^{j-1}\log\chi_4(0)$, so for $j\ge2$ the constant $c/3$ in the recursion is the
constant at the preceding level. With $r=2$, the relation in the proof of Lemma~\ref{lem:Rring}(b)
gives
\[
 \frac{x_{j-1}^2}{3}\equiv-\bigl(u^{\sigma^{j-1}}(0)\bigr)^{-1}\frac{c}{3}\pmod{\mathfrak m}.
\]
For $j\ge2$ we have $c\in9W$, so $x_{j-1}^2/3\in\mathfrak m$.
Hence $3\gamma(x_{j-1})+x_{j-1}^2$ is $3$ times a unit.

For the initial case $j=1$, let $\zeta_3$ be a primitive cube root of unity and put $\eta=\chi_4(\zeta_3-1)=\phi(\theta(\zeta_3))=\phi(3)\in1+3W$.
Since $Y(\eta-1)=3$, $Y(0)=6$ and $Y'(0)$ is a unit, we have $v_3(\eta-1)=v_3(3-6)=1$.
Expanding the cube gives $v_3(\eta^3-1)=2$. Thus multiplication by $\eta^3-1$ on $\widetilde\Lambda_1=W[\zeta_3]$
has exponents $(2,2)$. Lemma~\ref{lem:logstep} with $j=k=1$ now gives $\widetilde E_1=\{1,1\}$.

With these two points the arguments of Section~\ref{sec:proofD} for the trace $4$ apply to
$p=3$. This completes the proof of \hyperref[thm:D]{Theorem~D}(b).
\qed

\Needspace{13\baselineskip}
\subsection{The canonical quotient}\label{sec:reduced}

The elementary divisors give the order of $K/K[p^s]$.
To identify the quotient as a ring, we must determine which classes fold to zero.
At a root $\lambda$ of $R'$, the local parameter $t$ of Lemma~\ref{lem:allowedlocal} vanishes
at the canonical lift. Folding sets $t=0$.

\begin{proof}[Proof of {\hyperref[thm:D]{Theorem~D}}\textup{(a)}]
The identity
\[
\Phi_M(z)=\Phi_{M'}(z)\,\Phi_{p^j}(z^{M'})
\]
and Lemma~\ref{lem:laurent} give $A_{m'}\mid A_m$ in $\Z[x]$, since the second factor belongs
to $\Z[z+z^{-1}]$. Likewise $A_{n'}\mid A_n$. Hence~\eqref{eq:completion} gives the surjection
$\pi$ and the stated generators of its kernel. To compute the map on vertices, extend $\Phi_i$
by $\Phi_0=0$ and $\Phi_{-i}=-\Phi_i$. The identity
\[
 \Phi_{d+i}(z)+\Phi_{d-i}(z)=(z^i+z^{-i})\Phi_d(z)
\]
makes the sequence $\Phi_i$ odd about $d$ modulo $\Phi_d$.
Since it is also odd about $0$, it has period $2d$ in the quotient.
Applying this with $d=M'$ in $z$ and $d=N'$ in $w$ gives precisely the matrix $P$ in the
vertex coordinates of Proposition~\ref{prop:diagram}.

\emph{Localisation.} Choose $W$ as in Lemma~\ref{lem:localdec}, with residue field containing
all common roots and their parameters. Since $W$ is faithfully flat over $\Z_p$, we can compare
the kernels of $\pi$ and multiplication by $p^s$ after extension to $W$.
The identity on $x$ maps each component to the component at the same trace.
At a trace outside the roots of $R'$ the target is zero.
The node and boundary calculations in Sections~\ref{sec:proofD} and~\ref{sec:D3} give only
exponents at most $s$ there, so multiplication by $p^s$ is zero as well.

\emph{A root of the reduced rectangle.} Fix a root $\lambda$ of $R'$ of depth $e$.
Interchanging the axes if necessary, take $j\le k$.
Put $f=\chi^{p^k}-1$. Lemma~\ref{lem:allowedlocal} for the two rectangles identifies the
local projection with
\[
B=\Lambda_j/(f)\ \longrightarrow\ W/(p^e),\qquad b(t)\longmapsto b(0)\bmod p^e .
\]
Indeed, for the reduced rectangle the relations are $t=0$ and $\chi(0)-1=0$, with $v_p(\chi(0)-1)=e$.

We shall show that $p^st=0$ in $B$. Then $p^sb(t)=p^sb(0)$, and it remains to find the annihilator
of $p^s1_B$ in $W$.

For $j=0$ we have $t=0$. For $j\ge1$, multiplication by $t$ gives a surjection
\[
\widetilde\Lambda_j/(f)\ \longrightarrow\ tB,\qquad [a]\longmapsto[ta],
\]
since $t(\omega_j/t)=0$ in $\Lambda_j$. Proposition~\ref{prop:smith}\textup{(R)} bounds all
exponents of the source by $s$. Its hypothesis $r\le p-2$ follows from Lemma~\ref{lem:orders}(a),
since $r\le2$ and for $p=3$ there is no allowed trace in $\F_3$.
Thus $p^s tB=0$.

The largest Smith exponent of $B$ is $e+s$ by Step~2 of Section~\ref{sec:proofD}.
Since a scalar kills $B$ precisely when it kills $1_B$, we have $\operatorname{Ann}_W(p^s1_B)=p^eW$.
Thus for every representative $b(t)\in W[[t]]$,
\[
p^sb(t)=p^sb(0)\ \text{ in }B,\qquad
p^sb(0)=0\ \Longleftrightarrow\ b(0)\in p^eW.
\]
This proves $\ker\pi=K[p^s]$ on every component and hence over $\Z_p$.
The ring isomorphism follows from $\pi$. Factoring multiplication by $p^s$ through $\pi$
gives the $K$-module isomorphism $K'\to p^sK$ of part~(a).

\emph{The adjoint.} Signed reflection gives a second description of the ideal $p^sK$.
If $m'n'=0$, then $K'=p^sK=0$. Otherwise, by Proposition~\ref{prop:diagram}, $P\Delta_{m,n}=\Delta_{m',n'}P$.
The Laplacians are symmetric, so $P^{\mathsf T}$ induces a map $\iota$ in the opposite direction.
The identity $PP^{\mathsf T}=p^sI$ gives $\pi\iota=p^s\,\mathrm{id}_{K^\prime}$.
The identity $P\Delta_{m,n}^{-1}=\Delta_{m',n'}^{-1}P$ shows that $\iota$ is adjoint to $\pi$
for the perfect pairings
\[
\langle u,v\rangle_\Delta=u^{\mathsf T}\Delta^{-1}v\bmod\Z
\]
on the $p$-primary parts. Since $\pi$ is surjective, $\iota$ is injective and
\[
  \operatorname{im}\iota=(\ker\pi)^\perp=K[p^s]^\perp.
\]
The last group contains $p^sK$ and has order $|K|/|K[p^s]|=|p^sK|$.
Thus both signed reflection and the map $\pi(a)\mapsto p^sa$ identify the additive group
of $K'$ with the ideal $p^sK$.
\end{proof}

\begin{corollary}\label{cor:reduced}
If $s>0$ and $K'\ne0$, the projection $\pi$ has no additive section.
\end{corollary}

\begin{proof}
Every nonzero subgroup of $K$ contains an element of order $p$ and hence meets $K[p^s]=\ker\pi$
nontrivially.
\end{proof}

\emph{Folding at $31$.} Take $p=31$, $K=K_{4,247}(31)$ and $K'=K_{4,7}(31)$.
Evaluate $x$ at the roots of $A_4$ in $\Z_{31}$ lifting $15$ and $21$, in that order.
By Example~\ref{bp:ex:47} and the proof of \hyperref[thm:C]{Theorem~C} these evaluations
identify the two rings and their projection as follows.
\[
\begin{tikzcd}[column sep=large,row sep=1.2em]
K \arrow[r,"\sim"] \arrow[d,"\pi"'] &
\Z/31^3\Z\times\Z/31^2\Z \arrow[d,"{(a,b)\,\mapsto\,(a\bmod 31^2,\,b\bmod 31)}"] \\
K' \arrow[r,"\sim"] & \Z/31^2\Z\times\Z/31\Z
\end{tikzcd}
\]
The diagram commutes because $\pi$ fixes $x$. Signed reflection embeds the additive group
of $K'$ as $31K$ and satisfies $\pi\iota=31\,\mathrm{id}_{K'}$ by Remark~\ref{rem:limits}.
Corollary~\ref{cor:reduced} rules out every additive section of this projection.

\subsection{Computing the depths}\label{sec:iteration}

\begin{proposition}[Depth by iteration]\label{prop:iteration}
For an allowed trace $\lambda$, any lift $a$ in an unramified coefficient ring, and $d\ge2$, one has
\[
e(\lambda)\ge d\quad\Longleftrightarrow\quad C_p\bigl(F_p^{\circ(d-2)}(a)\bigr)\equiv0\pmod{p^{d-1}} .
\]
\end{proposition}

\begin{proof}
Put $\mu=\lambda^{p^{d-2}}$. By Lemmas~\ref{lem:precision} and~\ref{lem:canonical}(b),
\[
 F_p^{\circ(d-2)}(a)\equiv F_p^{\circ(d-2)}(\alpha(\lambda))=\alpha(\mu)\pmod{p^{d-1}}.
\]
By Proposition~\ref{prop:depth}, $v_p(C_p(\alpha(\mu)))=e(\mu)-1=e(\lambda)-1$, the last
equality by Frobenius invariance. Applying $C_p$ to the congruence gives the assertion.
\end{proof}

One gcd at each depth suffices for all the roots of $R'$.
Put $S_1=R'$. For $d\ge2$ choose a monic lift $G\in\Z_p[X]$ of $S_{d-1}$ and let $T$ be the
remainder of $C_p(F_p^{\circ(d-2)}(X))$ modulo $G$.
Then
\[
S_d=\gcd\Bigl(S_{d-1},\ \overline{T/p^{d-2}}\Bigr)
\]
has precisely the roots of $R'$ of depth at least $d$.
For $d=2$ this is Proposition~\ref{prop:depth}.
Suppose $d\ge3$ and the assertion holds for $S_{d-1}$.
Over a splitting unramified ring let $\gamma$ be a root of $G$ lifting $\lambda$.
Then
\[
 T(\gamma)=C_p\bigl(F_p^{\circ(d-3)}(F_p(\gamma))\bigr).
\]
Since $F_p(\gamma)$ lifts $\lambda^p$ and $e(\lambda^p)=e(\lambda)\ge d-1$, Proposition~\ref{prop:iteration}
gives $T(\gamma)\equiv0\pmod{p^{d-2}}$. The roots of $G$ are distinct modulo $p$, so their
Vandermonde determinant is a unit. As $\deg T<\deg G$, every coefficient of $T$ is therefore
divisible by $p^{d-2}$. Now $\overline{T/p^{d-2}}(\lambda)=0$ precisely when $T(\gamma)\equiv0\pmod{p^{d-1}}$.
Applying Proposition~\ref{prop:iteration} to $\gamma$ gives the claim.

Thus the multiplicity at exponent $s+d$ in \hyperref[thm:D]{Theorem~D} is $\deg S_d-\deg S_{d+1}$
for $d\ge1$. The counts for the smaller exponents also require $\rho$.
We have
\[
\rho=\deg\gcd\bigl(R',\bar C_p^{\,\prime}\bigr),
\]
by Proposition~\ref{bp:prop:derivative} and the proof of Corollary~\ref{bp:cor:mult}, since
$R'$ is squarefree and its roots are allowed.

\section{The prime two (Theorem~E)}\label{sec:dyadic}

For an odd prime $p$, \hyperref[thm:D]{Theorem~D} removes the $p$-parts of $M$ and $N$
separately. At $2$ both paths fold onto the path with $\gcd(M,N)-1$
vertices. Put
\[
 d=\gcd(M,N),\qquad a=v_2(d),\qquad b=\max\{v_2(M),v_2(N)\},
 \qquad h=b-a .
\]
Thus $a$ and $b$ are the two valuations in increasing order.
The $2$-primary ring depends only on $d$ and $b$. When $h=0$,
folding onto the square of side $d-1$ gives an isomorphism at $2$.
For example, the $5\times17$ rectangle has $M=6$, $N=18$ and $d=6$.
Since both valuations are $1$, its $2$-primary ring is that of the
$5\times5$ square.

\Needspace{17\baselineskip}
\begin{theorem}[The prime two, Theorem~E]\label{two:thm:main}
For every $m,n\ge1$ there is an isomorphism of abelian groups
\begin{equation}\label{two:eq:list}
\boxed{\displaystyle
K_{m,n}(2)\simeq
   \bigl(\dycyc{b+3}\bigr)^{d-1-a}\ \oplus\
   \bigoplus_{j=1}^{a}\dycyc{b-a+2j}.}
\end{equation}
Give $K=K_{m,n}(2)$ the ring structure with the projection of the
upper left corner grain as unit. Signed folding $P_{M,d}\otimes P_{N,d}$ induces a surjective
ring homomorphism $\pi\colon K\to K_{d-1,d-1}(2)$ with
\begin{equation}\label{two:eq:fold}
  \ker\pi=K[2^h],\qquad K/K[2^h]\simeq K_{d-1,d-1}(2)
  \quad\text{as rings}.
\end{equation}
Here $K[2^h]=\{u\in K:2^hu=0\}$. As an additive group the kernel is
$(\Z/2^h\Z)^{d-1}$. The adjoint of folding is signed reflection, with image $2^hK$.
The empty square has zero ring.
\end{theorem}

For $d=1$ the $2$-primary part is trivial. On an $n\times n$ square with
$n$ even, we have $a=b=0$ and hence $K_{n,n}(2)\simeq(\Z/8\Z)^n$
as abelian groups. The table gives the exponents $e$ of the cyclic
factors $\Z/2^e\Z$, with multiplicities in parentheses.
\begin{center}
\begin{tabular}{@{}lrrrl@{}}
\toprule
Rectangle & $d$ & $a$ & $b$ & Smith exponents at $2$\\
\midrule
$6\times6$   &7&0&0& $3^{(6)}$\\
$7\times7$   &8&3&3& $2,4,6^{(5)}$\\
$15\times15$ &16&4&4& $2,4,6,7^{(11)},8$\\
$15\times31$ &16&4&5& $3,5,7,8^{(11)},9$\\
\bottomrule
\end{tabular}
\end{center}

\runinhead{Proof in outline}
Folding leaves the two relations of the common square, one of them
multiplied by $2^h$. We separate the roots of its path polynomial
according to their reduction modulo $2$. The roots with nonzero
reduction account for $d-2^a$ cyclic summands of order $2^{b+3}$.
For the roots reducing to zero it suffices to treat the square of
side $2^a-1$.

On this square let $G$ be multiplication by the translated path
polynomial. We find the Smith exponents below $a+3$ from $G$ and
those above $a+3$ from $G^{-1}$. In both cases we use the same
recurrence over $\F_2$ to evaluate the leading Hankel minors.

\subsection{The common square}\label{two:sec:common}

Put $\mathcal U_0=0$ and $\mathcal U_r(t)=U_{r-1}(t/2)$ for $r\ge1$.
Thus $\mathcal U_1=1$, $\mathcal U_{r+1}=t\mathcal U_r-\mathcal U_{r-1}$, and for $t=z+z^{-1}$
we have
\[
 \mathcal U_r(t)=\frac{z^r-z^{-r}}{z-z^{-1}},\qquad V_r(t)=z^r+z^{-r}.
\]
These identities give $\mathcal U_{rs}=\mathcal U_r\,\mathcal U_s(V_r)$,
$V_r=\mathcal U_{r+1}-\mathcal U_{r-1}$ for $r\ge1$ and $V_{2r}=V_r^2-2$.

With $x=t+2$, the two polynomials $A_m(x)$ and $A_n(-x)$ become
$\mathcal U_M(t)$ and $(-1)^n\mathcal U_N(t+4)$ by~\eqref{eq:chebdict}.
It follows from~\eqref{eq:completion} that
\begin{equation}\label{two:eq:ring}
 K_{m,n}(2)\simeq\Z_2[t]/(\mathcal U_M(t),\mathcal U_N(t+4)).
\end{equation}
\runinhead{Removing odd multiples}
Interchange $M,N$ if necessary so that $v_2(M)=a$. Modulo $2$ the
translation by $4$ disappears. We claim that the gcd of the two relations
in~\eqref{two:eq:ring} is then $\overline{\mathcal U}_d$. Indeed,
$\mathcal U_{r+s}=\mathcal U_r\mathcal U_{s+1}-\mathcal U_{r-1}\mathcal U_s$
and consecutive polynomials are coprime. Thus the gcd of $\mathcal U_{r+s}$
and $\mathcal U_r$ equals that of $\mathcal U_s$ and $\mathcal U_r$,
with multiplicities. The Euclidean algorithm gives the claim.

The ring in~\eqref{two:eq:ring} is finite over $\Z_2$, so every maximal
ideal contains $2$. For $d=1$ the reduction modulo $2$ is the zero ring,
hence so is the ring itself. Assume $d\ge2$.

Write $M=dM_0$ and $N=2^h dN_0$ with $M_0,N_0$ odd. By the gcd
calculation every maximal ideal contains $\mathcal U_d$ and hence also
$V_d=t\mathcal U_d-2\mathcal U_{d-1}$. Since $\mathcal U_{M_0}(0)=\pm1$,
the factor $\mathcal U_{M_0}(V_d)$ is a unit. The relation
$\mathcal U_M=\mathcal U_d\mathcal U_{M_0}(V_d)=0$ now gives $\mathcal U_d=0$.
Conversely $\mathcal U_d$ divides $\mathcal U_M$, so we may replace the
first relation by $\mathcal U_d$ without changing the ideal. Put
\[
 R=\Z_2[t]/(\mathcal U_d(t)),\qquad g=\mathcal U_d(t+4)\in R.
\]
Each doubling of $d$ in the second relation contributes a factor of $2$
up to a unit. Indeed, the recurrence gives
$\mathcal U_{d-1}^2-\mathcal U_d\mathcal U_{d-2}=1$.
Hence $V_d=-2\mathcal U_{d-1}$ in $R$ with $\mathcal U_{d-1}$ a unit.
In particular $V_d(t+4)\equiv-2\mathcal U_{d-1}(t)\pmod{4R}$.
Writing $v_i=V_{2^i d}(t+4)/2$, we get
$v_0\equiv-\mathcal U_{d-1}\pmod{2R}$ and $v_{i+1}=2v_i^2-1$.
Thus every $v_i$ is a unit, and
\[
 \mathcal U_N(t+4)=g\prod_{i=0}^{h-1}V_{2^i d}(t+4)\,
 \mathcal U_{N_0}(V_{2^h d}(t+4))\ \in\ 2^h g R^\times .
\]
The last factor is a unit since $N_0$ is odd.

\runinhead{Signed folding}
We have obtained $K\simeq R/(2^h g)$ and $K_{d-1,d-1}(2)\simeq R/(g)$.
Since $h=b-v_2(d)$, the first presentation depends only on $d$ and $b$.
The natural projection fixes $t$. To see its effect on vertices, recall from
Proposition~\ref{prop:diagram} that $(i,j)$ represents
$\mathcal U_i(-t)\mathcal U_j(t+4)$. Extend $\mathcal U_i$ to negative
indices by $\mathcal U_{-i}=-\mathcal U_i$. The identity
\[
 \mathcal U_{d+i}+\mathcal U_{d-i}=V_i\mathcal U_d
\]
gives odd symmetry about $d$ modulo $\mathcal U_d$. Together with odd symmetry
about $0$ this gives period $2d$. Applied in the two coordinates $-t$ and
$t+4$, the rule is exactly $P_{M,d}\otimes P_{N,d}$ of Section~\ref{sec:wild}.

The kernel of the projection is $gR/2^h gR$. Since $R$ is free of
rank $r=d-1$ over $\Z_2$, we have $2^h y\in2^h gR$ if and only if
$y\in gR$. Thus the kernel is exactly $K[2^h]$, proving~\eqref{two:eq:fold}.

Put $f(t)=\mathcal U_d(t)$, so $g(t)=f(t+4)$. The complex roots of $f$
lie in $(-2,2)$, whereas those of $g$ lie in $(-6,-2)$.
Thus $f$ and $g$ are coprime over $\Q$ and over $\Q_2$.
Multiplication by $g$ is injective on $R$ and gives
\[
 R/2^hR\xrightarrow{\ \sim\ }gR/2^h gR=\ker\pi,
 \qquad y\longmapsto gy .
\]
Write $P=P_{M,d}\otimes P_{N,d}$. As in Section~\ref{sec:reduced},
$P$ intertwines the two Laplacians. Hence $P^{\mathsf T}$ induces the
adjoint of $\pi$ for the perfect Laplacian pairings. Its image is
$(\ker\pi)^\perp=K[2^h]^\perp=2^hK$, where the last equality follows
by inclusion and comparison of orders. In particular, signed reflection
identifies the additive group of the square at $2$ with the ideal $2^hK$.

Let $G$ be the matrix of multiplication by $g$ in the power basis of
$R$. The common square has presentation matrix $G$ and the rectangle
has presentation matrix $2^hG$. Thus we obtain the Smith exponents
of the rectangle by adding $h$ to each exponent of the square.

\subsection{Reduction to a power of two}\label{two:sec:split}

Write $d=qu$ with $q=2^a$ and $u$ odd. The factorisation
\[
 f(t)=\mathcal U_q(t)C(t),\qquad C(t)=\mathcal U_u(V_q(t))
\]
separates the roots reducing to zero from all the others.

\begin{proposition}\label{two:prop:split}
With the coordinates ordered so that $v_2(M)=a$, there is an
isomorphism of rings
\begin{equation}\label{two:eq:split}
 K_{m,n}(2)\ \simeq\
 K_{q-1,2^b-1}(2)\ \times\
 (\Z/2^{b+3}\Z)[t]/(C(t)).
\end{equation}
A rectangle with an empty side has zero ring.
\end{proposition}

\begin{proof}
Modulo $2$, successive doubling gives $V_q=t^q$ and
$\mathcal U_q=t^{q-1}$. Since $u$ is odd, $C(0)\equiv1\pmod2$.
The two factors of $f$ thus have odd resultant, and
\[
 R\simeq \Z_2[t]/(\mathcal U_q)\times R_*,
 \qquad R_*=\Z_2[t]/(C).
\]
In the first factor $C(t+4)$ is a unit. The relation $2^h g=0$
therefore gives the first ring in~\eqref{two:eq:split} by
Section~\ref{two:sec:common}, since $2^h q=2^b$.

In $R_*$ both $t$ and $\Delta=t^2-4$ are units. Differentiating the
Laurent formula gives the polynomial identities
\begin{equation}\label{two:eq:der}
 \Delta f'=d V_d-tf,\qquad V_d'=d f.
\end{equation}
In $R_*$ it follows that $\Delta f'=-2d\mathcal U_{d-1}$, so
$f'\in 2d R_*^\times$. Differentiating~\eqref{two:eq:der} gives
\[
 \Delta f^{(j+1)}+(2j+1)t f^{(j)}+(j^2-d^2)f^{(j-1)}=0
 \qquad(j\ge1).
\]
Since $f=0$ in $R_*$, induction gives $f^{(k)}\in f'R_*$ for all
$k\ge1$. Thus in this ring
\[
 g=4f'+\sum_{k=2}^{d-1}\frac{4^k}{k!} f^{(k)}
       \in 4 f'(1+2R_*),
\]
as $v_2(4^k/k!)\ge k+1$. Hence $2^h gR_*=2^{b+3}R_*$.
\end{proof}

Since $C$ is monic of degree $q(u-1)=d-q$, the second factor
in~\eqref{two:eq:split} contributes $d-q$ copies of $\Z/2^{b+3}\Z$.
For odd $d$ this accounts for the whole group. When $q=2$, the
remaining square has $\mathcal U_2(t)=t$ and
$\mathcal U_2(t+4)\equiv4\pmod{t}$, so its single exponent becomes
$h+2$ on the rectangle. It remains to find the
Smith exponents of $G$ for $d=2^a\ge4$.

\Needspace{14\baselineskip}
\subsection{The two moment matrices}\label{two:sec:moments}

To put $G$ in Hankel form, pair $u,v\in R$ by the coefficient of
$t^{r-1}$ in the remainder of $uv$ modulo $f$. Denote this coefficient
by $\ell(uv)$. The pairing of $t^i$ with $gt^j$ then depends only on
$i+j$. In the power basis the pairing has matrix
$J=(\ell(t^{i+j}))_{0\le i,j<r}$. It is unimodular, with ones on the
antidiagonal and zeros for $i+j<r-1$.

The $r$ roots of $f$ are $t=\zeta+\zeta^{-1}$ for $\zeta^{2d}=1$,
$\zeta\ne\pm1$, with inverse pairs counted once. Lagrange interpolation
gives $\ell(u)=\sum_{f(t)=0}u(t)/f'(t)$. Over $\Q_2$, the matrices
$JG$ and $d^2JG^{-1}$ have entries $\ell(t^{i+j}g)$ and
$d^2\ell(t^{i+j}g^{-1})$, respectively. Thus they are the Hankel
matrices $(s_{i+j})$ and $(w_{i+j})$ with
\begin{equation}\label{two:eq:mom}
 s_k=\sum_{f(t)=0}t^k\frac{g(t)}{f'(t)},\qquad
 w_k=d^2\sum_{f(t)=0}\frac{t^k}{f'(t)g(t)} .
\end{equation}
Let $e_1\le\cdots\le e_r$ be the Smith exponents of $G$. Since $J$
is unimodular, the exponents of $JG$ are again $(e_i)$. Inverting $G$
negates its exponents and reverses their order, so those of
$d^2JG^{-1}$ are $(2a-e_{r+1-i})$. We allow negative exponents over
$\Q_2$. In particular,
\[
 e>a+3\qquad\Longleftrightarrow\qquad 2a-e<a-3 .
\]
Thus a lemma about the smallest exponents, applied first to $JG$ and
then to $d^2JG^{-1}$, determines both ends of the list.

\begin{lemma}\label{two:lem:minors}
Let $H=(u_{i+j})_{0\le i,j<r}$ be nonsingular over $\Q_2$. Suppose
$v_2(u_k)\ge\min(c+k,T)$ for integers $c,T$. For $0\le k\le 2r-2$ with $c+k<T$, put
$\lambda_k=2^{-c-k}u_k\bmod 2$. Suppose that
\[
  \det(\lambda_{i+j})_{0\le i,j<q}=1\quad\text{in }\F_2
  \quad\text{whenever } q\le r,\quad c+2(q-1)<T .
\]
Then the Smith exponents below $T$ are the integers $c+2i$ with
$0\le i<r$ and $c+2i<T$, each once.
\end{lemma}

\begin{proof}
For a product in a minor of order $q$, suppose $l$ of the selected
positions satisfy $c+i+j<T$. Their row indices are distinct, as are
their column indices. The valuation of the product is at least
\[
 lc+l(l-1)+(q-l)T
 \ \ge\ \sum_{i=0}^{q-1}\min(c+2i,T).
\]
Indeed, each set of $l$ indices has sum at least $l(l-1)/2$.
The expression on the left adds $c+2i$ for $0\le i<l$ and $T$ for
$l\le i<q$. If $c+2(q-1)<T$, the leading minor attains the bound. Indeed,
factoring $2^{c+i}$ from row $i$ and $2^j$ from column $j$ leaves a
matrix of odd determinant. The minimum valuation of the minors of
order $q$ is the sum of the $q$ smallest Smith exponents.
This follows by diagonalising over $\Z_2$ after clearing denominators.
Taking successive differences gives the asserted terms. If there is a
next exponent, the lower bound at the next order makes it at least $T$.
\end{proof}

We shall verify the hypotheses of Lemma~\ref{two:lem:minors} for
$(s_{i+j})$ with $(c,T)=(2,a+3)$ and for $(w_{i+j})$ with
$(c,T)=(0,a-3)$. We first estimate the moments in~\eqref{two:eq:mom}
and then compute their leading residues.

\subsection{A translated Chebyshev polynomial}\label{two:sec:translate}

Work in the splitting field $F=\Q_2(\mu_{2d})$ of $Z^{2d}-1$ over $\Q_2$.
Write $t=2x$ at a root of $f$ and let $X$ be the set of these $x$.
Put $Y(x)=\mathcal U_d(2x)=U_{d-1}(x)$, where $U$ is the Chebyshev polynomial
of the second kind. For $x\in X$ define
\[
  W_x=\frac{Y(x+2)}{2Y'(x)}=\frac{g(2x)}{4 f'(2x)} .
\]
By~\eqref{two:eq:der} and its derivative,
\[
 (x^2-1)Y''+3xY'+(1-d^2)Y=0,\qquad
 (x^2-1)^2 Y'(x)^2=d^2\quad(x\in X).
\]
Indeed, at a root we have $V_d(2x)^2=4$.
Since $Y'(x)=2f'(2x)$, we have
$d^2/(f'(2x)g(2x))=(x^2-1)^2/W_x$.
Substitution in~\eqref{two:eq:mom} gives
\begin{equation}\label{two:eq:weighted}
 s_k=2^{k+2}\sum_{x\in X}x^k W_x,\qquad
 w_k=2^k\sum_{x\in X} x^k (x^2-1)^2/W_x .
\end{equation}

\runinhead{Expansion at infinity}
Normalise the valuation by $v_2(2)=1$. The only integral root of $Y$
is $0$. Indeed,
\[
 2^{-a}Y(x)=\prod_{j=0}^{a-1}T_{2^j}(x)\equiv x\pmod{2\Z[x]},
\]
since $T_1=x$ and $T_{2i}=2T_i^2-1$. Dividing the product by $x$
leaves a polynomial congruent to $1$, hence a unit at every integral
argument in the splitting field. We conclude that $v_2(1/x)>0$ for
every $x\in X\setminus\{0\}$.

Differentiating the differential equation $j-1$ times gives
\[
 (x^2-1)Y^{(j+1)}+(2j+1)xY^{(j)}+(j^2-d^2)Y^{(j-1)}=0
 \qquad(j\ge1).
\]
At a root it follows that
\[
 \frac{Y^{(j+1)}(x)}{Y'(x)}=\frac{Q_j(x)}{(x^2-1)^j},\quad
 Q_0=1,\quad Q_1=-3x,
\]
\[
 Q_j=-(2j+1)xQ_{j-1}+(d^2-j^2)(x^2-1)Q_{j-2}\qquad(j\ge2).
\]
Here $Q_j$ has degree at most $j$ and parity $j$. To expand $W_x$ for
$x\ne0$, introduce the series
\begin{equation}\label{two:eq:series}
 W(z)=\sum_{j\ge0}\frac{2^j}{(j+1)!}\,
        \frac{Q_j(z^{-1})}{(z^{-2}-1)^j}\in1+z\Z_2[[z]] .
\end{equation}
Indeed, $v_2((j+1)!)\le j$ and the $j$th summand has order at least
$j$ in $z$. Since $W(z)\in1+z\Z_2[[z]]$ and $v_2(1/x)>0$, both $W$
and $W^{-1}$ converge at $1/x$ to mutually inverse units. At this
argument the summands of~\eqref{two:eq:series} with $j\ge d-1$ vanish,
since $Y^{(j+1)}(x)=0$. The remaining sum is the Taylor expansion of
$Y(x+2)/(2Y'(x))$, so $W(1/x)=W_x$.

At $x=0$ we use the Taylor expansion directly. The terms with odd $j$
vanish by parity, and for positive even $j$ the coefficient
$2^j/(j+1)!$ is even. Thus $W_0\equiv1\pmod2$.

\subsection{The bounds and the leading residues}\label{two:sec:bounds}

Write $X^*=X\setminus\{0\}$ and
$\sigma_m=\sum_{x\in X^*}x^m$ for $m\in\Z$.
Since $\operatorname{Gal}(F/\Q_2)$ permutes $X^*$, every $\sigma_m$ belongs to $\Q_2$.
Put $\delta=\min_{x\in X^*}v_2(1/x)>0$. For $j>0$ we have
$v_2(\sigma_{-j})\ge j\delta>0$, so $\sigma_{-j}\in2\Z_2$.
Also $\sigma_0=d-2$ is even, and $\sigma_m=0$ for odd $m$ by symmetry.

For positive even $m$, each $x\in X$ comes from two roots of unity.
The two omitted roots $1,-1$ contribute $2$ in total. Hence
\[
  2+2\sigma_m
  =\sum_{\zeta^{2d}=1}\left(\frac{\zeta+\zeta^{-1}}{2}\right)^m
  =\frac{2d}{2^m}
    \sum_{\substack{0\le j\le m\\2d\,\mid\,m-2j}}\binom mj .
\]
In the last sum the terms with $j\ne m/2$ occur in equal pairs
and the central binomial coefficient is even. Thus
$\sigma_m\in -1+2^{a+1-m}\Z_2$, including when $m\ge2d$.

For any $D(z)=\sum_{j\ge0}D_jz^j\in\Z_2[[z]]$ and $l\ge0$, we obtain
\begin{equation}\label{two:eq:trace}
 \sum_{x\in X^*} x^l D(1/x)=\sum_{j\ge0} D_j\sigma_{l-j}
 \ \in\ 2^{\min(0,a+1-l)}\Z_2 .
\end{equation}
The estimate for $\sigma_{-j}$ gives convergence. When $l\le a$,
$\sigma_{l-j}$ is odd precisely for $l-j$ positive and even.
Hence the reduction of the sum modulo $2$ is
$[z^l]\bigl(z^2\bar D(z)/(1+z^2)\bigr)$.

For $s_k$ take $l=k$ and $D=W$. For $w_k$ the factor $(x^2-1)^2$
raises the degree in the trace from $k$ to $k+4$, since
\[
  x^k(x^2-1)^2/W_x=x^{k+4}D(1/x),\qquad D(z)=(1-z^2)^2/W(z).
\]
In~\eqref{two:eq:weighted} the root $0$ contributes to the sums only
at $k=0$, where both contributions are units. Restoring the powers
of $2$ in front of the sums gives
\begin{equation}\label{two:eq:bounds}
 v_2(s_k)\ge\min(k+2,a+3),\qquad
 v_2(w_k)\ge\min(k,a-3).
\end{equation}

\runinhead{The two series over $\F_2$}
Write $B(z)=(1+z^2)/\bar W(z)$. Since $Q_1=-3x$,
we have $B=1+z+O(z^2)$. Set
\begin{equation}\label{two:eq:LH}
 L(z)=1+\frac{z^2}{B(z)},\qquad
 H(z)=1+\frac{B(z)+1+z}{z^2}.
\end{equation}
The coefficient rule from~\eqref{two:eq:trace} gives
\[
 2^{-k-2}s_k\bmod 2=[z^k]L \quad(k<a+1),\qquad
 2^{-k}w_k\bmod 2=[z^k]H \quad(k<a-3).
\]
In each series the initial summand $1$ comes from $x=0$. For $w_k$
the nonzero roots contribute $[z^{k+4}](z^2B)=[z^{k+2}]B$. This
accounts for the two omitted coefficients of $B$ in~\eqref{two:eq:LH}.

\subsection{The common recurrence}\label{two:sec:binary}

To evaluate the leading Hankel minors we need only one recurrence,
common to $L$ and $H$. Since $d$ is even, the recurrence for $Q_j$ gives
$\bar Q_{2i+1}=x$ and $\bar Q_{2i+2}=x^2$ for all $i\ge0$. Indeed,
an even step multiplies by $x$, and the next step replaces $x^2$ by
$x^3+(x^2+1)x=x$. The coefficient $2^j/(j+1)!$ is odd exactly when
$j+1$ is a power of $2$, since $v_2(n!)$ equals $n$ minus the number of
ones in its binary expansion. For $j=2^s-1$, $s\ge1$, the reduced
summand of~\eqref{two:eq:series} is
\[
  \frac{z^{-1}}{(z^{-2}+1)^{2^s-1}}
   =\frac{1+z^2}{z^3}\left(\frac{z}{1+z}\right)^{2^{s+1}} .
\]
Adding the constant term gives
\[
  \bar W=1+\frac{1+z^2}{z^3}S,\qquad
  S=\sum_{i\ge2}\left(\frac{z}{1+z}\right)^{2^i},
  \qquad S+S^2=\left(\frac{z}{1+z}\right)^4.
\]
It follows from $L=1/(1+z^2)+S/z$ that $L+zL^2=1/(1+z)$.
Substitute $L=1+z^2/B$ to get $B^2+(1+z)B+z^3(1+z)=0$.
Replacing $B$ by $1+z+z^2+z^2H$ gives
\[
 (1+z)L=1+z(1+z)L^2,\qquad (1+z)H=1+z^2 H^2 .
\]
Let $c_i$ denote the coefficients of either $L$ or $H$. Comparing the
constant terms and then the coefficients of $z^{2n+2}$ in the respective
identities gives
\begin{equation}\label{two:eq:binary}
 c_0=1,\qquad c_{2n+2}+c_{2n+1}=c_n\quad(n\ge0).
\end{equation}

The binary Hankel determinant criterion of Guo, Han and Wu
\cite[Theorem~1.5]{GHW} now applies. We prove the implication we need.

\begin{lemma}\label{two:lem:binary}
For every sequence satisfying~\eqref{two:eq:binary} in $\F_2$, one has
\[
  \det(c_{i+j})_{0\le i,j<q}=1\qquad (q\ge1).
\]
\end{lemma}

\begin{proof}
Let $\lambda(t^i)=c_i$ and put $(u,v)=\lambda(uv)$ on $\F_2[t]$.
By~\eqref{two:eq:binary} on monomials and additivity of squaring,
\[
  (tu,tu)+(tu,u)=\lambda(u)\qquad\text{for all }u\in\F_2[t].
\]
Starting with $q_0=1$, suppose that monic polynomials $q_i$ of degree
$i$ for $0\le i\le n$ are orthonormal. Set $q_{-1}=0$ and
$\epsilon=(tq_n,q_n)$. By symmetry of multiplication by $t$ and
monicity, $tq_n$ is orthogonal to $q_i$ for $i<n-1$ and has pairing
$1$ with $q_{n-1}$ if $n>0$. Hence
\[
 q_{n+1}=tq_n+\epsilon q_n+q_{n-1}
\]
is orthogonal to its predecessors. Its self-pairing equals
$\lambda(q_n)+\epsilon+\epsilon^2+(q_{n-1},q_{n-1})=1$, since
$\lambda(q_n)=(q_n,1)$ is $1$ precisely when $n=0$. The monic
change of basis proves the lemma.
\end{proof}

\subsection{The elementary divisors}\label{two:sec:finish}

\begin{proof}[Conclusion of the proof of {\hyperref[two:thm:main]{Theorem~E}}]
First suppose $d=2^a\ge4$. For the two series $L$ and $H$ of
Section~\ref{two:sec:bounds},
Lemma~\ref{two:lem:binary} gives the leading Hankel determinants
required by Lemma~\ref{two:lem:minors}. With the bounds
in~\eqref{two:eq:bounds} we can therefore apply the latter lemma to
both matrices in~\eqref{two:eq:mom}.

Below $a+3$ the exponents of $G$ are the positive even integers in
that range, each once. The exponents of $d^2JG^{-1}$ below $a-3$
are the nonnegative even integers in that range, each once.
Subtracting these from $2a$ gives the exponents of $G$ above $a+3$.
There are none for $a\le3$.

All remaining exponents equal $a+3$. Since $d-1=2^a-1\ge a$, the
full multiset is
\[
 \{2,4,\ldots,2a\}\ \sqcup\ \{(a+3)^{(d-1-a)}\}.
\]
When $a+3$ is even and $a+3\le2a$, the first set already includes one
copy of $a+3$.

Return to arbitrary $d$ and put $q=2^a$. The calculation for the
square of side $q-1$ also holds for $q=1,2$ by the cases treated
above. Adding $h=b-a$ to its $q-1$ exponents gives those of the first
ring in~\eqref{two:eq:split}. The second adds $d-q$ copies of $b+3$.
This proves~\eqref{two:eq:list}.
\end{proof}

\runinhead{Order and exponent}
Summing the exponents, and then taking their maximum, gives
\[
 v_2(|K_{m,n}|)=(b+3)(d-1)-2a,\qquad
 v_2(\exp K_{m,n})=
 \begin{cases}
 0&d=1,\\
 b+1&d=2,\\
 b+\max(3,a)&d\ge3 .
 \end{cases}
\]
The second expression also gives the valuation of the order of the
corner grain. In a ring with identity, an integer annihilates the
additive group precisely when it annihilates the unit.

The all-ones class can have smaller order. On the $15\times15$ square
the $2$-parts of the orders of the corner grain and the all-ones class
are $2^8$ and $2^6$, respectively. The latter follows from
\cite{ABDKLSSTT}, where the $2$-adic valuation of the order of the
all-ones class is computed for every wired square. For odd $n$ that
paper presents a folded quotient of the $n\times n$ square by two
shifted Chebyshev polynomials, as in~\eqref{eq:introring} for
$K_{m,n}$. The thesis~\cite{Tab} treats the order of the all-ones
class at all primes.

\section{The two-row strip and Wall's question}\label{sec:towards}\label{sec:discussion}

We now know the elementary divisors for every rectangle.
We return to the question about primes raised in the introduction.
For which odd primes $p$ can the sum of the two generators in the first column of a $2\times n$
strip have order divisible by $p^2$ when $p\nmid 3N$?
The restriction rules out the increase in order caused by repetition.

\subsection{The two summands}

\begin{proposition}\label{prop:strip}
For every odd prime $p$ and every $n\ge1$,
\[
K_{2,n}(p)\;\simeq\;\Z_p/(\Fib_{2n+2})\;\oplus\;\Z_p/\bigl(U_n(5/2)\bigr),
\]
After projection to the $p$-primary part, the sum of the two grains in the first column generates
the first summand and their difference generates the second.
The first values of $U_n(5/2)$ for $n\ge1$ are $5,24,115,551,\dots$.
\end{proposition}

\begin{proof}
Since $2$ is a unit in $\Z_p$, the factors $x-1$ and $x-3$ of $A_2$ are comaximal.
Evaluation at $1$ and $3$ in~\eqref{eq:completion} gives
\[
 K_{2,n}(p)\simeq\Z_p/(A_n(-1))\oplus\Z_p/(A_n(-3)).
\]
The grains $e_{11}$ and $e_{21}$ in the first column correspond to $1$ and $2-x$ by Corollary~\ref{cor:sandpile}.
Their sum maps to $(2,0)$ and their difference to $(0,2)$.

By~\eqref{eq:chebdict}, $A_n(-3)=(-1)^nU_n(5/2)$ and $A_n(-1)=(-1)^nU_n(3/2)$.
Put $\varphi=(1+\sqrt5)/2$. Since $\varphi^2+\varphi^{-2}=3$, Lemma~\ref{lem:laurent}(c)
and Binet's formula give
\[
 U_n(3/2)=\Phi_N(\varphi^2)
 =\frac{\varphi^{2N}-\varphi^{-2N}}{\varphi^2-\varphi^{-2}}
 =\Fib_{2N}.\qedhere
\]
\end{proof}

\Needspace{18\baselineskip}
\subsection{Integer traces and Wall's question}\label{bp:sec:integer}

For $p\ge7$, take $2N=p-\bigl(\frac5p\bigr)$. The Fibonacci sequence has the same period
modulo $p$ and $p^2$ precisely when $p^2\mid\Fib_{2N}$ \cite{Wal,SS}.
Such a prime is called a \emph{Wall--Sun--Sun prime}.
We show that this condition puts four linear rows in $\cE_p$, all of the same depth.

\Needspace{12\baselineskip}
\begin{proposition}\label{prop:classical}
Let $p\ge7$ be prime. Write $\alpha(c)\in\Z_p$ for the canonical lift of $c\bmod p$.
\begin{enumerate}[label=\textup{(\alph*)},leftmargin=*]
\item $e(1)=v_p\bigl(\Fib_{p-(\frac5p)}\bigr)$.
Thus $X-1$ and $X+1$ occur in $\cE_p$ precisely at the Wall--Sun--Sun primes.
They have depth at least three precisely when $p^3\mid\Fib_{p-(\frac5p)}$.
\item We have $e(5)=e(1)$ and
\[
  \alpha(5)+\alpha(-5)\equiv5\bigl(\alpha(1)+\alpha(-1)\bigr)\pmod{p^2}.
\]
Thus $X-5$ and $X+5$ occur in $\cE_p$ precisely when $X-1$ and $X+1$ do.
In that case $5$ and $-5$ are double roots of $\bar C_p$.
\item For $c\in\{1,2,3\}$ with $p\nmid c(c^2-16)$, we have $e(c)=v_p\bigl(V_p(c+2)-(c+2)\bigr)$.
\end{enumerate}
\end{proposition}

\begin{proof}
(a) Put $\varepsilon=\bigl(\frac5p\bigr)$ and $2N=p-\varepsilon$.
The parameters of $-1$ are the roots of $T^2-3T+1$, whose discriminant is $5$.
Modulo $p$, Frobenius fixes them if $\varepsilon=1$ and interchanges them if $\varepsilon=-1$.
Thus each parameter $\xi$ satisfies $\xi^p=\xi^\varepsilon$, so $\xi^{2N}=1$.
The strip supports the trace $1$ by Lemma~\ref{lem:support}.
Since $p\nmid 3N$, the exponent of $p$ in the order of its summand is $e(1)$ by Corollary~\ref{cor:independence}.
Proposition~\ref{prop:strip} identifies that exponent with $v_p(\Fib_{2N})$.

(b) Take a parameter $z$ of $-1$ and put $x=\alpha(-1)$.
The identities $\theta(-z)=4-\theta(z)$ and $\theta(z^2)=4\theta(z)-\theta(z)^2$ give $\theta(-z)=5$
and $\theta(z^2)=-5$. Teichm\"uller lifting commutes with negation and squaring, so $\alpha(5)=4-x$
and $\alpha(-5)=4x-x^2$. The parameters of $1$ are primitive sixth roots of unity, whence
$\alpha(1)=1$. We obtain
\[
 \alpha(5)+\alpha(-5)=(4-x)(1+x),\qquad \alpha(1)+\alpha(-1)=1+x.
\]
The factor $4-x\equiv5\pmod p$ is a unit. Taking valuations gives $e(5)=e(1)$.
The congruence follows from $(4-x)(1+x)-5(1+x)=-(1+x)^2$ and $1+x\in p\Z_p$.
Finally, $5^2-16=9$ is a nonzero square in $\F_p$, so Corollary~\ref{bp:cor:mult}(b) gives
the double roots whenever these rows occur.

(c) The parameters of $1,2,3$ have orders $6,4,3$, respectively.
Their Teichm\"uller lifts have the same orders, so $\alpha(c)=c$.
By Lemma~\ref{lem:canonical}(b), $F_p(c)=c$. For allowed $c$, Proposition~\ref{prop:depth}
now gives
\[
 e(c)=v_p\bigl(F_p(c)+F_p(-c)\bigr)=v_p\bigl(c+2-V_p(c+2)\bigr).\qedhere
\]
\end{proof}

We tested $V_p(t)\equiv t\pmod{p^2}$ with $t=2+\lambda$ for the four integers $1\le\lambda\le4$.
Only $1$ and $3$ are roots of $A_2$. We include $2$ for comparison.
At the excluded trace $4$ the congruence tests whether $\bar C_p(4)=0$, since $pC_p(4)=6-V_p(6)$.

We searched all $144{,}449{,}536$ odd primes $p<3\cdot10^9$. The column $a(\lambda)$ applies
only when $\lambda$ is allowed modulo $p$. The table lists all solutions, each with
$v_p(V_p(t)-t)=2$. In the fourth column $\xi+\xi^{-1}=t$.

\begin{center}
\begin{tabular}{@{}cccll@{}}
\toprule
$\lambda$ & $a(\lambda)$ & $t$ & Unit $\xi$ & Primes found\\
\midrule
$1$ & $3$ & $3$ & $(3+\sqrt5)/2$ & none\\
$2$ & $2$ & $4$ & $2+\sqrt3$ & $103$, $2{,}297{,}860{,}813$\\
$3$ & $3$ & $5$ & $(5+\sqrt{21})/2$ & $46{,}179{,}311$\\
$4$ (excluded) & --- & $6$ & $3+2\sqrt2$ & $13$, $31$, $1{,}546{,}463$\\
\bottomrule
\end{tabular}
\end{center}

For a fixed strip we must also impose the support condition.
Let $p$ be odd and $p\nmid 3N$. By \hyperref[thm:B]{Theorem~B}, the group $K_{2,n}(p)$ contains
an element of order $p^2$ precisely when some allowed $\lambda\in\{1,3\}$ satisfies
\[
 e(\lambda)\ge2\qquad\text{and}\qquad b(\lambda)\mid N.
\]
Indeed, $A_2(x)=(x-1)(x-3)$ and $a(\lambda)=3$ for these traces.
At $p=5$ the table $\cE_p$ is empty by Corollary~\ref{cor:tablebound}.
For $p\ge7$, the first column sum can therefore have order divisible by $p^2$ on such a strip
exactly when $p$ is a Wall--Sun--Sun prime. The choice $2N=p-\bigl(\frac5p\bigr)$ then suffices.

The column difference gives another possibility.
At $p=7$ the trace $3=-4$ is excluded. For $p>7$ the depth condition at $3$ is $V_p(5)\equiv5\pmod{p^2}$
by Proposition~\ref{prop:classical}(c).

For instance, take $p=46{,}179{,}311$. The table gives $e(3)=2$ and $e(1)=1$. Put
\[
 B=(p-1)/2=5\cdot17^2\cdot19\cdot29^2.
\]
For a root $\xi$ of $Z^2-5Z+1$ modulo $p$, repeated squaring gives $\xi^B=1$ and $\xi^{B/\ell}\ne1$
for $\ell=5,17,19,29$. Thus $\xi$ has odd order $B$, so $b(3)=B$.
Among the strips with $p\nmid N$, the first to have an element of order $p^2$ is the $2\times23{,}089{,}654$
strip.

\subsection{Depth three}\label{sec:frequency}

Fix an odd prime $p$. Which rows of $\cE_p$ have depth at least three?
Since $e(\lambda)=e(-\lambda)$, we first group the rows by the Frobenius orbits of $\lambda^2$.
Write $C_p(X)=D_p(X^2)$, where $D_p\in\Z[Y]$ has degree $h=(p-1)/2$.
For a row $g_j$ with root $\lambda_j$ put
\[
 f_j^*=[\F_p(\lambda_j^2):\F_p].
\]
If $-\lambda_j$ is a Galois conjugate of $\lambda_j$, then $f_j^*=f_j/2$.
Otherwise $f_j^*=f_j$. The rows with $f_j^*=1$ come from roots $\mu\in\F_p\setminus\{0,16\}$
of $\bar D_p$. A square $\mu$ gives two linear rows and a nonsquare gives the single row
$X^2-\mu$.

\emph{The residue field of the sum.} Let $G\in\Z[X]$ be a monic lift of $E_p$.
By Hensel's lemma, $G=\prod_jG_j$ in $\Z_p[X]$ with $G_j$ monic and $\bar G_j=g_j$.
Put $\cO_j=\Z_p[X]/(G_j)$. Identify the residue class of $X$ with $\lambda_j$.
Since $e_j\ge2$,
\[
 \eta_j=p^{-2}\bigl(\alpha_{\cO_j}(\lambda_j)+\alpha_{\cO_j}(-\lambda_j)\bigr)\in\cO_j,
 \qquad e_j\ge3\ \Longleftrightarrow\ \bar\eta_j=0.
\]
When $f_j^*=f_j/2$ we have $-\lambda_j=\lambda_j^{p^{f_j/2}}$.
By Lemma~\ref{lem:canonical}(c), the $f_j/2$-th power of Frobenius on $\cO_j$ exchanges the
two lifts. The sum is fixed by this power. Thus in both cases $\bar\eta_j$ belongs to $\F_p(\lambda_j^2)$,
a field of $p^{f_j^*}$ elements.

\emph{Testing all rows at once.} We can detect the vanishing of $\bar\eta_j$ by a single
polynomial gcd, without first factoring $E_p$. Suppose the table is nonempty and put
\[
 \cO=\Z_p[X]/(G)\simeq\prod_j\cO_j,\qquad
 \alpha=(\alpha_{\cO_j}(\lambda_j))_j .
\]
Since $E_p$ is squarefree, applying Lemma~\ref{lem:hensel} in each factor gives a unique
root $\gamma$ of $G$ in $\cO$ with $\gamma\equiv X^p\pmod p$.
The endomorphism $\sigma$ given by $\sigma(X)=\gamma$ induces a Frobenius lift in each factor.
One Newton step from $X^p$ gives $\gamma\bmod p^2$.

Put $\kappa=C_p(X)/p$ and $\varepsilon=(F_p(X)-\gamma)/p$.
These belong to $\cO$ since $E_p\mid\bar C_p$ and $F_p(X)\equiv X^p\pmod p$.
Write $\alpha=X+p\delta$. By Lemmas~\ref{lem:precision} and~\ref{lem:canonical}(b),(c),
\[
 \gamma+p\sigma(\delta)=\sigma(\alpha)=F_p(\alpha)\equiv F_p(X)\pmod{p^2}.
\]
It follows that $\bar\delta^{\,p}=\bar\varepsilon$. Taylor expansion gives
\[
 C_p(\alpha)\equiv p\bigl(\kappa+\delta C_p'(X)\bigr)\pmod{p^2}.
\]
By Proposition~\ref{prop:depth}, the $j$th row has depth at least three precisely when the
$j$th component of $\bar\kappa+\bar\delta\,\bar C_p'(X)$ vanishes.
Taking $p$th powers eliminates $\bar\delta$. Thus
\[
 e_j\ge3\ \Longleftrightarrow\ \Psi_p(\lambda_j)=0,\qquad
 \Psi_p\equiv\bar\kappa^{\,p}+\bar\varepsilon\,\bar C_p'(X)^p\pmod{E_p},
\]
where $\Psi_p\in\F_p[X]$ represents the indicated class.

\Needspace{6\baselineskip}
\emph{Computation.} For each odd prime $p<10^5$ with $E_p\ne1$ we computed $\gcd(E_p,\Psi_p)$.
The degrees of the squarefree polynomials $E_p$ sum to $227{,}174{,}156$.
For each irreducible factor of the gcd we recomputed the depth from canonical lifts modulo
$p^6$, using Lemma~\ref{lem:precision}. We used Python with \texttt{python-flint} and checked
the results independently in PARI/GP for $p<5000$.
We found seven rows of depth three at four primes, all with $f_j^*=1$, and no row of greater
depth.
\begin{center}
\begin{tabular}{@{}r l c c c@{}}
\toprule
$p$ & Rows $g_j$ & $f_j$ & $f_j^*$ & $e_j$\\
\midrule
$41$ & $X+20,\ X+21$ & $1$ & $1$ & $3$\\
$61$ & $X^2+26$ & $2$ & $1$ & $3$\\
$101$ & $X+31,\ X+70$ & $1$ & $1$ & $3$\\
$39{,}103$ & $X+12{,}100,\ X+27{,}003$ & $1$ & $1$ & $3$\\
\bottomrule
\end{tabular}
\end{center}

\runinhead{Heuristic}
The seven rows in the table give four Frobenius orbits of squares.
At $41$ the two roots differ by a sign. At $61$ the two signs already lie in one Frobenius
orbit. At each of the four primes, the displayed rows share one depth condition.

In general, discard the factors $Y$ and $Y-16$ of $\bar D_p$ when present, and count each
remaining irreducible factor once. A factor of degree $d$ corresponds to an orbit of squares
with $f_j^*=d$. There is one further identification.
For $p\ge7$, the distinct factors $Y-1$ and $Y-25$ occur together and have the same depth
by Proposition~\ref{prop:classical}(b). Count them as a single choice.
Let $N_{p,d}$ be the resulting number of choices of degree $d$.

For this heuristic we treat the counts as random variables.
Given these counts, suppose a choice of degree $d$ reaches depth at least $k$ with probability
$p^{-(k-2)d}$ for $k\ge3$. This models the successive digits of $\eta_j$ as uniform in $\F_p(\lambda_j^2)$
and independent. Assume independence between choices at each prime, ignoring any further
arithmetic correlations.

A prime counts once even if several choices reach depth three.
To estimate the probability of two such linear choices at the same prime, assume
\[
 \mathbb E N_{p,1}=1+O(p^{-1}),\qquad
 \mathbb E\bigl[N_{p,1}(N_{p,1}-1)\bigr]=O(1).
\]
Assume also that $\mathbb E N_{p,d}=O(1/d)$ uniformly for $d\ge2$.
Let $P_p$ be the probability that at least one linear choice reaches depth three.
The first two terms of inclusion--exclusion give
\[
 0\le \frac{\mathbb E N_{p,1}}{p}-P_p
 \le \frac{\mathbb E[N_{p,1}(N_{p,1}-1)]}{2p^2}=O(p^{-2}).
\]
Choices of higher degree contribute at most $\sum_{d\ge2}O(p^{-d}/d)=O(p^{-2})$.
The probability of a row of depth at least three is therefore $1/p+O(p^{-2})$.
Under these assumptions the expected number of such primes up to $x$ is
\[
 \sum_{\substack{p\le x\\p\text{ odd}}}\frac1p+O(1)\sim\log\log x.
\]
An orbit of squares gives at most two rows, so even the linked pair of linear factors accounts
for at most four. For depth at least four the expected number of rows at $p$ is $O(p^{-2})$,
and the same bound holds for depth at least three with $f_j^*\ge2$.
Both bounds are summable over the primes. An analogous heuristic predicts infinitely many
classical Wieferich primes \cite{CDP} and, for the Fibonacci trace, infinitely many Wall--Sun--Sun
primes.

\Needspace{6\baselineskip}
\begin{conjecture}\label{conj:depth}
\begin{enumerate}[label=\textup{(\alph*)},leftmargin=*]
\item The odd primes $p$ for which some row of $\cE_p$ has $e_j\ge3$ form an infinite set
of relative density zero among the primes.
\item Only finitely many pairs $(p,j)$ have $e_j\ge4$.
\end{enumerate}
\end{conjecture}

\Needspace{9\baselineskip}
\section*{Acknowledgments}
\begingroup\raggedright
Higinio Serrano, Turgay Akyar and Mikhail Shkolnikov are supported by the Simons Foundation,
grant \mbox{SFI-MPS-T-Institutes-00007697}, and the Ministry of Education and Science of
the Republic of Bulgaria, grant \mbox{DO1-239/10.12.2024}.

Lupercio's work was supported by the Simons Foundation under grant \mbox{SFI-MPS-T-Institutes-00007697}
and by the Ministry of Education and Science of the Republic of Bulgaria under grant \mbox{DO1-239/10.12.2024}.
The author thanks Cinvestav for sabbatical leave, during which most of this work was performed,
and the Institute for the Mathematical Sciences of the Americas (IMSA) at the University
of Miami for hospitality and support during the preparation of this work.

\endgroup

\Needspace{16\baselineskip}
\section*{\raggedright\rightskip=8em plus 1fil Declaration of Generative AI and AI-Assisted Technologies in the Writing Process}

\begingroup\hyphenpenalty=10000
During the preparation of this manuscript, the authors used Claude and ChatGPT to refine language and readability, assist with LaTeX typesetting, perform auxiliary computations, and explore or check mathematical arguments. All theorems, proofs, and computations were independently verified by the authors, who take full responsibility for the mathematical accuracy and content of the published article.\par
\endgroup

\paragraph*{Proofs and computations.} Claude (Anthropic) and ChatGPT (OpenAI) helped write Python and PARI/GP code. ChatGPT helped formulate the canonical quotient in \hyperref[thm:D]{Theorem~D} and revise its proof.  ChatGPT and Codex (OpenAI) checked the proof of \hyperref[two:thm:main]{Theorem~E} and wrote Python and C++ code to test it.

\Needspace{10\baselineskip}
\phantomsection


\addcontentsline{toc}{section}{References}
\begin{thebibliography}{99}
\small\setlength{\itemsep}{5pt plus 1pt minus 1pt}
\interlinepenalty=10000
\bibitem{ABDKLSSTT} T.~Akyar, A.~Beliakov, K.~Delchev, N.~Kalinin, E.~Lupercio, H.~Serrano, M.~Shkolnikov, D.~Tabares, and N.~Terekhov, The $2$-adic valuation of the order of the all-ones class in the sandpile group of a square, preprint (2026), \href{https://arxiv.org/abs/2609.10625}{arXiv:2609.10625}.
\bibitem{BdlHN} R.~Bacher, P.~de la Harpe, and T.~Nagnibeda, The lattice of integral flows and the lattice of integral cuts on a finite graph, \emph{Bulletin de la Soci\'et\'e Math\'ematique de France} \textbf{125} (1997), no.~2, 167--198. \href{https://doi.org/10.24033/bsmf.2303}{doi:\allowbreak 10.24033/\allowbreak bsmf.2303}.
\bibitem{Bai} H.~Bai, On the critical group of the $n$-cube, \emph{Linear Algebra and its Applications} \textbf{369} (2003), 251--261. \href{https://doi.org/10.1016/S0024-3795(02)00727-9}{doi:\allowbreak 10.1016/\allowbreak S0024-3795(02)00727-9}.
\bibitem{Big} N.~L.~Biggs, Chip-firing and the critical group of a graph, \emph{Journal of Algebraic Combinatorics} \textbf{9} (1999), 25--45.
\bibitem{CDP} R.~Crandall, K.~Dilcher, and C.~Pomerance, A search for Wieferich and Wilson primes, \emph{Mathematics of Computation} \textbf{66} (1997), no.~217, 433--449. \href{https://doi.org/10.1090/S0025-5718-97-00791-6}{doi:\allowbreak 10.1090/\allowbreak S0025-5718-97-00791-6}.
\bibitem{Dha} D.~Dhar, Self-organized critical state of sandpile automaton models, \emph{Physical Review Letters} \textbf{64} (1990), no.~14, 1613--1616. \href{https://doi.org/10.1103/PhysRevLett.64.1613}{doi:\allowbreak 10.1103/\allowbreak PhysRevLett.64.1613}.
\bibitem{DRSV} D.~Dhar, P.~Ruelle, S.~Sen, and D.-N.~Verma, Algebraic aspects of Abelian sandpile models, \emph{Journal of Physics A: Mathematical and General} \textbf{28} (1995), 805--831. \href{https://doi.org/10.1088/0305-4470/28/4/009}{doi:\allowbreak 10.1088/\allowbreak 0305-4470/\allowbreak 28/\allowbreak 4/\allowbreak 009}. \href{https://arxiv.org/abs/cond-mat/9408022}{arXiv:cond-mat/9408022}.
\bibitem{Eis} D.~Eisenbud, \emph{Commutative Algebra with a View Toward Algebraic Geometry}, Graduate Texts in Mathematics, vol.~150, Springer-Verlag, New York, 1995.
\bibitem{EJ} A.-S.~Elsenhans and J.~Jahnel, The Fibonacci sequence modulo $p^2$ --- an investigation by computer for $p<10^{14}$, preprint (2010), \href{https://arxiv.org/abs/1006.0824}{arXiv:1006.0824}.
\bibitem{EG} M.~Elsheikh and M.~Giesbrecht, Relating $p$-adic eigenvalues and the local Smith normal form, \emph{Linear Algebra and its Applications} \textbf{481} (2015), 330--349. \href{https://doi.org/10.1016/j.laa.2015.05.001}{doi:\allowbreak 10.1016/\allowbreak j.laa.2015.05.001}.
\bibitem{GHW} Y.-J.~Guo, G.-N.~Han, and W.~Wu, Criteria for apwenian sequences, \emph{Advances in Mathematics} \textbf{389} (2021), 107899.
\href{https://doi.org/10.1016/j.aim.2021.107899}{doi:\allowbreak 10.1016/\allowbreak j.aim.2021.107899}.
\bibitem{JNR} B.~Jacobson, A.~Niedermaier, and V.~Reiner, Critical groups for complete multipartite graphs and Cartesian products of complete graphs, \emph{Journal of Graph Theory} \textbf{44} (2003), no.~3, 231--250.
\bibitem{LS} M.~Lang and M.~Shkolnikov, Sandpile monomorphisms and limits, \emph{Comptes Rendus. Math\'ematique} \textbf{360} (2022), 333--341. \href{https://doi.org/10.5802/crmath.291}{doi:\allowbreak 10.5802/\allowbreak crmath.291}.
\bibitem{LMT} R.~Lidl, G.~L.~Mullen, and G.~Turnwald, \emph{Dickson Polynomials}, Pitman Monographs and Surveys in Pure and Applied Mathematics, vol.~65, Longman Scientific \& Technical, Harlow, 1993.
\bibitem{DLMF} F.~W.~J.~Olver, A.~B.~Olde Daalhuis, D.~W.~Lozier, B.~I.~Schneider, R.~F.~Boisvert, C.~W.~Clark, B.~R.~Miller, B.~V.~Saunders, H.~S.~Cohl, and M.~A.~McClain (eds.), \emph{NIST Digital Library of Mathematical Functions}, \url{https://dlmf.nist.gov/}, Release 1.2.8 of 2026-09-15.
\bibitem{Shk} M.~Shkolnikov, Algebraic limits of sandpiles, \emph{International Mathematics Research Notices} (2025), no.~18, rnaf287. \href{https://doi.org/10.1093/imrn/rnaf287}{doi:\allowbreak 10.1093/\allowbreak imrn/\allowbreak rnaf287}. \href{https://arxiv.org/abs/2506.09912}{arXiv:2506.09912}.
\bibitem{Ser} J.-P.~Serre, \emph{Local Fields}, Graduate Texts in Mathematics, vol.~67, Springer-Verlag, New York, 1979.
\bibitem{SS} Z.-H.~Sun and Z.-W.~Sun, Fibonacci numbers and Fermat's last theorem, \emph{Acta Arithmetica} \textbf{60} (1992), no.~4, 371--388. \href{https://doi.org/10.4064/aa-60-4-371-388}{doi:\allowbreak 10.4064/\allowbreak aa-60-4-371-388}.
\bibitem{Tab} D.~S.~Tabares Vasquez, \emph{New structures in the sandpile group}, Ph.D. thesis, Center for Research and Advanced Studies of the National Polytechnic Institute (CINVESTAV), Mexico City, 2026, under review.
\bibitem{Wal} D.~D.~Wall, Fibonacci series modulo $m$, \emph{American Mathematical Monthly} \textbf{67} (1960), no.~6, 525--532. \href{https://doi.org/10.2307/2309169}{doi:\allowbreak 10.2307/\allowbreak 2309169}.
\bibitem{Zai} M.~Zaidenberg, Periodic binary harmonic functions on lattices, \emph{Advances in Applied Mathematics} \textbf{40} (2008), no.~2, 225--265. \href{https://arxiv.org/abs/math-ph/0608027}{arXiv:math-ph/0608027}.
\end{thebibliography}
\end{document}